\documentclass[11pt]{amsart}
\usepackage[margin=1.1in]{geometry}
\usepackage{amsmath,amssymb,amsthm,mathtools}
\usepackage{enumitem}
\usepackage{xcolor}
\usepackage{booktabs}
\usepackage{array}
\usepackage{placeins}
\usepackage[colorlinks=true,linkcolor=blue!50!black,citecolor=blue!50!black,urlcolor=blue!50!black]{hyperref}
\makeatletter\g@addto@macro\UrlBreaks{\do\_}\makeatother

\DeclareUnicodeCharacter{2102}{\ensuremath{\mathbb{C}}}
\DeclareUnicodeCharacter{211D}{\ensuremath{\mathbb{R}}}
\DeclareUnicodeCharacter{2115}{\ensuremath{\mathbb{N}}}
\DeclareUnicodeCharacter{222A}{\ensuremath{\cup}}
\DeclareUnicodeCharacter{2229}{\ensuremath{\cap}}
\DeclareUnicodeCharacter{22C3}{\ensuremath{\bigcup}}
\DeclareUnicodeCharacter{2264}{\ensuremath{\le}}
\DeclareUnicodeCharacter{2208}{\ensuremath{\in}}
\DeclareUnicodeCharacter{2211}{\ensuremath{\sum}}
\DeclareUnicodeCharacter{2192}{\ensuremath{\to}}
\DeclareUnicodeCharacter{2200}{\ensuremath{\forall}}
\DeclareUnicodeCharacter{2203}{\ensuremath{\exists}}
\DeclareUnicodeCharacter{2227}{\ensuremath{\wedge}}
\DeclareUnicodeCharacter{2260}{\ensuremath{\ne}}
\DeclareUnicodeCharacter{1D9C}{\ensuremath{^{c}}}
\DeclareUnicodeCharacter{2016}{\ensuremath{\Vert}}
\DeclareUnicodeCharacter{03B9}{\ensuremath{\iota}}
\DeclareUnicodeCharacter{1D4DD}{\ensuremath{\mathcal{N}}}

\newtheorem{theorem}{Theorem}[section]
\newtheorem{proposition}[theorem]{Proposition}
\newtheorem{lemma}[theorem]{Lemma}
\newtheorem{corollary}[theorem]{Corollary}
\newtheorem{result}[theorem]{Result}
\theoremstyle{definition}
\newtheorem{definition}[theorem]{Definition}
\newtheorem{remark}[theorem]{Remark}
\newtheorem{example}[theorem]{Example}
\numberwithin{equation}{section}
\newcommand{\C}{\mathbb{C}}
\newcommand{\Chat}{\widehat{\mathbb{C}}}
\newcommand{\R}{\mathbb{R}}
\newcommand{\Z}{\mathbb{Z}}
\newcommand{\N}{\mathbb{N}}
\newcommand{\Om}{\Omega}
\newcommand{\Omh}{\widehat{\Omega}}
\newcommand{\Omt}{\widetilde{\Omega}}
\newcommand{\cH}{\mathcal{H}}
\newcommand{\cS}{\mathcal{S}}
\newcommand{\cK}{\mathcal{K}}
\newcommand{\cB}{\mathcal{B}}
\newcommand{\cN}{\mathcal{N}}
\newcommand{\cL}{\mathcal{L}}
\newcommand{\cE}{\mathcal{E}}
\newcommand{\cG}{\mathcal{G}}
\newcommand{\cV}{\mathcal{V}}
\newcommand{\ip}[2]{\langle #1,#2\rangle}
\newcommand{\norm}[1]{\lVert #1\rVert}
\newcommand{\re}{\operatorname{Re}}
\newcommand{\im}{\operatorname{Im}}
\newcommand{\Res}{\operatorname{Res}}
\newcommand{\Cov}{\operatorname{Cov}}
\newcommand{\dist}{\operatorname{dist}}
\newcommand{\area}{\operatorname{area}}
\newcommand{\supp}{\operatorname{supp}}
\newcommand{\conj}[1]{\overline{#1}}
\newcommand{\Dbar}{\overline{D}}
\newcommand{\dbar}{\bar\partial}
\newcommand{\bom}{\boldsymbol{\omega}}
\newcommand{\bnu}{\boldsymbol{\nu}}
\newcommand{\lean}[1]{\texttt{#1}}

\begin{document}

\title{Subadditivity of analytic capacity}

\author{Amar Deep Sarkar}
\address{ADS: School of Basic Sciences, Indian Institute of Technology Bhubaneswar, Argul, Khordha 752050, Odisha, India}
\email{amar@iitbbs.ac.in}


\begin{abstract}
In this article, we prove that analytic capacity $\gamma$ is subadditive, i.e., $\gamma(E\cup F)\le\gamma(E)+\gamma(F)$ for all compact sets $E,F\subset\C$. In fact, we prove the stronger inequality $\gamma(E\cup F)+\gamma(E\cap F)\le\gamma(E)+\gamma(F)$. The main step is to establish this inequality when $E$ and $F$ are unions of disks belonging to a finite family of pairwise disjoint closed disks.
\end{abstract}

\maketitle

\section{Introduction}\label{sec:intro}

Let $E\subset\C$ be a compact set. A function $f$ is said to be \emph{admissible} for $E$ if $f$ is holomorphic on $\Chat\setminus E$, $|f|\le1$ there, and $f(\infty)=0$. The \emph{analytic capacity} of $E$ is
\begin{equation}\label{eq:gamma-def}
\gamma(E):=\sup\big\{|f'(\infty)|:f\text{ is admissible for }E\big\},\qquad\text{where }f'(\infty):=\lim_{z\to\infty}zf(z).
\end{equation}
It follows from the definition that $\gamma$ is monotone, i.e., $E\subset F$ implies $\gamma(E)\le\gamma(F)$, and Liouville's theorem gives $\gamma(\emptyset)=0$. For a closed disk we have $\gamma(\Dbar(z_0,r))=r$, and $r/(z-z_0)$ is an extremal function. The aim of this paper is to prove that $\gamma$ is subadditive.

\subsection{The subadditivity problem}\label{ssec:problem}

Analytic capacity was introduced by Ahlfors~\cite{Ahl47} in connection with Painlev\'e's problem: a compact set $E$ is removable for bounded holomorphic functions if and only if $\gamma(E)=0$. Vitushkin~\cite{Vit67} studied the role of analytic capacity in problems of uniform rational approximation, and Vitushkin raised the problem whether $\gamma$ is \emph{semiadditive}, i.e., whether there is an absolute constant $C$ such that
\[
\gamma(E\cup F)\le C\big(\gamma(E)+\gamma(F)\big)\qquad\text{for all compact sets }E,F\subset\C.
\]
For the relation between semiadditivity and approximation problems we refer the reader to Davie~\cite{Dav72}. Tolsa proved that $\gamma$ is semiadditive, and in fact countably semiadditive \cite[Theorem~1.4]{Tol03}. The question whether one can take $C=1$, i.e., whether
\begin{equation}\label{eq:subadd}
\gamma(E\cup F)\le\gamma(E)+\gamma(F)\qquad\text{for all compact sets }E,F\subset\C,
\end{equation}
is the subject of Smith's thesis~\cite{SmiTh}, where it appears in the list of open problems \cite[Section~19, question~(2)]{SmiTh}; it is also recorded as an open problem in \cite[Section~5, Problem~1]{Tol06} and in \cite[Problem~4.1]{You18}. If $E$ and $F$ lie on a line, then \eqref{eq:subadd} follows from Pommerenke's theorem~\cite{Pom60} that the analytic capacity of a compact subset of a line is a quarter of its length. Smith \cite[Theorem~18.4]{SmiTh} proved \eqref{eq:subadd} when $E$ and $F$ are continua, and Suita \cite[Theorem~2]{Sui84} proved it when $E$ and $F$ are disjoint continua; see also Murai~\cite{Mur92} for a proof by a variational method. Recently, Zhong \cite[Theorem~A and Corollary~4.3]{Zho26} proved \eqref{eq:subadd} when one of the two sets is a continuum.

Younsi and Ransford~\cite{YR13} developed a method for computing analytic capacity, and their numerical computations, as well as those of Nasser, Green and Vuorinen~\cite{NGV24}, support \eqref{eq:subadd}. Younsi and Ransford also reduced \eqref{eq:subadd} to finite unions of disks. We shall use their reduction in the following form.

\begin{result}[Younsi--Ransford, {\cite[Theorem~7.1]{YR13}}]\label{res:YR}
The following two statements are equivalent:
\begin{enumerate}[label=\textup{(\arabic*)}]
\item $\gamma(E\cup F)\le\gamma(E)+\gamma(F)$ for all compact sets $E,F\subset\C$.
\item $\gamma(E\cup F)\le\gamma(E)+\gamma(F)$ for all disjoint compact sets $E,F\subset\C$ such that each of $E$ and $F$ is a finite union of pairwise disjoint closed disks, and all of these disks have the same radius.
\end{enumerate}
\end{result}

The proof of Result~\ref{res:YR} rests on a discretization lemma of Mel'nikov \cite[Lemma~1]{Mel95}, quoted as \cite[Lemma~7.2]{YR13}, which bounds the analytic capacity of a compact set from above, up to a factor close to $1$, by that of a finite union of pairwise disjoint disks of one radius centered near the set. Younsi and Ransford also studied unions $E$ and $F$ of disks of a common radius $r$ with fixed centers. They showed that the ratio $R(r):=\gamma(E\cup F)/(\gamma(E)+\gamma(F))$ satisfies $R(r)=1-Cr^2+O(r^3)$ as $r\to0$, with a constant $C>0$ \cite[Theorem~7.3]{YR13}; they conjectured that $R$ is a decreasing function of $r$ \cite[Conjecture~8.1]{YR13}, and they proved this when $E$ and $F$ are two disks of the same radius \cite[Theorem~8.2]{YR13}.

In this article we prove \eqref{eq:subadd}. In fact, we prove a stronger inequality, first for unions of disks of a finite family of pairwise disjoint closed disks and then for all compact sets.

\subsection{The main results}\label{ssec:main}

Recall that a real function $\mathcal F$ defined on the subsets of a finite set $I$ is called \emph{submodular} if $\mathcal F(A\cup B)+\mathcal F(A\cap B)\le\mathcal F(A)+\mathcal F(B)$ for all $A,B\subset I$. Now we present our first main result, which shows that analytic capacity is submodular on the unions of disks taken from a finite family of pairwise disjoint closed disks.

\begin{theorem}\label{thm:submod}
Let $N\ge1$ and let $\Dbar_1,\dots,\Dbar_N$ be pairwise disjoint closed disks in $\C$. For $T\subset\{1,\dots,N\}$ write $E_T:=\bigcup_{j\in T}\Dbar_j$, where $E_\emptyset:=\emptyset$. Then
\[
\gamma(E_{A\cup B})+\gamma(E_{A\cap B})\le\gamma(E_A)+\gamma(E_B)\qquad\text{for all }A,B\subset\{1,\dots,N\}.
\]
\end{theorem}

\begin{remark}\label{rem:submod}
The radii of the disks in Theorem~\ref{thm:submod} need not be equal. Since $\gamma$ is monotone and $\gamma(\emptyset)=0$, the theorem shows that $T\mapsto\gamma(E_T)$ is a nondecreasing submodular function on the subsets of $\{1,\dots,N\}$ that vanishes at $\emptyset$. Taking $A\cap B=\emptyset$, we get $\gamma(E_A\cup E_B)\le\gamma(E_A)+\gamma(E_B)$, i.e., \eqref{eq:subadd} for unions of disks taken from one family of pairwise disjoint closed disks. In particular, statement~(2) of Result~\ref{res:YR} holds.
\end{remark}

Combining Theorem~\ref{thm:submod} with Result~\ref{res:YR}, we obtain our second main result, which answers the question \eqref{eq:subadd} in the affirmative.

\begin{theorem}\label{thm:subadd}
Let $E$ and $F$ be compact subsets of $\C$. Then $\gamma(E\cup F)\le\gamma(E)+\gamma(F)$.
\end{theorem}

Since a finite union of compact sets is compact, an induction on $m$ gives
\[
\gamma(E_1\cup\dots\cup E_m)\le\gamma(E_1)+\dots+\gamma(E_m)\qquad\text{for all compact sets }E_1,\dots,E_m\subset\C.
\]

\begin{remark}\label{rem:subadd}
Theorem~\ref{thm:subadd} contains the special cases of \eqref{eq:subadd} recalled in Section~\ref{ssec:problem}: compact subsets of a line \cite{Pom60}, two continua \cite[Theorem~18.4]{SmiTh}, \cite[Theorem~2]{Sui84}, and a continuum together with any compact set \cite[Theorem~A and Corollary~4.3]{Zho26}. It does not address the conjecture \cite[Conjecture~8.1]{YR13} on the monotonicity of the ratio $R$.
\end{remark}

The argument behind Result~\ref{res:YR} gives more. Following Choquet~\cite{Cho54}, we call a function $\phi$ on a family of sets that is closed under finite unions and intersections \emph{strongly subadditive} if $\phi(E\cup F)+\phi(E\cap F)\le\phi(E)+\phi(F)$ for all $E$ and $F$ in the family. Using a version of Mel'nikov's discretization lemma that holds for all sufficiently fine square grids at once, we deduce from Theorem~\ref{thm:submod} that analytic capacity is strongly subadditive on the compact subsets of $\C$. This is our third main result.

\begin{theorem}\label{thm:strong}
Let $E$ and $F$ be compact subsets of $\C$. Then
\[
\gamma(E\cup F)+\gamma(E\cap F)\le\gamma(E)+\gamma(F).
\]
\end{theorem}

Since $\gamma\ge0$, Theorem~\ref{thm:strong} implies Theorem~\ref{thm:subadd}. We nevertheless give the short deduction of Theorem~\ref{thm:subadd} from Theorem~\ref{thm:submod} and Result~\ref{res:YR}; it is this deduction that has been formalized (see Appendix~\ref{app:lean}). As an application of Theorems~\ref{thm:subadd} and~\ref{thm:strong}, we obtain the following.

\begin{corollary}\label{cor:countable}
Let $E,E_1,E_2,\dots$ be compact subsets of $\C$. Then the following hold:
\begin{enumerate}[label=\textup{(\arabic*)}]
\item If $E\subset\bigcup_{k\ge1}E_k$, then $\gamma(E)\le\sum_{k\ge1}\gamma(E_k)$.
\item If $E_1\subset E_2\subset\cdots$ and $E=\bigcup_{k\ge1}E_k$, then $\gamma(E_k)\to\gamma(E)$ as $k\to\infty$.
\end{enumerate}
\end{corollary}

\begin{remark}\label{rem:countable}
Part~(1) of Corollary~\ref{cor:countable} is the form with constant $1$, for compact sets, of Tolsa's countable semiadditivity \cite[Theorem~1.4]{Tol03}. Part~(2) answers \cite[Problem~6.11]{You18} in the affirmative. In Choquet's terminology~\cite{Cho54}, Theorem~\ref{thm:strong} and the monotonicity of $\gamma$ say that $\gamma$ is alternating of order $2$ on the compact subsets of $\C$. Since $\gamma$ is also outer regular, i.e., $\gamma(X_k)\to\gamma(X)$ whenever compact sets $X_k$ decrease to $X$ (see Section~\ref{ssec:strong}), Choquet's theory applies: the outer capacity generated by $\gamma$ is a capacity in the sense of Choquet \cite[Part~II, Chapter~2, Theorem~2]{Bre60}, and Choquet's capacitability theorem \cite[Part~II, Chapter~1, Theorem~1]{Bre60} holds for it. Thus, for every bounded Borel set $B\subset\C$,
\[
\sup\{\gamma(X):X\subset B\text{ compact}\}=\inf\{\gamma_*(U):U\supset B\text{ open}\},
\]
where $\gamma_*(U):=\sup\{\gamma(X):X\subset U\text{ compact}\}$. Theorem~\ref{thm:strong} answers the first question in Smith's list of open problems \cite[Section~19, question~(1)]{SmiTh}. Smith stated, with the proof omitted, the special case in which each of $E$, $F$, $E\cup F$ and $E\cap F$ has at most two components \cite[Theorem~18.5]{SmiTh}. Further special cases were obtained by Zhong: when one of the two sets is a continuum whose intersection with the other set is a continuum \cite[Theorem~A and Corollary~4.3]{Zho26}, and when one of the two sets lies on a line \cite[Corollary~4.4]{Zho26}. Theorem~\ref{thm:submod} is the special case of Theorem~\ref{thm:strong} in which $E$ and $F$ are unions of disks taken from one family of pairwise disjoint closed disks, since then $E_A\cap E_B=E_{A\cap B}$.
\end{remark}

The proofs of Theorems~\ref{thm:submod}, \ref{thm:subadd} and~\ref{thm:strong} and of Corollary~\ref{cor:countable} are given in Section~\ref{sec:proofs}.

\subsection{The function \texorpdfstring{$\Psi_\Om$}{Psi}}\label{ssec:Psi}

The proof of Theorem~\ref{thm:submod} rests on a positive function attached to a circle domain. A \emph{circle domain} is a domain of the form
\[
\Om=\Chat\setminus\bigcup_{j=1}^n\Dbar(z_j,r_j),
\]
where $n\ge1$ and the closed disks $\Dbar(z_j,r_j)$ are pairwise disjoint. We write $D_j:=D(z_j,r_j)$ and $E:=\Chat\setminus\Om$. Let $S$ and $L$ be the Szeg\H{o} kernel and the Garabedian kernel of $\Om$, normalized as in Section~\ref{sec:prelim} (see \eqref{eq:SL}), and let $q$ and $H$ be the functions defined in \eqref{eq:qH}. They are holomorphic on a neighborhood of $\conj\Om$, and for $z\in\Om\setminus\{\infty\}$
\[
q(z)=\lim_{a\to\infty}a\,L(a,z),\qquad H(z)=\lim_{a\to\infty}\conj a\,S(z,a)
\]
by Lemma~\ref{lem:qH}(1). Moreover, $q(\infty)=1$, $H(\infty)=0$ and $\lim_{z\to\infty}zH(z)=\gamma(E)$ (Lemma~\ref{lem:qH}(4) and Lemma~\ref{lem:Psi}(2)). The function $q^2/(2\pi i)$ is the Garabedian function of $E$ in the classical normalization; for brevity, we call $q$ itself the \emph{Garabedian function of $\Om$}, and we call $H$ the \emph{Szeg\H{o} kernel of $\Om$ with base point $\infty$}. The quotient $f:=H/q$ is an \emph{Ahlfors function} of $E$, i.e., an admissible function for $E$ with $f'(\infty)=\gamma(E)$ (Lemma~\ref{lem:Psi}). We consider the function
\[
\Psi_\Om:=|q|^2-|H|^2=|q|^2\big(1-|f|^2\big).
\]
It is positive on $\Om$ and vanishes on $\partial\Om$ (Lemma~\ref{lem:Psi}(3)).

The function $\Psi_\Om$ is related to $\gamma$ in two ways. First, the derivatives of $\gamma(E)$ with respect to the radii are boundary fluxes of $\Psi_\Om$: by Corollary~\ref{cor:hadamard},
\[
\frac{\partial\gamma(E)}{\partial r_j}=\frac{1}{4\pi}\int_{\partial D_j}\partial_n\Psi_\Om\,ds,\qquad j=1,\dots,n,
\]
where $\partial_n$ is the derivative along the unit normal pointing into $\Om$ and $ds$ is arc length. Second, $\Psi_\Om$ describes the change of $\gamma$ when a small disk is added to $E$: for every $\zeta\in\Om\setminus\{\infty\}$,
\begin{equation}\label{eq:smith}
\gamma\big(E\cup\Dbar(\zeta,\varepsilon)\big)=\gamma(E)+\varepsilon\,\Psi_\Om(\zeta)+O(\varepsilon^2)\qquad(\varepsilon\to0^+).
\end{equation}
The expansion is due to Smith \cite[Theorem~2.2]{Smi74}, and the formula for its coefficient, written in our notation, is \cite[Theorem~3.1]{Smi74}. Thus $\Psi_\Om(\zeta)$ is the rate at which $\gamma$ increases when a small disk centered at $\zeta$ is added to $E$. Smith observed that \eqref{eq:subadd} would imply $\Psi_\Om\le1$ \cite[p.~300]{Smi74}.

Our next main result shows that $\Psi_\Om$ does not increase when the disks are enlarged.

\begin{theorem}\label{thm:main}
Let $\Om=\Chat\setminus\bigcup_{j=1}^n\Dbar(z_j,r_j)$ be a circle domain and let $w\in\Om\setminus\{\infty\}$. Then, for each $j\in\{1,\dots,n\}$, the quantity $\Psi_\Om(w)$, regarded as a function of $r_j$ with the centers and the other radii fixed, is differentiable, and
\[
\frac{\partial\Psi_\Om(w)}{\partial r_j}\le0.
\]
\end{theorem}

The proof of Theorem~\ref{thm:main}, which is completed in Section~\ref{sec:identity}, gives more. In Section~\ref{sec:variation} we show that
\[
\frac{\partial\Psi_\Om(w)}{\partial r_j}=-\frac{1}{2\pi}\int_{\partial D_j}K_w\,ds,
\]
where $K_w$ is a real-analytic function on $\partial E$ that is defined in \eqref{eq:Kw} in terms of $q$, $H$, $S$ and $L$. In Section~\ref{sec:identity} we write $K_w$ as the sum of two nonnegative terms. The second term is $\pi^2\Psi_\Om(w)$ times the value of a positive semidefinite quadratic form at the vector of normal derivatives of the harmonic measures of the boundary circles, and the matrix of this form is a difference of the covariance matrices of two discrete Gaussian distributions on $\Z^{n-1}$; see Theorem~\ref{thm:identity} and the identity \eqref{eq:main-identity}.

As an application, we obtain the following monotonicity properties. To state them, we fix $n\ge1$ and pairwise distinct points $z_1,\dots,z_n\in\C$. A vector $r=(r_1,\dots,r_n)\in(0,\infty)^n$ is called \emph{admissible} if $|z_j-z_k|>r_j+r_k$ for all $j\ne k$, and for admissible $r$ we write
\[
E_r:=\bigcup_{j=1}^n\Dbar(z_j,r_j),\qquad\Om_r:=\Chat\setminus E_r.
\]

\begin{corollary}\label{cor:mono}
Let $n\ge1$, let $z_1,\dots,z_n\in\C$ be pairwise distinct, and let $E_r$ and $\Om_r$ be as above. Then the following hold:
\begin{enumerate}[label=\textup{(\arabic*)}]
\item If $r$ and $r'$ are admissible and $r_j\le r'_j$ for every $j$, then
\[
\Psi_{\Om_{r'}}(w)\le\Psi_{\Om_r}(w)\qquad\text{for every }w\in\Om_{r'}.
\]
\item If $i\ne j$, then $\partial\gamma(E_r)/\partial r_j$ is a nonincreasing function of $r_i$ when the other radii are fixed, and
\[
\frac{\partial^2\gamma(E_r)}{\partial r_i\,\partial r_j}\le0\qquad\text{for every admissible }r.
\]
\end{enumerate}
\end{corollary}

\begin{remark}\label{rem:earlier}
By \eqref{eq:smith}, part~(1) of Corollary~\ref{cor:mono} says that the rate at which $\gamma$ increases when a small disk centered at $w$ is added to $E_r$ does not increase when the disks of $E_r$ are enlarged. For a compact set $B$ that contains a continuum $C$, Zhong \cite[Theorem~A and Proposition~4.1]{Zho26} proved that the rate for $B$ does not exceed the rate for $C$ at every finite point of the unbounded component of $\Chat\setminus B$. Since $\gamma(\Dbar(\zeta,\varepsilon))=\varepsilon$, \eqref{eq:smith} and Theorem~\ref{thm:subadd} give $\Psi_\Om\le1$ on $\Om$ for every circle domain $\Om$. Zhong \cite[Theorem~A]{Zho26} proved, by other means, that for every compact set $E$ the coefficient of $\varepsilon$ in the expansion of $\gamma(E\cup\Dbar(\zeta,\varepsilon))$ is at most $1$ at every finite point $\zeta$ of the unbounded component of $\Chat\setminus E$; for circle domains this is the bound $\Psi_\Om\le1$. Zhong also showed that this bound is equivalent to the inequality $\gamma(E\cup\Dbar)\le\gamma(E)+\gamma(\Dbar)$ for all compact sets $E$ and closed disks $\Dbar$ \cite[Theorem~B]{Zho26}.

Murai~\cite{Mur92} studied the same function, in the form $|L|^2-|S|^2$ and in another normalization, together with its variation when arcs of the boundary are lengthened. For simply and doubly connected domains Murai determined the sign of this variation, which is a second variation of analytic capacity \cite[Theorem~3]{Mur92}, and Murai observed that the behavior for higher connectivity is more complicated; Theorem~\ref{thm:main} holds for circle domains with any number of boundary circles. Theta-function formulas for the kernel functions of a planar domain on its Schottky double go back to Hejhal~\cite{Hej72} and Fay~\cite{Fay73}; see also Ball--Clancey~\cite{BC96}, and Yamada~\cite{Yam99}, who used Fay's trisecant formula to study the positivity of the Hessians of the logarithms of certain theta quotients \cite[Theorems~3.1 and~3.2]{Yam99}. Variational formulas of Hadamard type for kernel functions go back to Schiffer~\cite{Sch46}; for the Szeg\H{o} kernel see Komatsu~\cite{Kom85} and Murai~\cite{Mur92}, and for analytic capacity see Zhong \cite[Lemma~4.2]{Zho26}. The positivity of the second term of $K_w$ follows from an inequality of Regev and Stephens-Davidowitz~\cite{RSD17} for Gaussian measures on lattices. To the best of our knowledge, the identity \eqref{eq:main-identity} and the sign of $K_w$ for circle domains of every finite connectivity are new.
\end{remark}

Theorem~\ref{thm:main} is proved in Section~\ref{sec:identity}, and Corollary~\ref{cor:mono} in Section~\ref{sec:proofs}.

\subsection{Outline of the proof}\label{ssec:outline}

By an elementary criterion (Lemma~\ref{lem:local}), Theorem~\ref{thm:submod} follows once we know that
\[
\gamma(E_{J\cup\{i,j\}})-\gamma(E_{J\cup\{i\}})\le\gamma(E_{J\cup\{j\}})-\gamma(E_J)
\]
for all $i\ne j$ and all $J\subset\{1,\dots,N\}\setminus\{i,j\}$; that is, the increase of $\gamma$ caused by adding $\Dbar_j$ to $E_J$ does not become larger when $\Dbar_i$ has been added first.

To prove this inequality, we shrink $\Dbar_i$ and $\Dbar_j$ to their centers. Let $\rho_i$ and $\rho_j$ be the radii of $\Dbar_i$ and $\Dbar_j$, and let $\cG(x,y)$ be the analytic capacity of the union of $E_J$ with the closed disks of radii $x$ and $y$ about the centers of $\Dbar_i$ and $\Dbar_j$. The inequality above says that the second difference $\cG(\rho_i,\rho_j)-\cG(\rho_i,0)-\cG(0,\rho_j)+\cG(0,0)$ is nonpositive. This second difference is the limit, as $\varepsilon,\varepsilon'\to0$, of the integral over $y\in[\varepsilon',\rho_j]$ of $\partial_y\cG(\rho_i,y)-\partial_y\cG(\varepsilon,y)$, i.e., of the difference of $\partial_y\cG$ at two values of $x$; the continuity of $\cG$ needed here follows from Lemma~\ref{lem:smalldisk} (Proposition~\ref{prop:square}). By the Hadamard formula, $\partial_y\cG$ is the flux of $\Psi_\Om$ through the boundary circle of radius $y$. Since $\Psi_\Om$ vanishes on this circle, the flux does not increase with $x$ as soon as $\Psi_\Om$ itself does not increase when the disk of radius $x$ is enlarged, which is Corollary~\ref{cor:mono}(1). It therefore suffices to prove Theorem~\ref{thm:main}.

Using a description of the Hardy space of $\Om$ in Laurent coordinates (Section~\ref{sec:prelim}), we derive variation formulas of Hadamard type for the Szeg\H{o} and Garabedian kernels when one radius changes (Section~\ref{sec:variation}). They give the formula for $\partial\Psi_\Om(w)/\partial r_j$ as a boundary integral of $K_w$.

To find the sign of $K_w$, we pass to the Schottky double $\Omh$ of $\Om$, a compact Riemann surface of genus $n-1$. The kernels $S$ and $L$ together define the Szeg\H{o} kernel of a spin bundle on $\Omh$ without nonzero holomorphic sections, and this kernel is given by the theta function with zero characteristic (Section~\ref{sec:double}). Fay's determinant formula with $m=2$ and $m=3$ expresses the Schur complement of a $3\times3$ matrix of values of this kernel through theta functions; comparing the terms of second order on the diagonal, we identify $K_w$ (Section~\ref{sec:identity}). Since the period matrix of $\Omh$ is purely imaginary, the theta function with zero characteristic is a Gaussian sum over a lattice, and the Hessian of its logarithm is expressed through covariance matrices of discrete Gaussian distributions. The inequality of Regev and Stephens-Davidowitz then gives $K_w\ge0$.

Finally, Theorem~\ref{thm:strong} is deduced from Theorem~\ref{thm:submod} by discretization. Lemma~\ref{lem:discrete}, a version of Mel'nikov's lemma that holds for all sufficiently fine square grids, allows us to compare $\gamma(E\cup F)$, $\gamma(E\cap F)$, $\gamma(E)$ and $\gamma(F)$ with the analytic capacities of unions of disks taken from one family, centered at the points of one square grid; Theorem~\ref{thm:submod} is then applied to this family.

\medskip\noindent\emph{Formal verification.} Theorems~\ref{thm:submod} and~\ref{thm:subadd}, the latter also for finite unions, have been formalized in the Lean~4 proof assistant~\cite{MU21} with the Mathlib library~\cite{Mathlib20}. The formalization~\cite{SarLean} (release v1.0.0, built with Lean v4.35.0 and Mathlib v4.35.0) consists of 32 modules and a root file, with 62{,}667 lines including comments, and it is distributed under the Apache License~2.0. It contains no \lean{sorry}, and its main theorems depend only on the axioms \lean{propext}, \lean{Classical.choice} and \lean{Quot.sound}. No result of other authors is assumed there: the reduction of Younsi and Ransford (the implication (2)$\Rightarrow$(1) of Result~\ref{res:YR}) and the inequality of Regev and Stephens-Davidowitz are proved in full; Results~\ref{res:bell} and~\ref{res:fay} are not formalized in general, and the formalization proves, by different arguments, the special cases for circle domains that are needed. Theorem~\ref{thm:strong}, Corollary~\ref{cor:countable}, the identity \eqref{eq:main-identity} as an explicit statement, and the inequality $\partial^2\gamma/\partial r_i\partial r_j\le0$ are not formalized. Appendix~\ref{app:lean} gives the formal statements, a correspondence between the results of this paper and the Lean declarations, and instructions for checking the formalization. The present article is self-contained and can be read independently of the formalization.

\medskip
We now describe the plan of the paper. In Section~\ref{sec:prelim} we collect the facts on circle domains, Hardy spaces and the Szeg\H{o} and Garabedian kernels that we need, with proofs adapted to our normalization. In Section~\ref{sec:variation} we prove the variation formulas for the kernels and the Hadamard formula for $\gamma$. In Section~\ref{sec:double} we construct the Schottky double and identify the theta characteristic of the spin bundle defined by the kernels. In Section~\ref{sec:identity} we prove the identity \eqref{eq:main-identity} and Theorem~\ref{thm:main}, and in Section~\ref{sec:proofs} we prove the remaining results stated above.

\section{Preliminaries}\label{sec:prelim}

In this section we fix the notation and collect the facts about circle domains, their Hardy spaces and their kernel functions that we need. Most of these facts are classical; see Garabedian~\cite{Gar49} and Bell~\cite{Bel16}. We prove them in coordinates given by Laurent coefficients, for two reasons: conventions in the literature differ, and the resulting formulas show that all the objects depend real-analytically on the radii (Proposition~\ref{prop:kernels}(4) and Lemma~\ref{lem:qH}(5)), which is used in Sections~\ref{sec:variation} and~\ref{sec:proofs}.

\subsection{Notations and conventions}\label{ssec:circle}

\begin{itemize}
\item $\Chat:=\C\cup\{\infty\}$ is the Riemann sphere. For $z\in\C$ and $r>0$, $D(z,r)$ and $\Dbar(z,r)$ denote the open and the closed disk with center $z$ and radius $r$.

\item Unless stated otherwise, we fix an integer $n\ge1$ and pairwise distinct points $z_1,\dots,z_n\in\C$. A vector $r=(r_1,\dots,r_n)\in(0,\infty)^n$ is said to be \emph{admissible} if $|z_j-z_k|>r_j+r_k$ for all $j\ne k$. We also fix an admissible $r$ and write
\[
D_j:=D(z_j,r_j),\qquad E:=\bigcup_{j=1}^n\Dbar_j,\qquad \Om:=\Chat\setminus E,\qquad g:=n-1.
\]
Thus $\Om$ is a circle domain, $\infty\in\Om$ and $\partial\Om=\bigcup_{j=1}^n\partial D_j$; the integer $g$ is the genus of the Schottky double of $\Om$ (Section~\ref{sec:double}). When the radii vary, we write $E_r$ and $\Om_r$, and we attach the index $r$ to the objects associated with $\Om_r$.

\item Each circle $\partial D_j$ is oriented counterclockwise, i.e., as the boundary of $D_j$, so that $\Om$ lies to the right of $\partial D_j$; we write $\partial E$ for the union of these oriented circles. For $\zeta\in\partial D_j$ let
\[
\tau(\zeta):=\frac{i(\zeta-z_j)}{r_j},\qquad \mathbf n(\zeta):=-i\tau(\zeta)=\frac{\zeta-z_j}{r_j}
\]
be the unit tangent vector in the direction of the orientation and the unit normal vector pointing into $\Om$. We write $ds=|d\zeta|$ for arc length. Along $\partial E$ we have $d\zeta=\tau\,ds$ and $d\tau/ds=i\kappa\tau$, where $\kappa:=1/r_j$ on $\partial D_j$.

\item For a function $F$ defined near a point $\zeta\in\partial E$, $\partial_nF(\zeta):=\frac{d}{dt}F(\zeta+t\,\mathbf n(\zeta))\big|_{t=0}$ is the derivative in the direction of $\Om$. For a function $X(\zeta,w)$ of two variables, $X'(\zeta,w):=\partial X(\zeta,w)/\partial\zeta$ always denotes the derivative with respect to the first variable.

\item On $L^2(\partial E)$ we use the inner product $\ip{h_1}{h_2}:=\frac{1}{2\pi}\int_{\partial E}h_1\,\conj{h_2}\,ds$ and the norm $\norm{h}:=\ip{h}{h}^{1/2}$. We write $\ip{\cdot}{\cdot}_{\partial D_j}$ for the same expression with $\partial E$ replaced by $\partial D_j$.

\item If $F$ is holomorphic near $\infty$ and $F(\infty)=0$, then $F'(\infty):=\lim_{z\to\infty}zF(z)$, as in \eqref{eq:gamma-def}.

\item Since the positively oriented boundary of $\Om$ is $-\partial E$, the residue theorem takes the following form. If $F$ is meromorphic on a neighborhood of $\conj\Om$ in $\Chat$, has no poles on $\partial E$, and satisfies $F(z)=O(z^{-2})$ as $z\to\infty$ (so that $F$ has no residue at $\infty$), then
\begin{equation}\label{eq:residue}
\frac{i}{2\pi}\int_{\partial E}F(\zeta)\,d\zeta=\sum_{p\in\Om}\Res_{\zeta=p}F(\zeta).
\end{equation}
\end{itemize}

\subsection{Laurent coordinates and the Hardy space}\label{ssec:laurent}

A function holomorphic on $\Om$ and vanishing at $\infty$ is the sum of $n$ Laurent series, the $j$-th of which contains only negative powers of $z-z_j$. We use the coefficients of these series as coordinates, normalized so that the corresponding boundary functions are orthonormal.

Let $\cH:=\bigoplus_{j=1}^n\ell^2(\N)$. We write its elements as $c=(c_{j,k})_{1\le j\le n,\,k\ge1}$, with blocks $c_j:=(c_{j,k})_{k\ge1}$, and its inner product as $\ip{c}{c'}_\cH:=\sum_{j,k}c_{j,k}\conj{c'_{j,k}}$. For $z\in\Chat\setminus\{z_1,\dots,z_n\}$ put
\[
\varphi_{j,k}(z):=r_j^{k-1/2}(z-z_j)^{-k},\qquad \Phi(z):=(\varphi_{j,k}(z))_{j,k},
\]
and on $\partial D_j$ put
\[
e^+_{j,k}:=\varphi_{j,k}|_{\partial D_j},\qquad e^-_{j,l}(\zeta):=r_j^{1/2-l}(\zeta-z_j)^{l-1}\qquad(k,l\in\N).
\]
If $\zeta-z_j=r_je^{i\theta}$, then $e^+_{j,k}(\zeta)=r_j^{-1/2}e^{-ik\theta}$ and $e^-_{j,l}(\zeta)=r_j^{-1/2}e^{i(l-1)\theta}$. As $k$ and $l$ run through $\N$, the exponentials $e^{-ik\theta}$ and $e^{i(l-1)\theta}$ together run through all $e^{im\theta}$, $m\in\Z$, exactly once. Hence $\{e^+_{j,k}\}_{k\ge1}\cup\{e^-_{j,l}\}_{l\ge1}$ is an orthonormal basis of $L^2(\partial D_j,ds/2\pi)$.

Next we expand the Laurent basis of one disk on another. Let $i\ne j$ and $\zeta\in\Dbar_j$. Since $|\zeta-z_j|\le r_j<|z_j-z_i|$, the binomial series of $(\zeta-z_i)^{-k}=(z_j-z_i)^{-k}\big(1+\frac{\zeta-z_j}{z_j-z_i}\big)^{-k}$ converges absolutely and uniformly on $\Dbar_j$, and it gives
\begin{equation}\label{eq:reexp}
\varphi_{i,k}(\zeta)=\sum_{l\ge1}(K_{ji})_{lk}\,e^-_{j,l}(\zeta),\qquad (K_{ji})_{lk}:=(-1)^{l-1}\binom{k+l-2}{l-1}\frac{r_i^{k-1/2}r_j^{l-1/2}}{(z_j-z_i)^{k+l-1}}.
\end{equation}
Put $K_{jj}:=0$, and let $\cK$ be the operator on $\cH$ with blocks $K_{ji}$, i.e., $(\cK c)_j:=\sum_{i\ne j}K_{ji}c_i$. For an operator $\mathcal A$ on $\cH$ with matrix entries $\mathcal A_{(j,l),(i,k)}$ we write $\mathcal A^T$ for the transposed operator, $\conj{\mathcal A}$ for the operator with the complex conjugate entries, and $\mathcal A^*=\conj{\mathcal A}^{\,T}$ for the adjoint. Finally, let
\[
\lambda_0:=\max_{i\ne j}\frac{r_i}{|z_i-z_j|-r_j}\quad\text{if } n\ge2,\qquad \lambda_0:=0\quad\text{if } n=1;
\]
then $\lambda_0<1$, because $r_i+r_j<|z_i-z_j|$. For $\lambda\in(0,1]$ let
\[
\cH_\lambda:=\Big\{c\in\cH:\norm{c}_\lambda^2:=\sum_{j,k}\lambda^{-2k}|c_{j,k}|^2<\infty\Big\}.
\]
Thus $\cH_1=\cH$. The elements of $\cH_\lambda$ with $\lambda<1$ are the coordinate vectors whose entries decay like $\lambda^k$; this is what allows us to evaluate the corresponding functions on the boundary circles.

\begin{lemma}\label{lem:K}
Let $\cK$ and $\lambda_0$ be as above. Then the following hold:
\begin{enumerate}[label=\textup{(\arabic*)}]
\item $\cK$ is a Hilbert--Schmidt operator, and $\cK^T=-\cK$, i.e., $(K_{ij})_{kl}=-(K_{ji})_{lk}$ for all $i\ne j$ and $k,l\ge1$.
\item For every $\lambda\in(\lambda_0,1)$, the operator $\cK^*$ maps $\cH$ boundedly into $\cH_\lambda$.
\end{enumerate}
\end{lemma}

\begin{proof}
If $n=1$, then $\cK=0$; so we may assume that $n\ge2$.

(1) Fix $i\ne j$ and $k\ge1$, and put $d:=|z_j-z_i|$ and $x:=r_j/d\in(0,1)$. By \eqref{eq:reexp},
\[
\sum_{l\ge1}|(K_{ji})_{lk}|^2=\frac{r_i^{2k-1}r_j}{d^{2k}}\sum_{l\ge1}\binom{k+l-2}{l-1}^2x^{2(l-1)}.
\]
Since $\sum_{l\ge1}\binom{k+l-2}{l-1}x^{l-1}=(1-x)^{-k}$ and $\sum a_l^2\le(\sum a_l)^2$ for $a_l\ge0$, we get
\begin{equation}\label{eq:rowbound}
\sum_{l\ge1}|(K_{ji})_{lk}|^2\le\frac{r_i^{2k-1}r_j}{d^{2k}}(1-x)^{-2k}=\frac{r_j}{r_i}\Big(\frac{r_i}{d-r_j}\Big)^{2k}.
\end{equation}
Since the disks are disjoint, $r_i<d-r_j$, so the right side of \eqref{eq:rowbound} is summable over $k\ge1$. Hence each block $K_{ji}$ is Hilbert--Schmidt, and so is $\cK$, which has finitely many blocks. For the antisymmetry we interchange the roles of $i$ and $j$ in \eqref{eq:reexp}:
\[
(K_{ij})_{kl}=(-1)^{k-1}\binom{k+l-2}{k-1}\frac{r_j^{l-1/2}r_i^{k-1/2}}{(z_i-z_j)^{k+l-1}}.
\]
Since $\binom{k+l-2}{k-1}=\binom{k+l-2}{l-1}$ and $(z_i-z_j)^{k+l-1}=(-1)^{k+l-1}(z_j-z_i)^{k+l-1}$, the sign in front becomes $(-1)^{k-1}(-1)^{k+l-1}=(-1)^l$. Therefore $(K_{ij})_{kl}=-(K_{ji})_{lk}$.

(2) Let $y\in\cH$. For each $i$ and $k$, the Cauchy--Schwarz inequality and \eqref{eq:rowbound} give
\[
|(\cK^*y)_{i,k}|=\Big|\sum_{j\ne i}\sum_{l\ge1}\conj{(K_{ji})_{lk}}\,y_{j,l}\Big|\le\sum_{j\ne i}\Big(\frac{r_j}{r_i}\Big)^{1/2}\Big(\frac{r_i}{|z_i-z_j|-r_j}\Big)^k\norm{y}_\cH\le C_i\,\lambda_0^k\,\norm{y}_\cH,
\]
where $C_i:=\sum_{j\ne i}(r_j/r_i)^{1/2}$. Hence
\[
\norm{\cK^*y}_\lambda^2=\sum_{i,k}\lambda^{-2k}|(\cK^*y)_{i,k}|^2\le\Big(\sum_iC_i^2\Big)\Big(\sum_{k\ge1}(\lambda_0/\lambda)^{2k}\Big)\norm{y}_\cH^2,
\]
and the series over $k$ converges because $\lambda>\lambda_0$.
\end{proof}

\smallskip\noindent\emph{Functions defined by coordinate vectors.} For $\mu\ge0$ let
\[
U_\mu:=\{z\in\Chat:|z-z_j|>\mu r_j\text{ for all } j\}.
\]
Thus $U_1=\Om$, and $U_\mu$ is an open neighborhood of $\conj\Om$ in $\Chat$ if $\mu<1$. For $c\in\cH$ we put
\[
\varphi_c(z):=\sum_{j,k}c_{j,k}\,\varphi_{j,k}(z)=\Phi(z)^Tc.
\]
Let $c\in\cH_\lambda$ with $\lambda\in(0,1]$. Since $|\varphi_{j,k}(z)|=r_j^{-1/2}(r_j/|z-z_j|)^k$, the Cauchy--Schwarz inequality gives
\[
\sum_{j,k}|c_{j,k}|\,|\varphi_{j,k}(z)|\le\norm{c}_\lambda\sum_{j=1}^n\Big(\sum_{k\ge1}r_j^{-1}\Big(\frac{\lambda r_j}{|z-z_j|}\Big)^{2k}\Big)^{1/2},
\]
and the right side is bounded on $U_\mu$ for every $\mu>\lambda$. Hence the series defining $\varphi_c$ converges absolutely and locally uniformly on $U_\lambda$, so $\varphi_c$ is holomorphic on $U_\lambda$ and $\varphi_c(\infty)=0$; moreover, for $\mu>\lambda$, $\sup_{U_\mu}|\varphi_c|\le C_{\lambda,\mu}\norm{c}_\lambda$ with a constant $C_{\lambda,\mu}$ that depends only on $\lambda$, $\mu$ and the radii. For $\lambda=1$, i.e., for every $c\in\cH$, this says that $\varphi_c$ is holomorphic on $\Om$; for $\lambda<1$ it says that $\varphi_c$ is holomorphic on a neighborhood of $\conj\Om$.

For $c\in\cH$ we define the \emph{boundary function} $\beta(c)\in L^2(\partial E)$ by
\[
\beta(c)|_{\partial D_j}:=\sum_{k\ge1}c_{j,k}\,e^+_{j,k}+\sum_{l\ge1}(\cK c)_{j,l}\,e^-_{j,l},\qquad j=1,\dots,n.
\]
The first sum is the boundary value of the $j$-th Laurent series of $\varphi_c$, and by \eqref{eq:reexp} the second sum is the expansion on $\partial D_j$ of the other Laurent series. The next lemma makes precise that $\beta(c)$ is the boundary function of $\varphi_c$.

\begin{lemma}\label{lem:hardy}
The following hold:
\begin{enumerate}[label=\textup{(\arabic*)}]
\item For every $c\in\cH$,
\[
\norm{\beta(c)}^2=\norm{c}_\cH^2+\norm{\cK c}_\cH^2.
\]
If moreover $c\in\cH_\lambda$ for some $\lambda\in(0,1)$, then $\varphi_c|_{\partial E}=\beta(c)$.
\item Let $G$ be holomorphic on $\Om$ and continuous on $\conj\Om$, with $G(\infty)=0$. Then there is $c\in\cH$ such that $G=\varphi_c$ on $\Om$ and $G|_{\partial E}=\beta(c)$ in $L^2(\partial E)$.
\end{enumerate}
\end{lemma}

\begin{proof}
(1) The norm identity follows from the orthonormality of $\{e^\pm_{j,l}\}$ on each circle:
\[
\norm{\beta(c)}^2=\sum_j\Big(\sum_k|c_{j,k}|^2+\sum_l|(\cK c)_{j,l}|^2\Big)=\norm{c}_\cH^2+\norm{\cK c}_\cH^2.
\]
Next we note that, for every $c\in\cH$, every $i\ne j$ and every $\zeta\in\Dbar_j$,
\[
\sum_kc_{i,k}\,\varphi_{i,k}(\zeta)=\sum_kc_{i,k}\sum_l(K_{ji})_{lk}\,e^-_{j,l}(\zeta)=\sum_l(K_{ji}c_i)_l\,e^-_{j,l}(\zeta),
\]
by \eqref{eq:reexp}, and that the double series converges absolutely, uniformly in $\zeta\in\Dbar_j$. Indeed, $|e^-_{j,l}(\zeta)|\le r_j^{-1/2}$ on $\Dbar_j$, and the binomial series gives $\sum_l|(K_{ji})_{lk}|\,r_j^{-1/2}=r_i^{-1/2}\big(r_i/(|z_i-z_j|-r_j)\big)^k$, which is summable against $|c_{i,k}|$ for every $c\in\cH$, by the Cauchy--Schwarz inequality, since $r_i/(|z_i-z_j|-r_j)<1$. This justifies the interchange of the two sums.

Now let $c\in\cH_\lambda$ with $\lambda<1$, and fix $j$. On $\partial D_j$ the terms of $\varphi_c$ with first index $j$ give $\sum_kc_{j,k}e^+_{j,k}$, a series that converges absolutely and uniformly on $\partial D_j$ because $c\in\cH_\lambda$. Summing the identity above over $i\ne j$, we get $\varphi_c=\sum_kc_{j,k}e^+_{j,k}+\sum_l(\cK c)_{j,l}e^-_{j,l}$ on $\partial D_j$, where both series converge absolutely and uniformly. A uniformly convergent expansion in an orthonormal basis coincides with the $L^2$-expansion; hence $\varphi_c=\beta(c)$ on $\partial D_j$.

(2) \emph{Step 1: a Cauchy decomposition.} For $z\notin\partial E$ put
\[
G_j(z):=\frac{i}{2\pi}\int_{\partial D_j}\frac{G(\zeta)}{\zeta-z}\,d\zeta,\qquad j=1,\dots,n.
\]
We claim that
\begin{equation}\label{eq:cauchy-decomp}
G=\sum_{j=1}^nG_j\ \text{ on }\Om\setminus\{\infty\},\qquad \sum_{j=1}^nG_j=0\ \text{ on each } D_k.
\end{equation}
Let $z\in\Om\setminus\{\infty\}$. For small $\rho>0$ and large $R$, we apply Cauchy's integral formula to $G$ on the region $\{|\zeta|<R\}\setminus\bigcup_j\Dbar(z_j,r_j+\rho)$. As $R\to\infty$, the integral over $|\zeta|=R$ tends to $2\pi i\,G(\infty)=0$. As $\rho\to0$, the integrals over the circles $|\zeta-z_j|=r_j+\rho$ tend to the integrals over $\partial D_j$, because $G$ is uniformly continuous on $\conj\Om$ near $\partial E$. These circles are traversed clockwise in the positively oriented boundary of the region, and $-1/(2\pi i)=i/(2\pi)$; this gives the first identity in \eqref{eq:cauchy-decomp}. For $z\in D_k$ the point $z$ lies outside the region, and the same argument with Cauchy's theorem in place of Cauchy's formula gives the second identity.

\emph{Step 2: the Laurent coefficients.} Fix $j$. On $\partial D_j$ we have $d\zeta=i(\zeta-z_j)r_j^{-1}ds$ and $\conj{\zeta-z_j}=r_j^2/(\zeta-z_j)$, so that
\[
\conj{e^+_{j,k}(\zeta)}=r_j^{-k-1/2}(\zeta-z_j)^k,\qquad \conj{e^-_{j,l}(\zeta)}=r_j^{l-3/2}(\zeta-z_j)^{1-l}.
\]
For $|z-z_j|>r_j$ we expand $\frac{1}{\zeta-z}=-\sum_{k\ge1}(\zeta-z_j)^{k-1}(z-z_j)^{-k}$, and for $|z-z_j|<r_j$ we expand $\frac{1}{\zeta-z}=\sum_{l\ge1}(z-z_j)^{l-1}(\zeta-z_j)^{-l}$. Integrating term by term and using the two formulas above, we find
\begin{equation}\label{eq:Gj}
G_j(z)=\sum_{k\ge1}c_{j,k}\,\varphi_{j,k}(z)\quad(|z-z_j|>r_j),\qquad G_j(z)=-\sum_{l\ge1}\ip{G}{e^-_{j,l}}_{\partial D_j}e^-_{j,l}(z)\quad(|z-z_j|<r_j),
\end{equation}
where $c_{j,k}:=\ip{G}{e^+_{j,k}}_{\partial D_j}$. For instance, for $|z-z_j|>r_j$,
\[
G_j(z)=\sum_{k\ge1}(z-z_j)^{-k}\,\frac{1}{2\pi}\int_{\partial D_j}G(\zeta)\,\frac{(\zeta-z_j)^k}{r_j}\,ds=\sum_{k\ge1}(z-z_j)^{-k}\,r_j^{k-1/2}\,c_{j,k},
\]
and the second formula in \eqref{eq:Gj} is obtained in the same way. By Bessel's inequality $c_j\in\ell^2(\N)$, so $c\in\cH$, and by \eqref{eq:cauchy-decomp} we have $G=\varphi_c$ on $\Om$.

\emph{Step 3: the coefficients inside the disks.} Fix $j$. By \eqref{eq:cauchy-decomp}, $G_j=-\sum_{i\ne j}G_i$ on $D_j$. For $i\ne j$, the function $G_i=\sum_kc_{i,k}\varphi_{i,k}$ equals $\sum_l(K_{ji}c_i)_le^-_{j,l}$ on $D_j$, by the identity proved in (1), which holds for every $c\in\cH$ and every point of $\Dbar_j$. Hence $G_j=-\sum_l(\cK c)_{j,l}e^-_{j,l}$ on $D_j$. Both this series and the second series in \eqref{eq:Gj} are power series in $z-z_j$, since $e^-_{j,l}(z)=r_j^{1/2-l}(z-z_j)^{l-1}$. Comparing their coefficients gives $\ip{G}{e^-_{j,l}}_{\partial D_j}=(\cK c)_{j,l}$ for all $l$. Together with $\ip{G}{e^+_{j,k}}_{\partial D_j}=c_{j,k}$, this shows that $G|_{\partial D_j}$ and $\beta(c)|_{\partial D_j}$ have the same coefficients with respect to the orthonormal basis $\{e^\pm_{j,l}\}$. Hence they are equal in $L^2(\partial D_j)$.
\end{proof}

\smallskip\noindent\emph{The Hardy space.} We define
\[
E^2_0(\Om):=\{\varphi_c:c\in\cH\},\qquad \ip{\varphi_c}{\varphi_{c'}}:=\ip{\beta(c)}{\beta(c')}=\ip{\cB c}{c'}_\cH,\qquad\text{where}\quad \cB:=I+\cK^*\cK.
\]
The second expression for the inner product follows from Lemma~\ref{lem:hardy}(1) by polarization, and the inner product is well defined because $c\mapsto\varphi_c$ is injective (part~(1) of the next lemma). We identify $\varphi_c\in E^2_0(\Om)$ with its boundary function $\beta(c)$; thus $\ip{G}{h}:=\ip{\beta(c)}{h}$ for $G=\varphi_c$ and $h\in L^2(\partial E)$. By Lemma~\ref{lem:hardy}, this agrees with the inner product of $L^2(\partial E)$ whenever $G$ is continuous on $\conj\Om$.

\begin{lemma}\label{lem:E20}
The following hold:
\begin{enumerate}[label=\textup{(\arabic*)}]
\item The map $c\mapsto\varphi_c$ is injective on $\cH$.
\item $E^2_0(\Om)$ is a Hilbert space, and $\norm{c}_\cH^2\le\norm{\varphi_c}^2\le(1+\norm{\cK}^2)\norm{c}_\cH^2$ for $c\in\cH$. Every function $G$ that is holomorphic on $\Om$, continuous on $\conj\Om$ and vanishes at $\infty$ belongs to $E^2_0(\Om)$, and $\norm{G}^2=\frac{1}{2\pi}\int_{\partial E}|G|^2ds$.
\item $\cB$ is invertible on $\cH$, and for every $\lambda\in(\lambda_0,1)$ the operator $\cB^{-1}$ maps $\cH_\lambda$ boundedly into itself.
\end{enumerate}
\end{lemma}

\begin{proof}
(1) Suppose that $\varphi_c\equiv0$ on $\Om$, and fix $j$. The function $h_j:=\sum_kc_{j,k}\varphi_{j,k}$ is holomorphic on $\Chat\setminus\Dbar_j$ and vanishes at $\infty$, while $-\sum_{i\ne j}\sum_kc_{i,k}\varphi_{i,k}$ is holomorphic on $\Chat\setminus\bigcup_{i\ne j}\Dbar_i$, which is a neighborhood of $\Dbar_j$. The two functions agree on $\Om$, the intersection of their domains, so together they define a holomorphic function on $\Chat$ that vanishes at $\infty$. By Liouville's theorem this function is identically zero. Thus $h_j\equiv0$, and by the uniqueness of Laurent coefficients $c_j=0$.

(2) By definition, $\norm{\varphi_c}^2=\ip{\cB c}{c}_\cH=\norm{c}_\cH^2+\norm{\cK c}_\cH^2$, which gives the two inequalities. Hence, by (1), $c\mapsto\varphi_c$ is a linear bijection of $\cH$ onto $E^2_0(\Om)$ that carries $\norm{\cdot}_\cH$ to an equivalent norm, and $E^2_0(\Om)$ is complete. The last assertion is Lemma~\ref{lem:hardy}(2).

(3) Since $\cB\ge I$, it is invertible and $\norm{\cB^{-1}}\le1$. Let $y\in\cH_\lambda$. Then $\cB^{-1}y=y-\cK^*\cK\cB^{-1}y$, and by Lemma~\ref{lem:K}(2) there is a constant $C$ such that
\[
\norm{\cK^*\cK\cB^{-1}y}_\lambda\le C\norm{\cK\cB^{-1}y}_\cH\le C\norm{\cK}\,\norm{y}_\cH\le C\norm{\cK}\,\norm{y}_\lambda,
\]
where we used $\norm{y}_\cH\le\norm{y}_\lambda$ (as $\lambda<1$). Hence $\norm{\cB^{-1}y}_\lambda\le(1+C\norm{\cK})\norm{y}_\lambda$.
\end{proof}

We shall often use the following algebraic consequences of the antisymmetry $\cK^T=-\cK$. Since $\cK^*=\conj{\cK}^{\,T}$, we have $\conj{\cK}=(\cK^T)^*=-\cK^*$, and therefore
\begin{equation}\label{eq:Kalg}
\conj{\cB}=\cB^T=I+\cK\cK^*,\qquad (\cK\cB^{-1})^T=-\cK\cB^{-1},\qquad \conj{\cK\cB^{-1}}=-\cK^*(I+\cK\cK^*)^{-1}.
\end{equation}
For the second identity note that $(\cK\cB^{-1})^T=(\cB^T)^{-1}\cK^T=-(I+\cK\cK^*)^{-1}\cK=-\cK(I+\cK^*\cK)^{-1}$, by the relation $\cK(I+\cK^*\cK)=(I+\cK\cK^*)\cK$. In particular, by Lemma~\ref{lem:K}(2), the operator $\conj{\cK\cB^{-1}}$ maps $\cH$ boundedly into $\cH_\lambda$ for every $\lambda\in(\lambda_0,1)$.

\subsection{The Szeg\H{o} and Garabedian kernels}\label{ssec:kernels}

Let $w\in\Om\setminus\{\infty\}$. Then $\rho(w):=\max_jr_j/|w-z_j|<1$, and the vector $\conj{\Phi(w)}$ lies in $\cH_\lambda$ for every $\lambda\in(\rho(w),1)$. We define
\begin{equation}\label{eq:SL}
S(z,w):=\Phi(z)^T\cB^{-1}\conj{\Phi(w)},\qquad L(z,w):=\frac{1}{z-w}-\Phi(z)^T\,\conj{\cK\cB^{-1}}\,\Phi(w).
\end{equation}
Fix $\lambda\in(\max\{\lambda_0,\rho(w)\},1)$. By Lemma~\ref{lem:E20}(3), the vector $s_w:=\cB^{-1}\conj{\Phi(w)}$ lies in $\cH_\lambda$, and by \eqref{eq:Kalg} so does $y_w:=-\conj{\cK\cB^{-1}}\Phi(w)$. Hence $S(\cdot,w)=\varphi_{s_w}$ and $L(\cdot,w)-1/(\cdot-w)=\varphi_{y_w}$ are holomorphic on the neighborhood $U_\lambda$ of $\conj\Om$ and vanish at $\infty$. The function $S$ is the \emph{Szeg\H{o} kernel} of $\Om$, and $L$ is its \emph{Garabedian kernel}.

Parts (1)--(3) of the next proposition are classical; see Garabedian~\cite{Gar49} and, for the boundary relation \eqref{eq:SLbdry}, \cite[Chapter~7]{Bel16}. We derive them from \eqref{eq:SL}, which is also the basis of part~(4).

\begin{proposition}\label{prop:kernels}
Let $S$ and $L$ be defined by \eqref{eq:SL}. Then the following hold:
\begin{enumerate}[label=\textup{(\arabic*)}]
\item For every $w\in\Om\setminus\{\infty\}$, $S(\cdot,w)\in E^2_0(\Om)$ and $G(w)=\ip{G}{S(\cdot,w)}$ for all $G\in E^2_0(\Om)$. Moreover, $S(z,w)=\conj{S(w,z)}$ for all $z,w\in\Om\setminus\{\infty\}$.
\item For every $w\in\Om\setminus\{\infty\}$, $L(\cdot,w)-1/(\cdot-w)\in E^2_0(\Om)$. Moreover, $L(z,w)=-L(w,z)$ for all $z\ne w$ in $\Om\setminus\{\infty\}$.
\item For all $w\in\Om\setminus\{\infty\}$ and $\zeta\in\partial E$,
\begin{equation}\label{eq:SLbdry}
\conj{S(\zeta,w)}=i\,L(\zeta,w)\,\tau(\zeta).
\end{equation}
\item Let $r^0$ be admissible, and let $W\subset\Om_{r^0}\setminus\{\infty\}$ be a compact set. Then there exist $\lambda\in(0,1)$, a neighborhood $\cV$ of $r^0$ in $\R^n$ consisting of admissible radii, and an open neighborhood $W'$ of $W$ such that, with $U:=\{z\in\Chat:|z-z_j|>\lambda r_j^0\text{ for all } j\}$, we have $W'\subset\Om_r\setminus\{\infty\}$ and $\conj{\Om_r}\subset U$ for all $r\in\cV$, and the functions $(r,z,w)\mapsto S_r(z,w)$ and $(r,z,w)\mapsto L_r(z,w)-1/(z-w)$ are real-analytic on $\cV\times U\times W'$ and holomorphic in $z\in U$; near $z=\infty$ both properties refer to the coordinate $1/z$.
\end{enumerate}
\end{proposition}

\begin{proof}
Fix $w\in\Om\setminus\{\infty\}$, and let $\lambda$, $s_w$ and $y_w$ be as above.

(1) We have $S(\cdot,w)=\varphi_{s_w}\in E^2_0(\Om)$. Let $c\in\cH$. Since $\cB$ is self-adjoint,
\[
\varphi_c(w)=\ip{c}{\conj{\Phi(w)}}_\cH=\ip{\cB c}{\cB^{-1}\conj{\Phi(w)}}_\cH=\ip{\varphi_c}{\varphi_{s_w}}=\ip{\varphi_c}{S(\cdot,w)}.
\]
The Hermitian symmetry $S(z,w)=\conj{S(w,z)}$ follows from $(\cB^{-1})^*=\cB^{-1}$.

(2) We have $L(\cdot,w)-1/(\cdot-w)=\varphi_{y_w}\in E^2_0(\Om)$. By \eqref{eq:Kalg} the operator $\cK\cB^{-1}$ is antisymmetric, and hence so is $\conj{\cK\cB^{-1}}$. Thus $\Phi(z)^T\conj{\cK\cB^{-1}}\Phi(w)$ is antisymmetric in $(z,w)$; since $1/(z-w)$ is antisymmetric too, so is $L$.

(3) Fix $j$, and write $s:=s_w$ and $y:=y_w$, so that $s,y\in\cH_\lambda$ with $\lambda<1$. Note that $y=-\conj{\cK s}$. By Lemma~\ref{lem:hardy}(1), on $\partial D_j$ we have
\[
S(\cdot,w)=\sum_ks_{j,k}e^+_{j,k}+\sum_l(\cK s)_{j,l}e^-_{j,l}.
\]
For $\zeta\in\partial D_j$ we have $|\zeta-z_j|<|w-z_j|$, and hence $\frac{1}{\zeta-w}=-\sum_{l\ge1}\frac{(\zeta-z_j)^{l-1}}{(w-z_j)^l}=-\sum_l\varphi_{j,l}(w)e^-_{j,l}(\zeta)$, the series converging uniformly on $\partial D_j$. Hence, again by Lemma~\ref{lem:hardy}(1),
\[
L(\cdot,w)=\sum_ky_{j,k}e^+_{j,k}+\sum_l\big((\cK y)_{j,l}-\varphi_{j,l}(w)\big)e^-_{j,l}\qquad\text{on }\partial D_j.
\]
To compare the two sides of \eqref{eq:SLbdry} we use the relations
\begin{gather*}
\conj{e^+_{j,k}}=e^-_{j,k+1},\qquad \conj{e^-_{j,1}}=e^-_{j,1},\qquad \conj{e^-_{j,l}}=e^+_{j,l-1}\ \ (l\ge2),\\
\tau e^+_{j,1}=ie^-_{j,1},\qquad \tau e^+_{j,k}=ie^+_{j,k-1}\ \ (k\ge2),\qquad \tau e^-_{j,l}=ie^-_{j,l+1},
\end{gather*}
which follow from the formulas in polar coordinates. Comparing the coefficients of $e^-_{j,1}$ and of $e^+_{j,m}$ ($m\ge1$) on the two sides of \eqref{eq:SLbdry} gives $\conj{(\cK s)_{j,l}}=-y_{j,l}$ for all $l\ge1$, and comparing the coefficients of $e^-_{j,m+1}$ ($m\ge1$) gives $\conj{s_{j,m}}=\varphi_{j,m}(w)-(\cK y)_{j,m}$. Hence \eqref{eq:SLbdry} holds on $\partial D_j$ for all $j$ if
\[
y=-\conj{\cK s}\qquad\text{and}\qquad \cK y=\Phi(w)-\conj s.
\]
The first identity holds by the definition of $y$. For the second, $\cK y=-\cK\conj{\cK}\,\conj s=\cK\cK^*\conj s$ by \eqref{eq:Kalg}, so the second identity is equivalent to $(I+\cK\cK^*)\conj s=\Phi(w)$, i.e., to $\conj{\cB s}=\Phi(w)$ (again by \eqref{eq:Kalg}), which holds by the definition of $s$.

(4) Let $W_1$ be a compact neighborhood of $W$ in $\Om_{r^0}\setminus\{\infty\}$, and let $W'$ be its interior. We write $\lambda_0(r)$ for the number $\lambda_0$ of $\Om_r$. Fix $\lambda_1$ and $\lambda$ with
\[
\max\Big\{\lambda_0(r^0),\ \max_{w\in W_1,\,1\le j\le n}\frac{r^0_j}{|w-z_j|}\Big\}<\lambda_1<\lambda<1.
\]

\emph{Step 1: complexified operators.} We complexify the radii. For $r$ in a small neighborhood $\cV_\C$ of $r^0$ in $\C^n$ we define $\cK(r)$ by \eqref{eq:reexp}, with $r_j^{k-1/2}:=\exp\big((k-\tfrac12)\operatorname{Log}r_j\big)$, and we put
\[
\cK^\sharp(r):=\big(\conj{\cK(\conj r)}\big)^T,
\]
so that $\cK^\sharp(r)=\cK(r)^*$ for real $r$. The entries of $\cK(r)$ and of $\cK^\sharp(r)$ are holomorphic in $r$. The antisymmetry in Lemma~\ref{lem:K}(1) is an algebraic identity that holds for all $r$, so $\cK(r)^T=-\cK(r)$, and consequently $\conj{\cK(\conj r)}=-\cK^\sharp(r)$. Since $|r_j^{k-1/2}|=|r_j|^{k-1/2}$, the estimate \eqref{eq:rowbound} holds for the entries of $\cK(r)$ with each $r_j$ replaced by $\sup_{\cV_\C}|r_j|$. If $\cV_\C$ is so small that $\sup_{\cV_\C}|r_i|/\big(|z_i-z_j|-\sup_{\cV_\C}|r_j|\big)<\lambda_1$ for all $i\ne j$, it follows that
\[
\sum_{k,l}\sup_{r\in\cV_\C}|(K_{ji}(r))_{lk}|^2<\infty\qquad\text{and}\qquad\sum_{k,l}\lambda_1^{-2k}\sup_{r\in\cV_\C}|(K_{ji}(r))_{lk}|^2<\infty
\]
for all $i\ne j$. Hence the finite sections of $\cK(r)$ and of $\cK^\sharp(r)$, which are holomorphic in $r$, converge uniformly on $\cV_\C$ in the Hilbert--Schmidt norm, respectively in the norm of operators from $\cH$ to $\cH_{\lambda_1}$. Therefore $r\mapsto\cK(r)$ is holomorphic into the Hilbert--Schmidt operators on $\cH$, and $r\mapsto\cK^\sharp(r)$ is holomorphic into the bounded operators from $\cH$ to $\cH_{\lambda_1}$.

\emph{Step 2: inverting $\cB(r)$.} The operator $\cB(r):=I+\cK^\sharp(r)\cK(r)$ depends holomorphically on $r$, and $\cB(r^0)\ge I$ is invertible. Hence, after shrinking $\cV_\C$, $\cB(r)$ is invertible for $r\in\cV_\C$, and $r\mapsto\cB(r)^{-1}$ is holomorphic. Moreover, $\cB(r)^{-1}$ maps $\cH_{\lambda_1}$ into itself, holomorphically in $r$: indeed, as in the proof of Lemma~\ref{lem:E20}(3),
\[
\cB(r)^{-1}|_{\cH_{\lambda_1}}=I-\cK^\sharp(r)\,\big[\cK(r)\cB(r)^{-1}\big]\,\iota,
\]
where $\iota\colon\cH_{\lambda_1}\to\cH$ is the inclusion, and each factor is holomorphic in $r$. In the same way, $I+\cK(r)\cK^\sharp(r)$ is invertible, with holomorphic inverse, for $r$ near $r^0$.

\emph{Step 3: the Szeg\H{o} kernel.} By the choice of $\lambda_1$ and the compactness of $W_1$, after shrinking $\cV_\C$ we have $|r_j|/|w-z_j|\le\lambda'$ for some $\lambda'<\lambda_1$ and all $r\in\cV_\C$, $w\in W_1$ and $j$. Hence the vector with entries $r_j^{k-1/2}\,\conj{(w-z_j)}^{\,-k}$ lies in $\cH_{\lambda_1}$, with norm bounded uniformly for $w\in W_1$ and $r\in\cV_\C$, and it depends holomorphically on $(r,\conj w)\in\cV_\C\times W'$. After shrinking $\cV_\C$ once more, we may also assume that $\lambda_1|r_j|<\lambda'' \lambda r^0_j$ for some $\lambda''<1$ and all $r\in\cV_\C$ and $j$. Then, for $c\in\cH_{\lambda_1}$, the pairing $\Phi_r(z)^Tc$, where $\Phi_r(z)$ has the entries $r_j^{k-1/2}(z-z_j)^{-k}$, converges absolutely and uniformly for $z\in U$ and $r\in\cV_\C$, by the Cauchy--Schwarz estimate preceding Lemma~\ref{lem:hardy} with each $r_j$ replaced by $|r_j|$. This gives a holomorphic extension of $S_r(z,w)$ in the variables $(r,z,\conj w)\in\cV_\C\times U\times W'$. Restricting to real $r$, we see that $S_r(z,w)$ is real-analytic in $(r,z,w)$ and holomorphic in $z$.

\emph{Step 4: the Garabedian kernel.} By the bound $|r_j|/|w-z_j|\le\lambda'$ of Step~3, the vector $\Phi_r(w)$ lies in $\cH$ and depends holomorphically on $(r,w)\in\cV_\C\times W'$. For real $r$, \eqref{eq:Kalg} gives $\conj{\cK\cB^{-1}}\,\Phi(w)=-\cK^*(I+\cK\cK^*)^{-1}\Phi(w)$. Its holomorphic extension
\[
-\cK^\sharp(r)\big(I+\cK(r)\cK^\sharp(r)\big)^{-1}\Phi_r(w)
\]
lies in $\cH_{\lambda_1}$, because $\cK^\sharp(r)$ maps $\cH$ into $\cH_{\lambda_1}$, and it depends holomorphically on $(r,w)\in\cV_\C\times W'$. Pairing it with $\Phi_r(z)$ as in Step~3 gives the holomorphic extension of $L_r(z,w)-1/(z-w)$. Finally, near $z=\infty$ every $\varphi_{j,k}(z)=r_j^{k-1/2}t^k(1-z_jt)^{-k}$, $t=1/z$, is holomorphic in $t$, so the same argument gives holomorphy in the coordinate $1/z$.

It remains to choose $\cV$. Let $\cV$ be a neighborhood of $r^0$ in $\R^n$ contained in $\cV_\C\cap\R^n$ and consisting of admissible radii $r$ with $r_j>\lambda r^0_j$ for all $j$ and $W_1\subset\Om_r$. Then $\conj{\Om_r}\subset U$ and $W'\subset W_1\subset\Om_r\setminus\{\infty\}$ for $r\in\cV$, and the assertions of~(4) follow from Steps~3 and~4.
\end{proof}

\subsection{The Garabedian function and the Ahlfors function}\label{ssec:qH}

Let $v\in\cH$ be the vector with entries $v_{j,1}:=r_j^{1/2}$ and $v_{j,k}:=0$ for $k\ge2$, let $u:=\cB^{-1}v$, and define
\begin{equation}\label{eq:qH}
H(z):=\Phi(z)^Tu,\qquad q(z):=1+\Phi(z)^T\conj{\cK u}.
\end{equation}
The vector $v$ has finite support, so $v\in\cH_\lambda$ for all $\lambda$. Hence, for $\lambda\in(\lambda_0,1)$, we have $u\in\cH_\lambda$ by Lemma~\ref{lem:E20}(3), and $\conj{\cK u}=-\cK^*\conj u\in\cH_\lambda$ by \eqref{eq:Kalg} and Lemma~\ref{lem:K}(2). Thus $H=\varphi_u$ and $q-1=\varphi_{\conj{\cK u}}$ are holomorphic on the neighborhood $U_\lambda$ of $\conj\Om$, and $H(\infty)=0$, $q(\infty)=1$. By part~(1) of the next lemma, $H(z)=\lim_{a\to\infty}\conj a\,S(z,a)$ and $q(z)=-\lim_{a\to\infty}a\,L(z,a)$. Accordingly, we call $H$ the \emph{Szeg\H{o} kernel of $\Om$ with base point $\infty$}. The function $q^2/(2\pi i)$ is the Garabedian function of $E$ in the classical normalization (see \cite{Smi74,YR13}); for brevity, we call $q$ itself the \emph{Garabedian function of $\Om$}. When the radii vary, we write $v(r)$, $\cB(r)$, $H_r$ and $q_r$ for the objects associated with $\Om_r$.

\begin{lemma}\label{lem:qH}
Let $q$ and $H$ be defined by \eqref{eq:qH}. Then the following hold:
\begin{enumerate}[label=\textup{(\arabic*)}]
\item Let $\mu\in(\lambda_0,1)$. Then, as $a\to\infty$, $\conj a\,S(z,a)\to H(z)$ locally uniformly on $U_\mu$, and $-a\,L(z,a)\to q(z)$ locally uniformly on $U_\mu\setminus\{\infty\}$. In both cases the convergence holds together with all derivatives with respect to $z$, taken in the coordinate $1/z$ near $\infty$. In particular, $a\,L(a,z)\to q(z)$ for every $z\in\Om\setminus\{\infty\}$.
\item For every $\zeta\in\partial E$,
\begin{equation}\label{eq:qHbdry}
\conj{H(\zeta)}=-i\,q(\zeta)\,\tau(\zeta),\qquad \conj{q(\zeta)}=-i\,H(\zeta)\,\tau(\zeta).
\end{equation}
In particular, $|q|=|H|$ on $\partial E$.
\item $q-1\in E^2_0(\Om)$, and $\ip{G}{q}=0$ for every $G\in E^2_0(\Om)$.
\item $\norm{q}^2=\norm{H}^2=\lim_{z\to\infty}zH(z)=\ip{\cB^{-1}v}{v}_\cH$.
\item Let $r^0$ be admissible. Then there exist $\lambda\in(0,1)$ and a neighborhood $\cV$ of $r^0$ in $\R^n$, consisting of admissible radii, such that, with $U:=\{z\in\Chat:|z-z_j|>\lambda r_j^0\text{ for all } j\}$, the functions $(r,z)\mapsto H_r(z)$ and $(r,z)\mapsto q_r(z)$ are real-analytic on $\cV\times U$ and holomorphic in $z\in U$, where near $z=\infty$ both properties refer to the coordinate $1/z$, and the function $r\mapsto\ip{\cB(r)^{-1}v(r)}{v(r)}_\cH$ is real-analytic on $\cV$.
\end{enumerate}
\end{lemma}

\begin{proof}
(1) Choose $\lambda\in(\lambda_0,\mu)$. As $a\to\infty$, we have $a\Phi(a)\to v$ in $\cH_\lambda$. Indeed,
\[
a\,\varphi_{j,k}(a)=r_j^{1/2}\,\frac{a}{a-z_j}\Big(\frac{r_j}{a-z_j}\Big)^{k-1}
\]
tends to $r_j^{1/2}$ for $k=1$ and to $0$ for $k\ge2$, and for large $|a|$ its modulus is at most $2r_j^{1/2}(r_j/|a-z_j|)^{k-1}$, which gives the convergence in $\cH_\lambda$. Since $v$ is real,
\[
\conj a\,S(z,a)=\Phi(z)^T\cB^{-1}\conj{a\Phi(a)}=\varphi_{\cB^{-1}\conj{a\Phi(a)}}(z),
\]
and $\cB^{-1}\conj{a\Phi(a)}\to\cB^{-1}v=u$ in $\cH_\lambda$, because $\cB^{-1}$ is bounded on $\cH_\lambda$ (Lemma~\ref{lem:E20}(3)). By the estimate $\sup_{U_\mu}|\varphi_c|\le C_{\lambda,\mu}\norm{c}_\lambda$, it follows that $\conj aS(z,a)\to\varphi_u(z)=H(z)$ uniformly on $U_\mu$. Since these functions are holomorphic on $U_\mu$, all derivatives converge locally uniformly as well.

Next, by \eqref{eq:SL}, for $a\in\Om\setminus\{\infty\}$ with $|a|$ large and $z\in U_\mu\setminus\{a,\infty\}$,
\[
-a\,L(z,a)=\frac{a}{a-z}+\Phi(z)^T\,\conj{\cK\cB^{-1}}\,\big(a\Phi(a)\big).
\]
Since $\conj{\cK\cB^{-1}}$ maps $\cH$ boundedly into $\cH_\lambda$, the second term converges to $\Phi(z)^T\conj{\cK\cB^{-1}}v$ uniformly on $U_\mu$, and the first term converges to $1$ locally uniformly on $\C$; in both cases all derivatives converge locally uniformly. Since $v$ is real, $\conj{\cK\cB^{-1}}v=\conj{\cK u}$, and so the limit is $q(z)$. The last assertion follows from $L(a,z)=-L(z,a)$ for $z\in\Om\setminus\{a,\infty\}$ (Proposition~\ref{prop:kernels}(2)).

(2) Let $\zeta\in\partial E$. For large $|a|$ we have $a\in\Om$, and \eqref{eq:SLbdry} with $w=a$, multiplied by $a$, reads $a\,\conj{S(\zeta,a)}=i\,aL(\zeta,a)\,\tau(\zeta)$. As $a\to\infty$, the left side $\conj{\conj aS(\zeta,a)}$ tends to $\conj{H(\zeta)}$ and $aL(\zeta,a)$ tends to $-q(\zeta)$, by (1). This gives the first identity in \eqref{eq:qHbdry}. Taking complex conjugates and multiplying by $\tau$ (recall that $|\tau|=1$) gives the second.

(3) We have $q-1=\varphi_{\conj{\cK u}}\in E^2_0(\Om)$. Let first $G=\varphi_c$ with $c$ finitely supported. Then $G$ is holomorphic on $\Chat\setminus\{z_1,\dots,z_n\}$, so $GH$ is holomorphic on a neighborhood of $\conj\Om$ and $GH=O(z^{-2})$ at $\infty$. By \eqref{eq:qHbdry}, $d\zeta=\tau\,ds$ and \eqref{eq:residue},
\[
\ip{G}{q}=\frac{1}{2\pi}\int_{\partial E}G\,(-iH\tau)\,ds=-\frac{i}{2\pi}\int_{\partial E}GH\,d\zeta=0.
\]
Since finitely supported vectors are dense in $\cH$ and $c\mapsto\ip{\beta(c)}{q}$ is continuous on $\cH$ (by Lemma~\ref{lem:hardy}(1)), the identity holds for all $G\in E^2_0(\Om)$.

(4) By (2), $|H|=|q|$ on $\partial E$, so $\norm{H}=\norm{q}$. Next, $\norm{H}^2=\ip{\cB u}{u}_\cH=\ip{v}{u}_\cH$. Moreover, since $z\Phi(z)\to v$ in $\cH$ as $z\to\infty$ (see the proof of (1)),
\[
zH(z)=\sum_{j,k}u_{j,k}\,z\varphi_{j,k}(z)\longrightarrow\sum_ju_{j,1}r_j^{1/2}=\ip{u}{v}_\cH\qquad(z\to\infty).
\]
Since $\ip{v}{u}_\cH=\norm{H}^2$ is real, $\ip{u}{v}_\cH=\ip{v}{u}_\cH$, and $\ip{u}{v}_\cH=\ip{\cB^{-1}v}{v}_\cH$.

(5) Fix a point $w_0\in\Om_{r^0}\setminus\{\infty\}$, and let $\lambda_1$, $\lambda$ and $\cV_\C$ be as in the proof of Proposition~\ref{prop:kernels}(4), with $W=\{w_0\}$; let $\cV$ and $U$ be as there. The vector $v(r)$ with entries $v_{j,1}(r)=r_j^{1/2}$ and $v_{j,k}(r)=0$ for $k\ge2$ is holomorphic in $r\in\cV_\C$, with values in $\cH_{\lambda_1}$. By Steps~1 and~2 of that proof,
\[
u(r):=\cB(r)^{-1}v(r)\qquad\text{and}\qquad y(r):=-\cK^\sharp(r)\big(I+\cK(r)\cK^\sharp(r)\big)^{-1}v(r)
\]
are holomorphic in $r\in\cV_\C$, with values in $\cH_{\lambda_1}$. For real $r$, $u(r)$ is the vector $u$ of $\Om_r$, and, by \eqref{eq:Kalg} and since $v(r)$ is real, $y(r)=\conj{\cK\cB^{-1}}\,v(r)=\conj{\cK u(r)}$, where $\cK=\cK(r)$ and $\cB=\cB(r)$. Pairing with $\Phi_r(z)$ as in Step~3 of that proof shows that $\Phi_r(z)^Tu(r)$ and $1+\Phi_r(z)^Ty(r)$ are holomorphic in $(r,z)\in\cV_\C\times U$ (in the coordinate $1/z$ near $\infty$); for real $r$ they are $H_r(z)$ and $q_r(z)$. Finally, for real $r$ we have $\ip{\cB(r)^{-1}v(r)}{v(r)}_\cH=\sum_jr_j^{1/2}u_{j,1}(r)$, and the right side is holomorphic in $r\in\cV_\C$.
\end{proof}

\begin{remark}\label{rem:qlimit}
The limits for $q$ in Lemma~\ref{lem:qH}(1) do not hold near $z=\infty$. For example, for $\Om=\Chat\setminus\Dbar(0,1)$ we have $aL(a,z)=a/(a-z)$, which vanishes at $z=\infty$, whereas $q(\infty)=1$.
\end{remark}

To show that $q$ has no zeros, we transfer the problem to a bounded domain. Let $\Om'\subset\C$ be a bounded domain whose boundary consists of finitely many pairwise disjoint $C^\infty$ Jordan curves. We write $ds'$ for arc length on $\partial\Om'$ and $T'$ for the unit tangent vector of $\partial\Om'$ for which $\Om'$ lies on the left. Let $H^2(\partial\Om')$ be the Hardy space of $\Om'$, i.e., the closure in $L^2(\partial\Om',ds'/2\pi)$ of the space $A^\infty(\Om')$ of functions that are holomorphic on $\Om'$ and $C^\infty$ on $\conj{\Om'}$. The Szeg\H{o} kernel $S'$ of $\Om'$ is the reproducing kernel of $H^2(\partial\Om')$ with respect to the inner product of $L^2(\partial\Om',ds'/2\pi)$, and $L'$ denotes the Garabedian kernel of $\Om'$ (see \cite{Bel16}), normalized so that $L'(\cdot,a)$ has residue $1$ at $a$. We shall use the following theorem of Bell.

\begin{result}[Bell, {\cite[Chapters~7 and~13]{Bel16}}]\label{res:bell}
Let $\Om'$, $T'$, $S'$ and $L'$ be as above. Then the following hold:
\begin{enumerate}[label=\textup{(\arabic*)}]
\item For each $a\in\Om'$, the functions $S'(\cdot,a)$ and $L'(\cdot,a)-(\cdot-a)^{-1}$ are holomorphic on $\Om'$ and extend continuously to $\conj{\Om'}$. Moreover, $S'(z,a)=\conj{S'(a,z)}$ for all $z,a\in\Om'$, and $L'(z,a)=-L'(a,z)$ for all $z\ne a$ in $\Om'$.
\item $\conj{S'(z,a)}=-i\,L'(z,a)\,T'(z)$ for all $z\in\partial\Om'$ and $a\in\Om'$.
\item $L'(z,a)\ne0$ for all $z,a\in\Om'$ with $z\ne a$, and $S'(z,a)\ne0$ for all $z\in\partial\Om'$ and $a\in\Om'$.
\end{enumerate}
\end{result}

In \cite{Bel16} the Szeg\H{o} kernel reproduces with respect to $ds'$ rather than $ds'/2\pi$, and the Garabedian kernel has residue $1/(2\pi)$; thus the kernels of \cite{Bel16} are $S'/(2\pi)$ and $L'/(2\pi)$. This change of normalization does not affect the statements above. The nonvanishing of $L'$ in~(3) is \cite[Theorem~13.1]{Bel16}, and the nonvanishing of $S'$ on $\partial\Om'$ is discussed in \cite[Chapters~13 and~27]{Bel16}; the relation~(2) is in \cite[Chapter~7]{Bel16}, and the regularity and symmetry in~(1) are established in \cite{Bel16} together with the construction of the two kernels.

As in Section~\ref{sec:intro}, we put
\[
\Psi_\Om:=|q|^2-|H|^2.
\]
The next lemma contains the classical facts that $q$ has no zeros on $\conj\Om$ and that $H/q$ is an Ahlfors function of $E$, i.e., an admissible function $f$ for $E$ with $f'(\infty)=\gamma(E)$; see Garabedian~\cite{Gar49} and, for bounded domains with smooth boundary, \cite[Chapter~13]{Bel16}. We give the proofs in our normalization.

\begin{lemma}\label{lem:Psi}
Let $q$ and $H$ be defined by \eqref{eq:qH}. Then the following hold:
\begin{enumerate}[label=\textup{(\arabic*)}]
\item $q$ has no zeros on $\conj\Om$. Consequently, the function $f:=H/q$ is holomorphic on a neighborhood of $\conj\Om$, and
\[
|f|=1\ \text{ on }\partial E,\qquad |f|<1\ \text{ on }\Om,\qquad f(\infty)=0.
\]
\item $\gamma(E)=\norm{q}^2=f'(\infty)$.
\item $\Psi_\Om=|q|^2(1-|f|^2)$ is positive on $\Om$ and vanishes on $\partial E$.
\item On $\partial E$ we have
\[
f'\ne0,\qquad \frac{f'\tau}{f}=-i|f'|,\qquad \partial_n\Psi_\Om=2|q|^2|f'|.
\]
\end{enumerate}
\end{lemma}

\begin{proof}
(1) \emph{Step 1: a M\"obius transformation.} Let $p:=z_1$ and $M(z):=1/(z-p)$. Then $\Om':=M(\Om)$ is a bounded domain bounded by $n$ circles, and $M(\infty)=0\in\Om'$. The function $\sqrt{M'(z)}:=i/(z-p)$ is a holomorphic, zero-free square root of $M'$ on a neighborhood of $\conj\Om\setminus\{\infty\}$, and $z\sqrt{M'(z)}\to i$ as $z\to\infty$. For a function $G'$ on $\Om'$ put $TG':=(G'\circ M)\sqrt{M'}$. If $G'\in A^\infty(\Om')$, then $TG'$ is holomorphic on $\Om$, continuous on $\conj\Om$ and vanishes at $\infty$. Hence $TG'\in E^2_0(\Om)$ by Lemma~\ref{lem:E20}(2), and $\norm{TG'}=\norm{G'}$, because $|M'|\,ds=ds'$. Thus $T$ extends to an isometry of $H^2(\partial\Om')$ into $E^2_0(\Om)$. This isometry is onto. Indeed, if $c\in\cH$ has finite support, then $(\varphi_c/\sqrt{M'})\circ M^{-1}$ is holomorphic on a neighborhood of $\conj{\Om'}$ (at $0=M(\infty)$ because $\varphi_c(\infty)=0$), so $\varphi_c$ lies in the range of $T$; and such $\varphi_c$ are dense in $E^2_0(\Om)$ by Lemma~\ref{lem:E20}(2). Since point evaluations are continuous on both spaces, $(TG')(z)=G'(Mz)\sqrt{M'(z)}$ for all $G'\in H^2(\partial\Om')$ and $z\in\Om\setminus\{\infty\}$. Comparing the reproducing kernels of the two spaces, we obtain
\[
S(z,w)=\sqrt{M'(z)}\,\conj{\sqrt{M'(w)}}\,S'(Mz,Mw)\qquad(z,w\in\Om\setminus\{\infty\}),
\]
and, since both sides are continuous in $z$ up to $\partial E$ (by the paragraph after \eqref{eq:SL} and by Result~\ref{res:bell}(1)), this holds also for $z\in\partial E$.

\emph{Step 2: the Garabedian kernel.} Fix $w\in\Om\setminus\{\infty\}$. By Result~\ref{res:bell}(1), the function $\ell(z):=\sqrt{M'(z)}\sqrt{M'(w)}\,L'(Mz,Mw)$ is holomorphic on $\Om\setminus\{w\}$ and continuous on $\conj\Om\setminus\{w\}$, it has a simple pole at $z=w$ with residue $1$, and it vanishes at $z=\infty$. It also satisfies \eqref{eq:SLbdry}. Indeed, $M$ preserves orientation and maps $\Om$ onto $\Om'$, so $M'(\zeta)\tau(\zeta)/|M'(\zeta)|=-T'(M\zeta)$ for $\zeta\in\partial E$, and $\conj{\sqrt{M'}}\,M'/|M'|=\sqrt{M'}$. Hence, by Step~1 and Result~\ref{res:bell}(2), for $\zeta\in\partial E$,
\[
\conj{S(\zeta,w)}=\conj{\sqrt{M'(\zeta)}}\sqrt{M'(w)}\,\big(-i\,L'(M\zeta,Mw)\big)\Big(-\frac{M'(\zeta)\tau(\zeta)}{|M'(\zeta)|}\Big)=i\,\ell(\zeta)\,\tau(\zeta).
\]
Now \eqref{eq:SLbdry} determines $L(\cdot,w)$ uniquely among such functions: the difference $h$ of two of them is holomorphic on $\Om$, continuous on $\conj\Om$ and vanishes at $\infty$, hence lies in $E^2_0(\Om)$ by Lemma~\ref{lem:E20}(2); moreover $ih\tau=0$ on $\partial E$, so $\norm{h}=0$ and $h=0$. Since $L(\cdot,w)$ is such a function (see the paragraph after \eqref{eq:SL}), we get
\[
L(z,w)=\sqrt{M'(z)}\sqrt{M'(w)}\,L'(Mz,Mw)\qquad(z\in\conj\Om\setminus\{w,\infty\}).
\]

\emph{Step 3: $q$ and $H$.} Let $z\in\Om\setminus\{\infty\}$. We let $a\to\infty$ in Lemma~\ref{lem:qH}(1) and use $a\sqrt{M'(a)}\to i$, $Ma\to0$, and the continuity of $S'(Mz,\cdot)$ and $L'(Mz,\cdot)$ at $0$, which follows from Result~\ref{res:bell}(1). By Steps~1 and~2,
\[
H(z)=\lim_{a\to\infty}\conj{a\sqrt{M'(a)}}\,\sqrt{M'(z)}\,S'(Mz,Ma),\qquad q(z)=-\lim_{a\to\infty}a\sqrt{M'(a)}\,\sqrt{M'(z)}\,L'(Mz,Ma),
\]
and therefore
\[
q(z)=-i\sqrt{M'(z)}\,L'(Mz,0),\qquad H(z)=-i\sqrt{M'(z)}\,S'(Mz,0).
\]
Both sides are continuous on $\conj\Om\setminus\{\infty\}$ (the right sides by Result~\ref{res:bell}(1)), so these formulas hold for $z\in\conj\Om\setminus\{\infty\}$.

\emph{Step 4: conclusion.} By Result~\ref{res:bell}(3), $L'(z',0)\ne0$ for $z'\in\Om'\setminus\{0\}$ and $S'(z',0)\ne0$ for $z'\in\partial\Om'$. Since $\sqrt{M'}$ has no zeros at finite points, Step~3 shows that $q\ne0$ on $\Om\setminus\{\infty\}$ and $H\ne0$ on $\partial E$. Since $|q|=|H|$ on $\partial E$ by \eqref{eq:qHbdry}, and $q(\infty)=1$, the function $q$ has no zeros on $\conj\Om$, and hence none on a neighborhood of $\conj\Om$. Therefore $f=H/q$ is holomorphic on a neighborhood of $\conj\Om$. By \eqref{eq:qHbdry}, $|f|=1$ on $\partial E$, and $f(\infty)=H(\infty)/q(\infty)=0$. In particular $f$ is not constant, and the maximum principle gives $|f|<1$ on $\Om$.

(2) Let $h$ be admissible for $E$. Then $hq^2$ is holomorphic on $\Om\setminus\{\infty\}$, and $h(z)q(z)^2=h'(\infty)/z+O(z^{-2})$ as $z\to\infty$, because $q(\infty)=1$. For small $\rho>0$ let $C_\rho$ be the union of the circles $|\zeta-z_j|=r_j+\rho$, $j=1,\dots,n$, oriented counterclockwise. By Cauchy's theorem on $\{|\zeta|<R\}\setminus\bigcup_j\Dbar(z_j,r_j+\rho)$, with $R$ large, and by the expansion at $\infty$,
\[
h'(\infty)=\frac{1}{2\pi i}\int_{C_\rho}h\,q^2\,d\zeta,\qquad\text{hence}\qquad |h'(\infty)|\le\frac{1}{2\pi}\int_{C_\rho}|q|^2\,|d\zeta|,
\]
since $|h|\le1$. Letting $\rho\to0$, and recalling that $q$ is continuous on a neighborhood of $\partial E$, we get $|h'(\infty)|\le\norm{q}^2$. Thus $\gamma(E)\le\norm{q}^2$. Conversely, by (1), $f$ is admissible for $E$, and $f'(\infty)=\lim_{z\to\infty}zH(z)/q(z)=\norm{q}^2$ by Lemma~\ref{lem:qH}(4). Hence $\gamma(E)=\norm{q}^2=f'(\infty)$.

(3) This is immediate from (1): $q\ne0$ on $\Om$, $1-|f|^2>0$ on $\Om$, and $|f|=1$ on $\partial E$.

(4) The function $\phi:=\log|f|$ is harmonic near $\partial E$ (as $f\ne0$ there), vanishes on $\partial E$ and is negative in $\Om$. By the Hopf lemma, $\partial_n\phi<0$ on $\partial E$. Since $\phi$ is constant along $\partial E$, its gradient is normal to $\partial E$, so $|\partial_n\phi|=|\nabla\phi|=|f'/f|=|f'|$. Hence $\partial_n\phi=-|f'|$, and $f'\ne0$ on $\partial E$. Near a point of $\partial E$ write $\log f=\phi+i\chi$. The frame $(\mathbf n,\tau)$ is positively oriented, since $\tau=i\mathbf n$; so the Cauchy--Riemann equations give $\partial_s\chi=\partial_n\phi$, where $\partial_s$ is the derivative along $\partial E$ with respect to arc length. Differentiating $\log f$ along $\partial E$, we get
\[
\frac{f'\tau}{f}=\frac{d}{ds}\log f=\partial_s\phi+i\,\partial_s\chi=i\,\partial_n\phi=-i|f'|.
\]
Finally, since $1-e^{2\phi}=0$ on $\partial E$,
\[
\partial_n\Psi_\Om=\partial_n\big(|q|^2(1-e^{2\phi})\big)=-|q|^2\,\partial_n\big(e^{2\phi}\big)=-2|q|^2\partial_n\phi=2|q|^2|f'|\qquad\text{on }\partial E.\qedhere
\]
\end{proof}

Part~(2) of Lemma~\ref{lem:Psi} is a special case of Garabedian's duality~\cite{Gar49}; see also \cite[Theorem~3.2]{YR13}. Together with Lemma~\ref{lem:qH}(4) and~(5), it shows that $r\mapsto\gamma(E_r)$ is real-analytic on the set of admissible radii.

\section{Variation formulas}\label{sec:variation}

In this section we compute how the kernels $S$ and $L$, and hence $q$, $H$, $\Psi_\Om$ and $\gamma(E)$, change when one radius varies. This gives the formula for $\partial\Psi_\Om(w)/\partial r_j$ in Theorem~\ref{thm:identity}(1) and the Hadamard formula for $\gamma$ (Corollary~\ref{cor:hadamard}).

\smallskip\noindent\emph{Setting.} Fix $j_0\in\{1,\dots,n\}$. For small real $\varepsilon$ let $\Om_\varepsilon$ be the circle domain with the same centers and with radii $r+\varepsilon e_{j_0}$, where $e_{j_0}$ is the $j_0$-th unit vector, and let $E_\varepsilon:=\Chat\setminus\Om_\varepsilon$. We write $\ip{\cdot}{\cdot}_\varepsilon$ for the inner product of Section~\ref{ssec:circle} on $\partial E_\varepsilon$, and $S_\varepsilon$, $L_\varepsilon$, $q_\varepsilon$, $H_\varepsilon$ and $\Psi_\varepsilon$ for the objects associated with $\Om_\varepsilon$. Let $z,w\in\Om\setminus\{\infty\}$. By Proposition~\ref{prop:kernels}(4), Lemma~\ref{lem:qH}(4),(5) and Lemma~\ref{lem:Psi}(2), the functions $\varepsilon\mapsto S_\varepsilon(z,w)$, $L_\varepsilon(z,w)$ (for $z\ne w$), $q_\varepsilon(w)$, $H_\varepsilon(w)$, $\Psi_\varepsilon(w)$ and $\gamma(E_\varepsilon)$ are real-analytic near $\varepsilon=0$. A dot denotes the derivative $\frac{d}{d\varepsilon}\big|_{\varepsilon=0}$, i.e., the partial derivative with respect to $r_{j_0}$ with the centers and the other radii fixed.

Variation formulas of Hadamard type for kernel functions go back to Schiffer~\cite{Sch46}; for the Szeg\H{o} kernel, see Komatsu~\cite{Kom85} and Murai~\cite{Mur92}. We give a proof in our normalization.

\begin{proposition}\label{prop:variation}
Let $X\in\{S,L\}$, and let $z,w\in\Om\setminus\{\infty\}$, where $z\ne w$ if $X=L$. Then
\begin{equation}\label{eq:variation}
\dot X(z,w)=\frac{1}{2\pi}\int_{\partial D_{j_0}}\Big(X(\zeta,w)\,L'(\zeta,z)-X'(\zeta,w)\,L(\zeta,z)\Big)\tau(\zeta)^2\,ds(\zeta).
\end{equation}
\end{proposition}

We compare $X_\varepsilon$ with $X$ by means of the reproducing property and the residue theorem in the smaller domain $\Om_\varepsilon$, $\varepsilon>0$. By the boundary relation \eqref{eq:SLbdry}, all boundary terms cancel except those on the moving circle, which are of order $\varepsilon$.

\begin{proof}
Since the derivative exists, it suffices to compute the right derivative. Fix $\varepsilon_0>0$ such that $r+\varepsilon_0e_{j_0}$ is admissible and $z,w\in\Om_{\varepsilon_0}$; then $z,w\in\Om_\varepsilon\subset\Om$ for $0<\varepsilon\le\varepsilon_0$. Parametrize $\partial D_{j_0}$ by arc length, $s\mapsto\zeta(s)$, $0\le s\le2\pi r_{j_0}$, and let
\[
\zeta_\varepsilon(s):=\zeta(s)+\varepsilon\,\mathbf n(\zeta(s)),
\]
which parametrizes the circle $\partial D(z_{j_0},r_{j_0}+\varepsilon)$ counterclockwise. By the paragraph after \eqref{eq:SL}, $S(\cdot,z)$ is holomorphic, and $L(\cdot,z)$ is meromorphic with its only pole at $z$, on a neighborhood $U_\lambda$ of $\conj\Om$. Since $\zeta_\varepsilon(s)\in U_\lambda\setminus\{z\}$ for $-(1-\lambda)r_{j_0}<\varepsilon\le\varepsilon_0$, the function
\[
A_z(s,\varepsilon):=\conj{S(\zeta_\varepsilon(s),z)}\,|\zeta_\varepsilon'(s)|-i\,L(\zeta_\varepsilon(s),z)\,\zeta_\varepsilon'(s)
\]
is defined and real-analytic for such $\varepsilon$ and all $s$. Since $\zeta_0'=\tau$ and $|\tau|=1$, the boundary relation \eqref{eq:SLbdry} says exactly that $A_z(s,0)=0$.

\emph{Step 1: an exact formula for the difference.} We claim that, for $0<\varepsilon\le\varepsilon_0$,
\begin{equation}\label{eq:step1}
X_\varepsilon(z,w)-X(z,w)=-\frac{1}{2\pi}\int_0^{2\pi r_{j_0}}X_\varepsilon(\zeta_\varepsilon(s),w)\,A_z(s,\varepsilon)\,ds,\qquad X\in\{S,L\}.
\end{equation}

\emph{The case $X=S$.} The function $S(\cdot,z)$ is holomorphic on a neighborhood of $\conj{\Om_\varepsilon}$ and vanishes at $\infty$, so it belongs to $E^2_0(\Om_\varepsilon)$ by Lemma~\ref{lem:E20}(2), applied to $\Om_\varepsilon$. The reproducing property in $\Om_\varepsilon$ (Proposition~\ref{prop:kernels}(1)) gives $S(w,z)=\ip{S(\cdot,z)}{S_\varepsilon(\cdot,w)}_\varepsilon$. Taking complex conjugates and using the Hermitian symmetry of $S$, we get
\[
S(z,w)=\frac{1}{2\pi}\int_{\partial E_\varepsilon}S_\varepsilon(\zeta,w)\,\conj{S(\zeta,z)}\,|d\zeta|.
\]
On the other hand, the function $\zeta\mapsto S_\varepsilon(\zeta,w)L(\zeta,z)$ is $O(\zeta^{-2})$ at $\infty$, and its only pole in $\Om_\varepsilon$ is at $\zeta=z$, with residue $S_\varepsilon(z,w)$. Hence \eqref{eq:residue} in $\Om_\varepsilon$ gives
\[
\frac{i}{2\pi}\int_{\partial E_\varepsilon}S_\varepsilon(\zeta,w)\,L(\zeta,z)\,d\zeta=S_\varepsilon(z,w).
\]
Subtracting the two identities, we get
\[
S(z,w)-S_\varepsilon(z,w)=\frac{1}{2\pi}\int_{\partial E_\varepsilon}S_\varepsilon(\zeta,w)\Big(\conj{S(\zeta,z)}\,|d\zeta|-iL(\zeta,z)\,d\zeta\Big).
\]
On the circles $\partial D_j$, $j\ne j_0$, which are common to $\partial E$ and $\partial E_\varepsilon$, the expression in parentheses vanishes by \eqref{eq:SLbdry}. On the remaining circle it equals $A_z(s,\varepsilon)\,ds$. This proves \eqref{eq:step1} for $X=S$.

\emph{The case $X=L$.} Now $z\ne w$. The function $\zeta\mapsto L_\varepsilon(\zeta,w)L(\zeta,z)$ is $O(\zeta^{-2})$ at $\infty$ and has two poles in $\Om_\varepsilon$: at $\zeta=w$, with residue $L(w,z)$, and at $\zeta=z$, with residue $L_\varepsilon(z,w)$. By \eqref{eq:residue} in $\Om_\varepsilon$ and the antisymmetry of $L$,
\[
\frac{i}{2\pi}\int_{\partial E_\varepsilon}L_\varepsilon(\zeta,w)\,L(\zeta,z)\,d\zeta=L(w,z)+L_\varepsilon(z,w)=L_\varepsilon(z,w)-L(z,w).
\]
Moreover, \eqref{eq:SLbdry} in $\Om_\varepsilon$ gives $L_\varepsilon(\zeta,w)\,|d\zeta|=-i\,\conj{S_\varepsilon(\zeta,w)\,d\zeta}$ on $\partial E_\varepsilon$. Hence
\[
\frac{1}{2\pi}\int_{\partial E_\varepsilon}L_\varepsilon(\zeta,w)\,\conj{S(\zeta,z)}\,|d\zeta|=\conj{\frac{i}{2\pi}\int_{\partial E_\varepsilon}S_\varepsilon(\zeta,w)\,S(\zeta,z)\,d\zeta}=0,
\]
by \eqref{eq:residue}, since $S_\varepsilon(\cdot,w)S(\cdot,z)$ is holomorphic on a neighborhood of $\conj{\Om_\varepsilon}$ and $O(\zeta^{-2})$ at $\infty$. Subtracting the last two identities and arguing as in the case $X=S$ gives \eqref{eq:step1} for $X=L$.

\emph{Step 2: the first-order term of $A_z$.} On $\partial D_{j_0}$ we have $\zeta_\varepsilon'=(1+\varepsilon\kappa)\tau$ and $\frac{d}{d\varepsilon}\zeta_\varepsilon=\mathbf n=-i\tau$. Since $A_z$ is real-analytic in $(s,\varepsilon)$ and $A_z(s,0)=0$, we have $A_z(s,\varepsilon)=\varepsilon\dot A_z(s)+O(\varepsilon^2)$ uniformly in $s$, where
\[
\dot A_z=i\,\conj{S'(\zeta,z)\,\tau}+\kappa\,\conj{S(\zeta,z)}-L'(\zeta,z)\,\tau^2-i\kappa\,L(\zeta,z)\,\tau.
\]
We simplify this by means of \eqref{eq:SLbdry}. First, $\kappa\conj{S(\zeta,z)}=i\kappa L(\zeta,z)\tau$. Second, differentiating \eqref{eq:SLbdry} along $\partial E$ with respect to $s$, and using $d\zeta/ds=\tau$ and $d\tau/ds=i\kappa\tau$, we get
\[
\conj{S'(\zeta,z)\,\tau}=iL'(\zeta,z)\,\tau^2-\kappa L(\zeta,z)\,\tau.
\]
Substituting both identities, we obtain
\[
\dot A_z=-2L'(\zeta,z)\,\tau^2-i\kappa L(\zeta,z)\,\tau=-L'(\zeta,z)\,\tau^2-\frac{d}{ds}\big(L(\zeta,z)\,\tau\big).
\]

\emph{Step 3: passing to the limit.} By Proposition~\ref{prop:kernels}(4), applied with $W=\{w\}$ (and, for $X=L$, to $L_\varepsilon(\zeta,w)-1/(\zeta-w)$), we have $X_\varepsilon(\zeta_\varepsilon(s),w)\to X(\zeta(s),w)$ uniformly in $s$ as $\varepsilon\to0^+$. Dividing \eqref{eq:step1} by $\varepsilon$ and letting $\varepsilon\to0^+$, we obtain from Step~2
\[
\dot X(z,w)=\frac{1}{2\pi}\int_{\partial D_{j_0}}X(\zeta,w)\Big(L'(\zeta,z)\,\tau^2+\frac{d}{ds}\big(L(\zeta,z)\,\tau\big)\Big)ds.
\]
Finally, we integrate the second term by parts over the closed curve $\partial D_{j_0}$, using $\frac{d}{ds}X(\zeta,w)=X'(\zeta,w)\,\tau$:
\[
\int_{\partial D_{j_0}}X(\zeta,w)\,\frac{d}{ds}\big(L(\zeta,z)\tau\big)\,ds=-\int_{\partial D_{j_0}}X'(\zeta,w)\,L(\zeta,z)\,\tau^2\,ds.
\]
This gives \eqref{eq:variation}.
\end{proof}

We now introduce the functions that appear in the variation of $\Psi_\Om$.

\begin{definition}\label{def:FGK}
Let $w\in\Om\setminus\{\infty\}$, and let $\lambda\in(\max\{\lambda_0,\rho(w)\},1)$. For $z\in U_\lambda\setminus\{w\}$ we define
\begin{equation}\label{eq:FGP}
\begin{aligned}
F_w(z)&:=\conj{q(w)}\,L(z,w)-H(w)\,S(z,w),\qquad G_w(z):=q(w)\,S(z,w)-\conj{H(w)}\,L(z,w),\\
\Lambda_w(z)&:=q(z)\,F_w(z)+H(z)\,G_w(z),
\end{aligned}
\end{equation}
and for $\zeta\in\partial E$ we define
\begin{equation}\label{eq:Kw}
K_w(\zeta):=-2\re\Big[\big(q(\zeta)\,F_w'(\zeta)-q'(\zeta)\,F_w(\zeta)\big)\,\tau(\zeta)^2\Big].
\end{equation}
\end{definition}

By the paragraphs after \eqref{eq:SL} and \eqref{eq:qH}, the functions $F_w$, $G_w$ and $\Lambda_w$ are meromorphic on $U_\lambda$, with at most a simple pole, at $z=w$. Since $L(\cdot,w)$ has residue $1$ at $w$, their residues there are $\conj{q(w)}$, $-\conj{H(w)}$ and $|q(w)|^2-|H(w)|^2=\Psi_\Om(w)$, respectively. The function $K_w$ is real-valued and real-analytic on $\partial E$.

\begin{corollary}\label{cor:Psidot}
Let $w\in\Om\setminus\{\infty\}$, and let $F_w$, $G_w$, $\Lambda_w$ and $K_w$ be as in Definition~\ref{def:FGK}. Then the following hold:
\begin{enumerate}[label=\textup{(\arabic*)}]
\item For each $j_0\in\{1,\dots,n\}$,
\[
\frac{\partial\Psi_\Om(w)}{\partial r_{j_0}}=-\frac{1}{2\pi}\int_{\partial D_{j_0}}K_w(\zeta)\,ds(\zeta).
\]
\item On $\partial E$ we have
\[
\conj{F_w}=iG_w\tau,\qquad \conj{G_w}=iF_w\tau,\qquad \Lambda_w\tau\in\R,
\]
and
\begin{equation}\label{eq:Kw2}
K_w=-\Big[\big(qF_w'-q'F_w\big)+\big(HG_w'-H'G_w\big)\Big]\tau^2.
\end{equation}
\end{enumerate}
\end{corollary}

\begin{proof}
(1) We use the Setting above with the given $j_0$.

\emph{Step 1: the derivatives of $q$ and $H$ at $w$.} By Lemma~\ref{lem:qH}(1), applied to $\Om_\varepsilon$, and the Hermitian symmetry of $S_\varepsilon$ (Proposition~\ref{prop:kernels}(1)),
\[
q_\varepsilon(w)=\lim_{a\to\infty}aL_\varepsilon(a,w),\qquad \conj{H_\varepsilon(w)}=\lim_{a\to\infty}aS_\varepsilon(a,w).
\]
We claim that the limit $a\to\infty$ may be interchanged with the derivative in $\varepsilon$. Put $t:=1/a$. By Proposition~\ref{prop:kernels}(4), applied with $W=\{w\}$, the functions
\[
g(\varepsilon,t):=L_\varepsilon(1/t,w)-\frac{t}{1-wt}\qquad\text{and}\qquad S_\varepsilon(1/t,w)
\]
are real-analytic in $(\varepsilon,t)$ near $(0,0)$ and holomorphic in $t$, and they vanish at $t=0$. Hence $g(\varepsilon,t)/t$ and $S_\varepsilon(1/t,w)/t$ are real-analytic near $(0,0)$. Since
\[
aL_\varepsilon(a,w)=\frac{1}{1-wt}+\frac{g(\varepsilon,t)}{t},\qquad aS_\varepsilon(a,w)=\frac{S_\varepsilon(1/t,w)}{t},
\]
both functions extend real-analytically to a neighborhood of $(0,0)$, and their values at $t=0$ are $q_\varepsilon(w)$ and $\conj{H_\varepsilon(w)}$. Therefore
\[
\dot q(w)=\lim_{a\to\infty}a\dot L(a,w),\qquad \conj{\dot H(w)}=\lim_{a\to\infty}a\dot S(a,w),
\]
and the right sides are given by Proposition~\ref{prop:variation} with $z=a$. By Lemma~\ref{lem:qH}(1), $aL(\zeta,a)\to-q(\zeta)$ and $aL'(\zeta,a)\to-q'(\zeta)$ uniformly on $\partial E$. Hence \eqref{eq:variation} gives
\[
\dot q(w)=\frac{1}{2\pi}\int_{\partial D_{j_0}}\big(qL'(\cdot,w)-q'L(\cdot,w)\big)\tau^2ds,\qquad
\conj{\dot H(w)}=\frac{1}{2\pi}\int_{\partial D_{j_0}}\big(qS'(\cdot,w)-q'S(\cdot,w)\big)\tau^2ds.
\]

\emph{Step 2: the derivative of $\Psi_\Om(w)$.} Since $\Psi_\varepsilon(w)=|q_\varepsilon(w)|^2-|H_\varepsilon(w)|^2$,
\[
\dot\Psi(w)=2\re\Big[\conj{q(w)}\,\dot q(w)-H(w)\,\conj{\dot H(w)}\Big].
\]
Substituting the formulas of Step~1 and recalling the definition of $F_w$, we get
\[
\conj{q(w)}\,\dot q(w)-H(w)\,\conj{\dot H(w)}=\frac{1}{2\pi}\int_{\partial D_{j_0}}\big(qF_w'-q'F_w\big)\tau^2ds.
\]
Hence $\dot\Psi(w)=\frac1\pi\re\int_{\partial D_{j_0}}(qF_w'-q'F_w)\tau^2ds=-\frac{1}{2\pi}\int_{\partial D_{j_0}}K_w\,ds$, which is (1).

(2) Taking complex conjugates in \eqref{eq:SLbdry} gives $\conj{L(\zeta,w)}=iS(\zeta,w)\tau$ on $\partial E$. Together with \eqref{eq:SLbdry} itself, this gives
\[
\conj{F_w}=q(w)\,\conj{L(\cdot,w)}-\conj{H(w)}\,\conj{S(\cdot,w)}=i\tau\big(q(w)S(\cdot,w)-\conj{H(w)}L(\cdot,w)\big)=iG_w\tau,
\]
and in the same way $\conj{G_w}=iF_w\tau$. Combining these identities with \eqref{eq:qHbdry}, we get
\[
\conj{\Lambda_w\tau}=\big(\conj q\,\conj{F_w}+\conj H\,\conj{G_w}\big)\conj\tau=\big((-iH\tau)(iG_w\tau)+(-iq\tau)(iF_w\tau)\big)\conj\tau=\Lambda_w\tau,
\]
so $\Lambda_w\tau$ is real. Next, differentiating the identities $\conj q=-iH\tau$ and $\conj{F_w}=iG_w\tau$ along $\partial E$ with respect to $s$ gives
\[
\conj{q'\tau}=-iH'\tau^2+\kappa H\tau,\qquad \conj{F_w'\tau}=iG_w'\tau^2-\kappa G_w\tau.
\]
Hence, using $|\tau|=1$,
\[
\begin{aligned}
\conj{(qF_w'-q'F_w)\tau^2}&=\conj q\cdot\conj{F_w'\tau}\cdot\conj\tau-\conj{q'\tau}\cdot\conj{F_w}\cdot\conj\tau\\
&=(-iH)\big(iG_w'\tau^2-\kappa G_w\tau\big)-\big(-iH'\tau^2+\kappa H\tau\big)(iG_w)\\
&=(HG_w'-H'G_w)\tau^2,
\end{aligned}
\]
where the terms containing $\kappa$ cancel. Since $-2\re Z=-(Z+\conj Z)$, \eqref{eq:Kw2} follows from \eqref{eq:Kw}.
\end{proof}

The same argument, applied to $\gamma(E)$ in place of $\Psi_\Om(w)$, gives the Hadamard formula for analytic capacity.

\begin{corollary}\label{cor:hadamard}
Let $f:=H/q$ be as in Lemma~\ref{lem:Psi}(1). Then, for each $j_0\in\{1,\dots,n\}$,
\[
\frac{\partial\gamma(E)}{\partial r_{j_0}}=\frac{1}{2\pi}\int_{\partial D_{j_0}}|q|^2|f'|\,ds=\frac{1}{4\pi}\int_{\partial D_{j_0}}\partial_n\Psi_\Om\,ds.
\]
\end{corollary}

\begin{proof}
We use the Setting above with the given $j_0$. By Lemma~\ref{lem:Psi}(2) and Lemma~\ref{lem:qH}(4), $\gamma(E_\varepsilon)=\lim_{w\to\infty}wH_\varepsilon(w)$. By Lemma~\ref{lem:qH}(5), $H_\varepsilon(w)$ is real-analytic in $(\varepsilon,1/w)$ near $(0,0)$ and holomorphic in $1/w$, and it vanishes at $1/w=0$; hence $wH_\varepsilon(w)$ is real-analytic in $(\varepsilon,1/w)$ near $(0,0)$. Therefore the limit $w\to\infty$ may be interchanged with the derivative in $\varepsilon$, and $\dot\gamma=\lim_{w\to\infty}w\dot H(w)$. We insert the formula for $\conj{\dot H(w)}$ from Step~1 of the proof of Corollary~\ref{cor:Psidot}(1), and use $\conj wS(\zeta,w)\to H(\zeta)$ and $\conj wS'(\zeta,w)\to H'(\zeta)$ uniformly on $\partial E$ (Lemma~\ref{lem:qH}(1)). Since $\dot\gamma$ is real, we get
\[
\dot\gamma=\conj{\dot\gamma}=\lim_{w\to\infty}\conj w\,\conj{\dot H(w)}=\frac{1}{2\pi}\int_{\partial D_{j_0}}(qH'-q'H)\tau^2ds=\frac{1}{2\pi}\int_{\partial D_{j_0}}f'q^2\tau^2ds,
\]
where in the last step we used $H=fq$, so that $qH'-q'H=f'q^2$. By \eqref{eq:qHbdry} and $|f|=1$ on $\partial E$,
\[
q^2\tau=q\cdot(i\conj H)=i|q|^2\conj f=\frac{i|q|^2}{f}\qquad\text{on }\partial E,
\]
and therefore, by Lemma~\ref{lem:Psi}(4), $f'q^2\tau^2=i|q|^2\,f'\tau/f=|q|^2|f'|$. This proves the first formula. The second follows from $\partial_n\Psi_\Om=2|q|^2|f'|$ (Lemma~\ref{lem:Psi}(4)).
\end{proof}

Zhong \cite[Lemma~4.2]{Zho26} gives a formula of this type for a compact set with analytic boundary when one of its boundary curves moves.

\section{The Schottky double and the theta characteristic}\label{sec:double}

In this section we assume that $n\ge2$, so that $g=n-1\ge1$; the case $n=1$ is treated in Remark~\ref{rem:genus0}. We construct the Schottky double $\Omh$ of $\Om$, compute its periods in terms of harmonic measures, glue the kernels $S$ and $L$ into the Szeg\H{o} kernel of a spin bundle on $\Omh$, and show that this kernel is given by the theta function with zero characteristic (Proposition~\ref{prop:delta}).

\subsection{The double and its periods}

Let $\Omt$ be a second copy of $\Om$; the point of $\Omt$ that corresponds to $p\in\Om$ is written $\tilde p$. On $\Omt\setminus\{\tilde\infty\}$ we use the holomorphic coordinate $\tilde z(\tilde p):=\conj{z(p)}$, and near $\tilde\infty$ the coordinate $\tilde\xi:=1/\tilde z$; near $\infty\in\Om$ we use $\xi:=1/z$. The \emph{Schottky double} $\Omh$ is obtained from two copies of $\conj\Om$, the second of which carries the conjugate complex structure (its interior is $\Omt$), by identifying each point $\zeta\in\partial E$ of the first copy with the corresponding point $\tilde\zeta$ of the second. Near the circle $\partial D_j$ we use the coordinate $x_j$ given by
\[
x_j(p):=z(p)\ \text{ on the side of }\Om,\qquad x_j(\tilde p):=z_j+\frac{r_j^2}{\tilde z(\tilde p)-\conj{z_j}}\ \text{ on the side of }\Omt.
\]
Thus $x_j$ maps the side of $\Omt$ onto the inside of $\partial D_j$ by reflection in the circle. It is continuous across $\partial D_j$, where $\tilde z=\conj\zeta$ and $r_j^2/(\conj\zeta-\conj{z_j})=\zeta-z_j$, and it is holomorphic on both sides; hence $\Omh$ is a compact Riemann surface. Its Euler characteristic is $2\chi(\conj\Om)=2(2-n)$, so its genus is $g=n-1$. The map $\sigma$ defined by $\sigma(p):=\tilde p$ and $\sigma(\tilde p):=p$ is an antiholomorphic involution of $\Omh$ whose set of fixed points is $\partial E$.

\smallskip\noindent\emph{Harmonic measures and the matrix $P$.} For $k=1,\dots,g$ let $\omega_k$ be the harmonic measure of $\partial D_k$ in $\Om$, i.e., the bounded harmonic function on $\Om$ with boundary values $\omega_k=\delta_{jk}$ on $\partial D_j$, $j=1,\dots,n$. We write $\bom:=(\omega_1,\dots,\omega_g)^T$ and $\partial_n\bom:=(\partial_n\omega_1,\dots,\partial_n\omega_g)^T$. By the reflection principle, each $\omega_k$ extends harmonically across each circle $\partial D_j$. Put
\[
\eta_k:=2i\,\partial_z\omega_k,\qquad P_{jk}:=-\frac{1}{2\pi}\int_{\partial D_j}\partial_n\omega_k\,ds\qquad(1\le j,k\le g).
\]
If $\tau=e^{i\phi}$, then $\mathbf n=(\sin\phi,-\cos\phi)$, and $2i\,\partial_z\omega\cdot\tau=i\,\partial_s\omega-\partial_n\omega$ for every real function $\omega$. Since $\omega_k$ is constant on each circle $\partial D_j$, this gives
\begin{equation}\label{eq:eta-bdry}
\eta_k(\zeta)\,\tau(\zeta)=-\partial_n\omega_k(\zeta)\in\R,\qquad\zeta\in\partial E.
\end{equation}
By the reflection principle, $\eta_k\,dz$ extends to a holomorphic differential on $\Omh$ with $\sigma^*(\eta_k\,dz)=\conj{\eta_k\,dz}$; it is holomorphic at $\infty$ because $\partial_z\omega_k=O(z^{-2})$. By Green's formula, $P_{jk}=\frac{1}{2\pi}\iint_\Om\nabla\omega_j\cdot\nabla\omega_k\,dA$ (the contribution of a large circle tends to zero, since $\nabla\omega_k=O(|z|^{-2})$). Hence $P$ is real and symmetric. It is also positive definite: if $\sum_kc_k\omega_k$ has zero Dirichlet integral, then it is constant; since it vanishes on $\partial D_n$ and equals $c_k$ on $\partial D_k$, we get $c=0$.

\smallskip\noindent\emph{A homology basis.} Let $a_j:=\partial D_j$ for $1\le j\le g$, oriented counterclockwise. Choose pairwise disjoint smooth arcs $\gamma_1,\dots,\gamma_g$ in $\conj\Om$ such that $\gamma_j$ starts on $\partial D_n$, ends on $\partial D_j$, and meets $\partial E$ only at its endpoints, transversally. Let $b_j$ be the closed curve $\gamma_j-\sigma(\gamma_j)$ on $\Omh$, which runs from $\partial D_n$ to $\partial D_j$ in $\Om$ and back in $\Omt$. Finally, put
\[
\nu=(\nu_1,\dots,\nu_g)^T:=\frac{1}{2\pi}P^{-1}(\eta_1,\dots,\eta_g)^T\,dz,\qquad T:=\pi^{-1}P^{-1}.
\]

\begin{lemma}\label{lem:periods}
The following hold:
\begin{enumerate}[label=\textup{(\arabic*)}]
\item $\int_{a_j}\eta_k\,dz=2\pi P_{jk}$ and $\int_{b_j}\eta_k\,dz=2i\delta_{jk}$ for $1\le j,k\le g$.
\item $(a_1,\dots,a_g;b_1,\dots,b_g)$ is a canonical homology basis of $\Omh$.
\item $\nu_1,\dots,\nu_g$ is the basis of holomorphic differentials on $\Omh$ normalized by $\int_{a_j}\nu_k=\delta_{jk}$, and the period matrix is $\Pi:=\big(\int_{b_j}\nu_k\big)_{j,k}=iT$, where $T$ is positive definite.
\end{enumerate}
\end{lemma}

\begin{proof}
The first identity in (1) follows from \eqref{eq:eta-bdry}, since $\eta_k\,dz=\eta_k\tau\,ds=-\partial_n\omega_k\,ds$ on $a_j$. For the second, note that on $\Om$ we have $\eta_k\,dz=i\,d\omega_k-d\omega_k^*$, where $\omega_k^*$ is a local harmonic conjugate of $\omega_k$. Integrating along $\gamma_j$, from $\partial D_n$ (where $\omega_k=0$) to $\partial D_j$ (where $\omega_k=\delta_{jk}$), we get $\int_{\gamma_j}\eta_k\,dz=i\delta_{jk}-\Delta_{\gamma_j}\omega_k^*$, where $\Delta_{\gamma_j}\omega_k^*\in\R$ is the increment of $\omega_k^*$ along $\gamma_j$. Since $\sigma^*(\eta_k\,dz)=\conj{\eta_k\,dz}$, we have $\int_{\sigma(\gamma_j)}\eta_k\,dz=\conj{\int_{\gamma_j}\eta_k\,dz}=-i\delta_{jk}-\Delta_{\gamma_j}\omega_k^*$, and subtracting gives $\int_{b_j}\eta_k\,dz=2i\delta_{jk}$.

By (1) and the symmetry of $P$, $\int_{a_j}\nu_k=\sum_l(P^{-1})_{kl}P_{jl}=\delta_{jk}$. In particular, the $g$ holomorphic differentials $\nu_k$ are linearly independent, so they form a basis; and $\int_{b_j}\nu_k=\frac{i}{\pi}(P^{-1})_{kj}$, i.e., the matrix of $b$-periods is $iT$. The matrix $T$ is positive definite because $P$ is.

It remains to prove (2). The curves $a_j$ and $b_k$ meet only if $j=k$, and then transversally at one point; the $a_j$ are pairwise disjoint, and so are the $b_j$. Each $b_j$ crosses $a_j$ from the side of $\Om$ to the side of $\Omt$, and all $a_j$ are oriented with $\Om$ on the right. Hence the intersection numbers are $a_j\cdot b_k=\iota\,\delta_{jk}$ and $a_j\cdot a_k=b_j\cdot b_k=0$, for a sign $\iota\in\{1,-1\}$ that does not depend on $j$. The intersection matrix of these $2g$ classes is unimodular, so they form a basis of $H_1(\Omh,\Z)$, and $(a;\iota b)$ is a canonical homology basis. Its period matrix is $\iota\,iT$, by the computation above. By Riemann's bilinear relations, the imaginary part $\iota T$ of this matrix is positive definite; since $T$ is positive definite, $\iota=1$.
\end{proof}

\smallskip\noindent\emph{Theta functions.} For $x\in\C^g$ and $\alpha,\beta\in\{0,\frac12\}^g$ we write
\[
\theta\begin{bmatrix}\alpha\\\beta\end{bmatrix}(x):=\sum_{m\in\Z^g}\exp\Big(\pi i(m+\alpha)^T\Pi(m+\alpha)+2\pi i(m+\alpha)^T(x+\beta)\Big),\qquad\Theta(x):=\theta\begin{bmatrix}0\\0\end{bmatrix}(x).
\]
We write $\delta=[\alpha;\beta]$ for the characteristic and $\theta[\delta]$ for the corresponding theta function. Recall the quasi-periodicity relations
\begin{equation}\label{eq:quasiper}
\theta[\delta](x+e_j)=e^{2\pi i\alpha_j}\,\theta[\delta](x),\qquad \theta[\delta](x+\Pi e_j)=\exp\big(-\pi i\Pi_{jj}-2\pi ix_j-2\pi i\beta_j\big)\,\theta[\delta](x),
\end{equation}
where $e_1,\dots,e_g$ is the standard basis of $\C^g$. Since $\Pi=iT$, the function $\theta[\delta]$ is real on $\R^g$: conjugating the series and replacing $m$ by $-m-2\alpha$ (a bijection of $\Z^g$, since $2\alpha\in\Z^g$) maps each term of the conjugate series onto a term of the original series.

\subsection{The spin bundle and the Szeg\H{o} kernel of the double}\label{ssec:spin}

Let $\cL$ be the holomorphic line bundle on $\Omh$ with the local frames
\[
\sqrt{dz}\ \text{on }\Om\setminus\{\infty\},\quad \sqrt{d\tilde z}\ \text{on }\Omt\setminus\{\tilde\infty\},\quad \sqrt{d\xi}\ \text{near }\infty,\quad \sqrt{d\tilde\xi}\ \text{near }\tilde\infty,\quad \sqrt{dx_j}\ \text{near }\partial D_j,
\]
and the transition rules
\[
\sqrt{dz}=i\xi^{-1}\sqrt{d\xi},\qquad\sqrt{d\tilde z}=-i\tilde\xi^{-1}\sqrt{d\tilde\xi},\qquad\sqrt{dx_j}=\sqrt{dz}\ \text{on }\Om,\qquad\sqrt{dx_j}=\frac{ir_j}{\tilde z-\conj{z_j}}\sqrt{d\tilde z}\ \text{on }\Omt.
\]
We take the coordinate neighborhoods of $\infty$, of $\tilde\infty$ and of the circles so small that no three of the charts overlap; then each transition function above is a single-valued holomorphic function on a connected overlap, and there is no cocycle condition to check. Squaring the transition functions gives the transition functions of the canonical bundle (for instance, $dz=-\xi^{-2}d\xi$), so $\cL\otimes\cL\cong K_{\Omh}$; that is, $\cL$ is a spin bundle.

Holomorphic sections of $\cL$ near $\partial D_j$ are described by a gluing condition. Let $f$ and $\tilde f$ be holomorphic functions on $\Om\setminus\{\infty\}$ and on $\Omt\setminus\{\tilde\infty\}$ (the latter in the coordinate $\tilde z$), continuous up to $\partial D_j$. Then $f\sqrt{dz}$ and $\tilde f\sqrt{d\tilde z}$ together define a holomorphic section of $\cL$ near $\partial D_j$ if and only if
\begin{equation}\label{eq:glue}
\tilde f(\conj\zeta)=f(\zeta)\,\tau(\zeta)\qquad\text{for all }\zeta\in\partial D_j.
\end{equation}
Indeed, in the frame $\sqrt{dx_j}$ the section is $F\sqrt{dx_j}$, where $F=f$ on the side of $\Om$ and $F=\tilde f\cdot(\tilde z-\conj{z_j})/(ir_j)$ on the side of $\Omt$. At a point $\zeta\in\partial D_j$ we have $\tilde z=\conj\zeta$ and $\conj\zeta-\conj{z_j}=r_j^2/(\zeta-z_j)$, so the second expression equals $\tilde f(\conj\zeta)/\tau(\zeta)$. Thus $F$ is continuous across $\partial D_j$ if and only if \eqref{eq:glue} holds, and in that case $F$ is holomorphic by Painlev\'e's theorem.

The boundary relation \eqref{eq:SLbdry} is a gluing condition of this kind. For $p,p_0\in(\Om\cup\Omt)\setminus\{\infty,\tilde\infty\}$ with $p\ne p_0$ we define
\begin{equation}\label{eq:cS}
\begin{aligned}
\cS(z,w)&:=L(z,w)\sqrt{dz}\sqrt{dw}, &\qquad \cS(z,\tilde w)&:=iS(z,w)\sqrt{dz}\sqrt{d\tilde w},\\
\cS(\tilde z,w)&:=-i\,\conj{S(z,w)}\sqrt{d\tilde z}\sqrt{dw}, &\qquad \cS(\tilde z,\tilde w)&:=\conj{L(z,w)}\sqrt{d\tilde z}\sqrt{d\tilde w}.
\end{aligned}
\end{equation}

\begin{lemma}\label{lem:gluing}
Let $\cS$ be defined by \eqref{eq:cS}. Then the following hold:
\begin{enumerate}[label=\textup{(\arabic*)}]
\item $\cL$ has no nonzero holomorphic sections.
\item For every $p_0\in(\Om\cup\Omt)\setminus\{\infty,\tilde\infty\}$, the section $\cS(\cdot,p_0)$ extends to a meromorphic section of $\cL$ on $\Omh$ whose only singularity is a simple pole at $p_0$ of the form
\begin{equation}\label{eq:pole}
\cS(x,p_0)=\frac{\sqrt{dx}\,\sqrt{dx(p_0)}}{x-x(p_0)}+O(1)
\end{equation}
in any local coordinate $x$ near $p_0$. Moreover, $\cS(p,p_0)=-\cS(p_0,p)$ for all $p\ne p_0$ in $(\Om\cup\Omt)\setminus\{\infty,\tilde\infty\}$.
\end{enumerate}
\end{lemma}

\begin{proof}
(1) Let $f\sqrt{dz}$ on $\Om$ and $\tilde f\sqrt{d\tilde z}$ on $\Omt$ represent a holomorphic section of $\cL$. Holomorphy at $\infty$ in the frame $\sqrt{d\xi}$ means that $f(z)=O(1/z)$, and similarly $\tilde f(\tilde z)=O(1/\tilde z)$. Put $G(z):=\conj{\tilde f(\conj z)}$; this is a holomorphic function on $\Om$ with $G(z)=O(1/z)$. Since the section is holomorphic on $\Omh$, the function $F$ in the frame $\sqrt{dx_j}$ is holomorphic on a full neighborhood of $\partial D_j$; hence $f$ and $G$ extend holomorphically to a neighborhood of $\conj\Om$. By \eqref{eq:glue}, $G=\conj{f\tau}$ on $\partial E$, so $fG\,d\zeta=f\,\conj f\,\conj\tau\,\tau\,ds=|f|^2ds$ there. Since $fG$ is holomorphic on a neighborhood of $\conj\Om$ and $O(z^{-2})$ at $\infty$, \eqref{eq:residue} gives $\int_{\partial E}|f|^2ds=\int_{\partial E}fG\,d\zeta=0$. Hence $f\equiv0$, and then $\tilde f\equiv0$ by \eqref{eq:glue} and the identity theorem.

(2) For $p_0=w\in\Om$, condition \eqref{eq:glue} for the pair $f=L(\cdot,w)$, $\tilde f=-i\conj{S(\cdot,w)}$ is exactly \eqref{eq:SLbdry}. For $p_0=\tilde w\in\Omt$, condition \eqref{eq:glue} for the pair $f=iS(\cdot,w)$, $\tilde f=\conj{L(\cdot,w)}$ is the identity $\conj{L(\zeta,w)}=iS(\zeta,w)\tau(\zeta)$, which is the complex conjugate of \eqref{eq:SLbdry}. At $\infty$ and $\tilde\infty$ the sections are holomorphic, because $S(z,w)$ and $L(z,w)$ are $O(1/z)$ as $z\to\infty$. The only pole is the simple pole of $L(\cdot,w)$ at $w$, with residue $1$, respectively the simple pole of $\conj{L(\cdot,w)}$ at $\tilde w$, which has residue $1$ in the coordinate $\tilde z$. A change of coordinates does not affect the form \eqref{eq:pole} of the pole, because both sides transform as half-differentials in each variable. Finally, the antisymmetry follows from $L(z,w)=-L(w,z)$ and $S(z,w)=\conj{S(w,z)}$; for instance, $\cS(\tilde z,w)=-i\,\conj{S(z,w)}\sqrt{d\tilde z}\sqrt{dw}=-iS(w,z)\sqrt{dw}\sqrt{d\tilde z}=-\cS(w,\tilde z)$.
\end{proof}

We now recall the facts about Szeg\H{o} kernels of compact Riemann surfaces that we need. Let $X$ be a compact Riemann surface of genus $g\ge1$ with a canonical homology basis, let $\nu=(\nu_1,\dots,\nu_g)^T$ be the basis of holomorphic differentials normalized by $\int_{a_j}\nu_k=\delta_{jk}$, let $\Pi$ be the period matrix, and define $\theta[\delta]$ by the series above with this $\Pi$. For points $x,y$ of the universal covering of $X$, $\int_y^x\nu$ denotes the integral along the projection to $X$ of a path from $y$ to $x$ in the universal covering. Let $\cE(x,y)$ denote the prime form of $X$; see~\cite[Chapter~II]{Fay73}. It is a holomorphic function of two points $x,y$ of the universal covering of $X$, of weight $-\frac12$ in each of them (in local coordinates, a function times $(dx\,dy)^{-1/2}$). It is antisymmetric, it vanishes only when $x$ and $y$ have the same image in $X$, and we normalize it by
\[
\cE(x,y)=(x-y)\,(dx\,dy)^{-1/2}\big(1+O((x-y)^2)\big)
\]
near the diagonal. Conventions for the sign of the prime form differ in the literature; see the paragraph after Result~\ref{res:fay}.

Let $\cL'$ be a holomorphic line bundle on $X$ with a fixed isomorphism $\cL'\otimes\cL'\cong K_X$. In a local coordinate $x$ on $X$ we write $\sqrt{dx}$ for a local frame of $\cL'$ whose square corresponds to $dx$; it is determined up to sign. The prime form takes its values, in each variable, in the dual of the bundle of half-order differentials on the universal covering. The pull-back of $\cL'$ to the universal covering is isomorphic to this bundle by an isomorphism compatible with the squaring maps, which is unique up to a sign; we fix one. In this way an expression of weight $\frac12$ in each of two points of the universal covering, such as $S[\delta]$ below, can be compared with a section of $\cL'\boxtimes\cL'$ over $X\times X$; the comparison does not depend on the sign, which enters twice.

The following facts, due to Fay (see also Hejhal~\cite{Hej72}), give the Szeg\H{o} kernel of a spin bundle without holomorphic sections in terms of theta functions, together with the determinant formula that we shall use in Section~\ref{sec:identity}.

\begin{result}[Fay, {\cite[Chapters~I and~II; Corollary~2.19]{Fay73}}]\label{res:fay}
Let $X$, $\nu$, $\Pi$ and $\cE$ be as above, and let $\cL'$ be a holomorphic line bundle on $X$, with a fixed isomorphism $\cL'\otimes\cL'\cong K_X$, which has no nonzero holomorphic sections. Then there is a unique $\delta=[\alpha;\beta]\in\{0,\frac12\}^{2g}$ with $\theta[\delta](0)\ne0$ such that the following hold:
\begin{enumerate}[label=\textup{(\arabic*)}]
\item The expression
\[
S[\delta](x,y):=\frac{\theta[\delta]\big(\int_y^x\nu\big)}{\theta[\delta](0)\,\cE(x,y)},
\]
computed at lifts of $x,y\in X$ to the universal covering of $X$, defines a meromorphic section of $\cL'\boxtimes\cL'$ over $X\times X$ whose only singularity is a simple pole along the diagonal, of the form $S[\delta](x,y)=\sqrt{dx}\,\sqrt{dy}\,/(x-y)+O(1)$ in local coordinates.
\item For every $m\ge1$ and all points $x_1,\dots,x_m,y_1,\dots,y_m$ of the universal covering of $X$ whose images in $X$ are pairwise distinct,
\begin{equation}\label{eq:fay}
\det\big[S[\delta](x_i,y_j)\big]_{i,j=1}^m=\frac{\theta[\delta]\big(\sum_{i=1}^m\int_{y_i}^{x_i}\nu\big)}{\theta[\delta](0)}\cdot\frac{\prod_{i<j}\cE(x_i,x_j)\,\cE(y_j,y_i)}{\prod_{i,j}\cE(x_i,y_j)}.
\end{equation}
\end{enumerate}
\end{result}

Part (1) is in~\cite[Chapters~I and~II]{Fay73}: the correspondence between spin bundles and theta characteristics is in Chapter~I, and the Szeg\H{o} kernel is in Chapter~II; see also~\cite{Hej72}. Part (2) is~\cite[Corollary~2.19]{Fay73}, which is stated for $\theta(e+\cdot)$ with $\theta(e)\ne0$; taking $e=\Pi\alpha+\beta$, the exponential factors relating $\theta(e+x)$ and $\theta[\delta](x)$ cancel in the determinant, and this gives \eqref{eq:fay}. Since \eqref{eq:fay} holds for all points of the universal covering, with all Abel integrals and prime forms computed at these points, it holds for every choice of lifts of $2m$ pairwise distinct points of $X$. With our normalization of $\cE$, $S[\delta]$ has residue $1$ on the diagonal, and replacing $\cE$ by $-\cE$ multiplies both sides of \eqref{eq:fay} by $(-1)^m$; so \eqref{eq:fay} does not depend on the sign convention for the prime form.

We apply Result~\ref{res:fay} to $X=\Omh$, with the homology basis of Lemma~\ref{lem:periods} (so that $\Pi=iT$), and to $\cL'=\cL$, which has no nonzero holomorphic sections by Lemma~\ref{lem:gluing}(1). Let $\delta$ be the characteristic given by Result~\ref{res:fay}. For $p_0\in(\Om\cup\Omt)\setminus\{\infty,\tilde\infty\}$, the sections $\cS(\cdot,p_0)$ and $S[\delta](\cdot,p_0)$ of $\cL$ have the same simple pole at $p_0$ and no other singularities, by Lemma~\ref{lem:gluing}(2) and part (1) of Result~\ref{res:fay}. Their difference is a holomorphic section of $\cL$, and hence it vanishes by Lemma~\ref{lem:gluing}(1). Thus $\cS(x,p_0)=S[\delta](x,p_0)$ for all $x\in\Omh\setminus\{p_0\}$. Since $S[\delta]$ is a meromorphic section of $\cL\boxtimes\cL$ over $\Omh\times\Omh$ whose only singularity is the simple pole along the diagonal, we use this identity to define $\cS(x,y)$ for all pairs of distinct points $x,y\in\Omh$; in particular, $y$ may now lie on $\partial E$. Then $\cS=S[\delta]$, and $\cS(x,y)=-\cS(y,x)$ for all $x\ne y$, by Lemma~\ref{lem:gluing}(2) and continuity. The characteristic $\delta$ is identified in Proposition~\ref{prop:delta} below.

\subsection{The theta characteristic}

To identify $\delta$ we follow $\theta[\delta]$ along paths on which it is real, and we need to know that it does not vanish there. Along a boundary circle, this comes down to the zeros of the Garabedian kernel with a pole on $\partial E$, which we now determine.

\begin{lemma}\label{lem:bdryzeros}
Let $j\in\{1,\dots,n\}$ and $\zeta\in\partial D_j$. Then the following hold:
\begin{enumerate}[label=\textup{(\arabic*)}]
\item For every $z\in\conj\Om\setminus\{\zeta,\infty\}$ the limits
\[
L(z,\zeta):=\lim_{\Om\ni w\to\zeta}L(z,w),\qquad S(z,\zeta):=\lim_{\Om\ni w\to\zeta}S(z,w)
\]
exist, and $S(z,\zeta)=-i\,\tau(\zeta)\,L(z,\zeta)$. The function $L(\cdot,\zeta)$ is meromorphic on a neighborhood of $\conj\Om\setminus\{\infty\}$, and its only pole there is a simple pole at $\zeta$.
\item For every $\zeta'\in\partial E\setminus\{\zeta\}$,
\[
L(\zeta',\zeta)^2\,\tau(\zeta')\,\tau(\zeta)=|L(\zeta',\zeta)|^2 .
\]
\item The function $L(\cdot,\zeta)$ has no zeros in $\Om\setminus\{\infty\}$ and none on $\partial D_j\setminus\{\zeta\}$, and it has exactly one zero, which is simple, on each circle $\partial D_k$ with $k\ne j$.
\end{enumerate}
\end{lemma}

\begin{proof}
(1) Fix $z\in\conj\Om\setminus\{\zeta,\infty\}$. Near $z$ we use the coordinate $x:=z$ if $z\in\Om$, and $x:=x_k$ if $z\in\partial D_k$; near $\zeta$ we use the coordinate $x_j$ and the frame $\sqrt{dx_j}$. Let $V$ and $W$ be disjoint open disks centered at $z$ and at $\zeta$ in these coordinates. The points $y\in W$ with $|y-z_j|\ge r_j$ are points of $\conj\Om$, and each $y\in W$ with $|y-z_j|<r_j$ is $y=x_j(\tilde w)$ for the point $w\in\Om$ with $\conj{w-z_j}=r_j^2/(y-z_j)$. Since $\cS$ is a holomorphic section of $\cL\boxtimes\cL$ over $V\times W$, there is a holomorphic function $\ell$ on $V\times W$ with
\[
\cS(x,y)=\ell(x,y)\,\sqrt{dx}\,\sqrt{dx_j}(y)\qquad(x\in V,\ y\in W).
\]
Let $x\in V\cap\conj\Om$; in what follows we use \eqref{eq:cS} for $x\in\Om$, and pass to $x\in\partial E$ by continuity, since $\sqrt{dx}=\sqrt{dz}$ on the side of $\Om$. If $y=w\in W\cap\Om$, then $\sqrt{dx_j}=\sqrt{dz}$ at $w$, and so $\ell(x,w)=L(x,w)$. If $y=x_j(\tilde w)$ with $w\in\Om$, then $\cS(x,\tilde w)=iS(x,w)\sqrt{dx}\sqrt{d\tilde z}(\tilde w)$, and $\sqrt{d\tilde z}=\dfrac{\tilde z-\conj{z_j}}{ir_j}\sqrt{dx_j}$ at $\tilde w$; hence
\[
\ell(x,y)=S(x,w)\,\frac{\conj{w-z_j}}{r_j}.
\]
Now let $y\to\zeta$ from either side; then $w\to\zeta$. We see that both limits in (1) exist, locally uniformly in $x\in V\cap\conj\Om$, that $L(x,\zeta)=\ell(x,\zeta)$, and that $L(x,\zeta)=S(x,\zeta)\,\conj{(\zeta-z_j)}/r_j$. Since $\conj{(\zeta-z_j)}/r_j=r_j/(\zeta-z_j)=i/\tau(\zeta)$, this gives $S(x,\zeta)=-i\tau(\zeta)L(x,\zeta)$. In particular, $(z,w)\mapsto L(z,w)$ and $(z,w)\mapsto S(z,w)$ extend continuously to all pairs $(z,\zeta)$ with $z\in\conj\Om\setminus\{\zeta,\infty\}$, and
\begin{equation}\label{eq:Szeta}
\cS(x,\zeta)=L(x,\zeta)\,\sqrt{dx}\,\sqrt{dx_j}(\zeta)\qquad(x\in\conj\Om\setminus\{\zeta,\infty\}).
\end{equation}
Thus, in the frames $\sqrt{dz}$ on $\Om$ and $\sqrt{dx_k}$ near $\partial D_k$, the section $\cS(\cdot,\zeta)$ of $\cL$ is represented on $\conj\Om\setminus\{\zeta,\infty\}$ by $L(\cdot,\zeta)$. By part (1) of Result~\ref{res:fay}, $\cS(\cdot,\zeta)=S[\delta](\cdot,\zeta)$ is meromorphic on $\Omh$ with a single simple pole at $\zeta$. Its representative in the frame $\sqrt{dx_k}$ is therefore meromorphic on a neighborhood of $\partial D_k$, and it agrees with $L(\cdot,\zeta)$ on the side of $\Om$. This proves the last assertion of (1).

(2) Let $\zeta'\in\partial E\setminus\{\zeta\}$. Letting $w\to\zeta$ in the boundary relation \eqref{eq:SLbdry} at the point $\zeta'$, we get $\conj{S(\zeta',\zeta)}=i\,L(\zeta',\zeta)\,\tau(\zeta')$. By (1), $S(\zeta',\zeta)=-i\tau(\zeta)L(\zeta',\zeta)$. Hence $i\,\conj{\tau(\zeta)}\,\conj{L(\zeta',\zeta)}=i\,L(\zeta',\zeta)\,\tau(\zeta')$, i.e., $\conj{L(\zeta',\zeta)}=\tau(\zeta)\tau(\zeta')L(\zeta',\zeta)$, because $|\tau|=1$. Multiplying by $L(\zeta',\zeta)$ gives (2).

(3) The section $\cS(\cdot,\zeta)$ of $\cL$ is meromorphic on $\Omh$, it is not identically zero, and it has exactly one pole, which is simple. Since $\cL\otimes\cL\cong K_{\Omh}$, the degree of $\cL$ is $g-1$. Hence $\cS(\cdot,\zeta)$ has exactly $g$ zeros on $\Omh$, counted with multiplicity. By \eqref{eq:Szeta}, every zero of $L(\cdot,\zeta)$ in $\conj\Om\setminus\{\infty\}$ is a zero of $\cS(\cdot,\zeta)$, of the same multiplicity.

Now fix $k\ne j$ and write $\zeta'(\theta):=z_k+r_ke^{i\theta}$, $0\le\theta\le2\pi$, so that $\tau(\zeta'(\theta))=ie^{i\theta}$. Choose $c\in\C$ with $c^2=i\tau(\zeta)$ and put
\[
\varrho(\theta):=c\,e^{i\theta/2}\,L(\zeta'(\theta),\zeta),\qquad0\le\theta\le2\pi .
\]
By (2), $\varrho(\theta)^2=\tau(\zeta)\tau(\zeta'(\theta))L(\zeta'(\theta),\zeta)^2=|L(\zeta'(\theta),\zeta)|^2\ge0$, so $\varrho$ is a continuous real-valued function on $[0,2\pi]$. Moreover, $\varrho(2\pi)=-\varrho(0)$, because $\zeta'(2\pi)=\zeta'(0)$. By the intermediate value theorem, $\varrho$ has a zero. Thus $L(\cdot,\zeta)$ has at least one zero on each of the $g=n-1$ circles $\partial D_k$, $k\ne j$. Since $\cS(\cdot,\zeta)$ has exactly $g$ zeros in all, it has exactly one zero on each of these circles, each of them is simple, and it has no other zeros. This proves (3).
\end{proof}

Part (3) is a counterpart, for a pole on the boundary, of Bell's theorem on the zeros of the Szeg\H{o} and Garabedian kernels (Result~\ref{res:bell}).

That the Szeg\H{o} and Garabedian kernels of a planar domain are given on its Schottky double by the theta function with zero characteristic, for a homology basis of the above type, is classical; see Fay~\cite[Chapter~VI]{Fay73}, Hejhal~\cite{Hej72} and Yamada~\cite{Yam99}. Since conventions differ in the literature, we include a short proof in our normalization.

\begin{proposition}\label{prop:delta}
Let $\delta$ be the characteristic for which $\cS=S[\delta]$. Then $\delta=\begin{bmatrix}0\\0\end{bmatrix}$; that is,
\[
\cS(x,y)=\frac{\Theta\big(\int_y^x\nu\big)}{\Theta(0)\,\cE(x,y)}\qquad\text{for all distinct }x,y\in\Omh.
\]
\end{proposition}

We show that $\alpha=0$ by following $\theta[\delta]$ once around a boundary circle, and that $\beta=0$ by following it from one boundary circle to another through $\Om$; along both paths $\theta[\delta]$ is real, and we show that it has no zeros.

\begin{proof}
Write $\delta=[\alpha;\beta]$. We use the following consequence of part (1) of Result~\ref{res:fay}. Let $y\in\Omh$, and let $t\mapsto x(t)$, $0\le t\le1$, be a path in $\Omh$ with $x(0)=y$ and $x(t)\ne y$ for $0<t<1$. Continue $\cE(x(t),y)$ analytically along the path, starting from the determination that vanishes at $t=0$, and let $u(t):=\int_y^{x(t)}\nu$, where the integral is taken along the path. By part (1) of Result~\ref{res:fay}, applied at the lift of $y$ at which a lift of the path starts and at the lifts of the points $x(t)$ along it, and with the product of $\cE$ and $\cS$ formed by means of the identification fixed before that Result, we have
\begin{equation}\label{eq:theta-along}
\theta[\delta](u(t))=\theta[\delta](0)\,\cE(x(t),y)\,\cS(x(t),y)\qquad(0<t<1),
\end{equation}
and $\cE(x(t),y)$ is finite and different from zero for $0<t<1$, because the prime form vanishes only when its two arguments have the same image in $\Omh$. Consequently, $\theta[\delta](u(t))\ne0$ for every $t\in(0,1)$ at which $\cS(x(t),y)\ne0$.

\smallskip\noindent\emph{Step 1: $\alpha=0$.} Fix $j\in\{1,\dots,g\}$ and a point $\zeta\in\partial D_j$, and let $x(t):=z_j+(\zeta-z_j)e^{2\pi it}$, $0\le t\le1$; this is the cycle $a_j$, starting and ending at $y:=\zeta$. By \eqref{eq:eta-bdry}, $\nu=-\frac{1}{2\pi}P^{-1}\,\partial_n\bom\,ds$ along $\partial E$. Hence $u(t)\in\R^g$ for all $t$, and $u(1)=\int_{a_j}\nu=e_j$ by Lemma~\ref{lem:periods}(3). For $0<t<1$ the point $x(t)$ lies on $\partial D_j\setminus\{\zeta\}$, and there, by \eqref{eq:Szeta}, $\cS(x(t),\zeta)$ is represented by $L(x(t),\zeta)$, which is different from zero by Lemma~\ref{lem:bdryzeros}(3). By \eqref{eq:theta-along}, $\theta[\delta](u(t))\ne0$ for $0<t<1$. At the endpoints, $\theta[\delta](u(0))=\theta[\delta](0)\ne0$ and, by \eqref{eq:quasiper},
\[
\theta[\delta](u(1))=\theta[\delta](e_j)=e^{2\pi i\alpha_j}\,\theta[\delta](0)\ne0 .
\]
Recall that $\theta[\delta]$ is real on $\R^g$. Thus $t\mapsto\theta[\delta](u(t))$ is a real, continuous and zero-free function on $[0,1]$, so its values at $t=0$ and $t=1$ have the same sign. Since $e^{2\pi i\alpha_j}=\pm1$, we get $e^{2\pi i\alpha_j}=1$, i.e., $\alpha_j=0$.

\smallskip\noindent\emph{Step 2: $\beta=0$.} Now $\alpha=0$, so for $y\in\R^g$
\[
\theta[\delta](iy)=\sum_{m\in\Z^g}(-1)^{2m^T\beta}\exp\big(-\pi m^TTm-2\pi m^Ty\big)\in\R.
\]
Fix $j\in\{1,\dots,g\}$, and let $w(t)$, $0\le t\le1$, be a path with $w(0)\in\partial D_n$, $w(1)\in\partial D_j$ and $w(t)\in\Om\setminus\{\infty\}$ for $0<t<1$. For $0<t<1$ we compute $\int_{\tilde w(t)}^{w(t)}\nu$ along the path that goes from $\tilde w(t)$ to $\tilde w(0)=w(0)$ along the image under $\sigma$ of the path $w$, and then from $w(0)$ to $w(t)$ along the path $w$ itself. On $\Om$ we have $\nu=\frac{1}{2\pi}P^{-1}(i\,d\bom-d\bom^*)$, where $\bom^*$ is a vector of local harmonic conjugates; since $\sigma^*\nu=\conj\nu$, the contributions of $d\bom^*$ cancel, and since $\bom(w(0))=0$,
\[
\int_{\tilde w(t)}^{w(t)}\nu=\frac{i}{\pi}P^{-1}\bom(w(t))=iT\bom(w(t)).
\]
By \eqref{eq:cS}, $\cS(w,\tilde w)=iS(w,w)\sqrt{dw}\sqrt{d\tilde w}$, and $S(w,w)=\norm{S(\cdot,w)}^2>0$ by the reproducing property (Proposition~\ref{prop:kernels}(1)). Moreover, $\cE(w,\tilde w)$ is finite and nonzero for $w\in\Om\setminus\{\infty\}$, since $\tilde w\ne w$. Hence, applying part (1) of Result~\ref{res:fay} for each fixed $t\in(0,1)$ to the points $x=w(t)$ and $y=\tilde w(t)$, with lifts joined by a lift of the path just described, we see that the real continuous function $t\mapsto\theta[\delta]\big(iT\bom(w(t))\big)$ has no zeros on $(0,1)$. At $t=0$ its value is $\theta[\delta](0)\ne0$. At $t=1$ we have $\bom(w(1))=e_j$, and \eqref{eq:quasiper} with $x=0$ gives the value $\theta[\delta](iTe_j)=e^{\pi T_{jj}}(-1)^{2\beta_j}\theta[\delta](0)$. Since the function has constant sign on $[0,1]$, we get $(-1)^{2\beta_j}=1$, i.e., $\beta_j=0$. This completes the proof.
\end{proof}

\begin{remark}\label{rem:genus0}
If $n=1$, then $\Omh$ is the Riemann sphere, and Lemma~\ref{lem:gluing} holds with the same proof. In this case $\cS(x,y)=(x-y)^{-1}\sqrt{dx}\sqrt{dy}$ in a global coordinate $x$ on $\Omh\cong\Chat$ in which all points at which $\cS$ is evaluated are finite; for instance, a M\"obius transform of the coordinate $x_1$, which is global when $n=1$ (in $x_1$ itself the point $\infty\in\Om$ lies at $x_1=\infty$). We then put $\Theta:\equiv1$ and $\cE(x,y):=(x-y)(dx\,dy)^{-1/2}$. With these conventions, \eqref{eq:fay} is Cauchy's determinant formula
\[
\det\Big[\frac{1}{x_i-y_j}\Big]_{i,j=1}^m=\frac{\prod_{i<j}(x_i-x_j)(y_j-y_i)}{\prod_{i,j}(x_i-y_j)}.
\]
Both sides of it transform as products of half-differentials, so it is invariant under M\"obius changes of coordinate.
\end{remark}

\section{The kernel \texorpdfstring{$K_w$}{K\_w}}\label{sec:identity}

In this section we prove Theorem~\ref{thm:identity}, which contains Theorem~\ref{thm:main}. We compute the Schur complement of a $3\times3$ matrix of values of $\cS$ in two ways: directly from the expressions of its entries in terms of $q$, $H$, $S$ and $L$, and from Fay's determinant formula \eqref{eq:fay}. Comparing the second-order terms of the two expressions near the diagonal gives an identity between holomorphic functions (Proposition~\ref{prop:holo}). On $\partial E$ this identity becomes \eqref{eq:main-identity}, and the positivity of its second term follows from an inequality for Gaussian measures on lattices.

In this section $n\ge1$, except where $n\ge2$ is assumed explicitly; when $n=1$, we use the conventions of Remark~\ref{rem:genus0}.

\subsection{The matrix \texorpdfstring{$U(w)$}{U(w)}}

Let $A:=\infty$ and $\tilde A:=\tilde\infty$, with the coordinates $\xi$ and $\tilde\xi$, and fix $w\in\Om\setminus\{\infty\}$. We consider the matrix of values of $\cS$ at the points $A,\tilde A$ with poles at $w,\tilde w$,
\[
U(w):=\begin{pmatrix}\cS(A,w)&\cS(A,\tilde w)\\\cS(\tilde A,w)&\cS(\tilde A,\tilde w)\end{pmatrix},
\]
where the entries are computed in the coordinates $(\xi,\tilde\xi)$ at $(A,\tilde A)$ and $(z,\tilde z)$ at $(w,\tilde w)$; i.e., the frames $\sqrt{d\xi}(A)$, $\sqrt{d\tilde\xi}(\tilde A)$, $\sqrt{dz}(w)$ and $\sqrt{d\tilde z}(\tilde w)$ are omitted. If $n\ge2$, we also fix a path $\gamma$ in $\Om$ from $w$ to $\infty$ and put $\mathbf e(w):=\int_w^A\nu+\int_{\tilde w}^{\tilde A}\nu$, where the first integral is taken along $\gamma$ and the second along $\sigma(\gamma)$. Correspondingly, we fix lifts of $A,\tilde A,w,\tilde w$ to the universal covering of $\Omh$ such that the lifts of $w$ and $A$ are joined by a lift of $\gamma$, and the lifts of $\tilde w$ and $\tilde A$ by a lift of $\sigma(\gamma)$. If $n=1$, then $g=0$, $\mathbf e(w)$ is the empty vector, $\Theta(\mathbf e(w))=\Theta(0)=1$ and $\cE$ is as in Remark~\ref{rem:genus0}, and no lifts are needed. The properties of $U(w)$ and $\mathbf e(w)$ that we need are collected in the following lemma.

\begin{lemma}\label{lem:U}
Let $w\in\Om\setminus\{\infty\}$. Then the following hold:
\begin{enumerate}[label=\textup{(\arabic*)}]
\item The matrix $U(w)$ is given by
\begin{equation}\label{eq:U}
U(w)=\begin{pmatrix}iq(w)&-\conj{H(w)}\\-H(w)&-i\conj{q(w)}\end{pmatrix},\qquad\det U(w)=\Psi_\Om(w).
\end{equation}
\item If $n\ge2$, then $\mathbf e(w)=2\re\int_\gamma\nu\in\R^g$, and if $\gamma$ is replaced by another path in $\Om$ from $w$ to $\infty$, then $\mathbf e(w)$ changes by a vector in $2\Z^g$.
\item With the prime forms evaluated at the lifts fixed above and expressed in the coordinates $\xi,\tilde\xi,z,\tilde z$,
\[
\Psi_\Om(w)=\frac{\Theta(\mathbf e(w))}{\Theta(0)}\cdot\frac{\cE(A,\tilde A)\,\cE(\tilde w,w)}{\cE(A,w)\,\cE(A,\tilde w)\,\cE(\tilde A,w)\,\cE(\tilde A,\tilde w)}.
\]
\end{enumerate}
\end{lemma}

\begin{proof}
(1) Each entry is the value of a section of $\cL$ at $A$ or at $\tilde A$; we compute it from \eqref{eq:cS}, the transition rules of Section~\ref{ssec:spin}, and Lemma~\ref{lem:qH}(1). Since $\sqrt{dz}=iz\sqrt{d\xi}$, we have
\[
\cS(A,w)=\lim_{z\to\infty}iz\,L(z,w)=iq(w),\qquad \cS(A,\tilde w)=\lim_{z\to\infty}iz\cdot iS(z,w)=-\conj{H(w)},
\]
because $\lim_{z\to\infty}zS(z,w)=\conj{\lim_{z\to\infty}\conj zS(w,z)}=\conj{H(w)}$. Since $\sqrt{d\tilde z}=-i\tilde z\sqrt{d\tilde\xi}$ and $\tilde z=\conj z$, we have
\[
\begin{aligned}
\cS(\tilde A,w)&=\lim_{z\to\infty}(-i)\conj{S(z,w)}\cdot(-i\conj z)=-\conj{\lim_{z\to\infty}zS(z,w)}=-H(w),\\
\cS(\tilde A,\tilde w)&=\lim_{z\to\infty}\conj{L(z,w)}\cdot(-i\conj z)=-i\,\conj{q(w)}.
\end{aligned}
\]
Hence $\det U(w)=(iq(w))(-i\conj{q(w)})-\conj{H(w)}H(w)=|q(w)|^2-|H(w)|^2=\Psi_\Om(w)$.

(2) Since $\sigma^*\nu=\conj\nu$, we have $\int_{\sigma(\gamma)}\nu=\conj{\int_\gamma\nu}$, and so $\mathbf e(w)=2\re\int_\gamma\nu$. If $\gamma$ is changed by a closed curve $c$ in $\Om$, then $\mathbf e(w)$ changes by $2\re\int_c\nu$. The curve $c$ is homologous in $\Om$ to an integral combination of the circles $\partial D_1,\dots,\partial D_n$. Moreover, $\partial D_n$ is homologous in $\Om$ to $-a_1-\dots-a_g$, because $\partial D_1+\dots+\partial D_n$ is homologous to a large circle, which bounds a disk around $\infty$ in $\Om$, and $\nu$ is holomorphic at $\infty$. Since $\int_{a_j}\nu=e_j$, we get $\int_c\nu\in\Z^g$, and hence $2\re\int_c\nu\in2\Z^g$.

(3) By Proposition~\ref{prop:delta} (or by Remark~\ref{rem:genus0} if $n=1$), \eqref{eq:fay} holds with $\theta[\delta]=\Theta$. We apply it with $m=2$, $(x_1,x_2)=(A,\tilde A)$ and $(y_1,y_2)=(w,\tilde w)$, at the lifts fixed above. The left side is $\det U(w)=\Psi_\Om(w)$, by (1), and the sum of the Abel integrals is $\int_w^A\nu+\int_{\tilde w}^{\tilde A}\nu=\mathbf e(w)$. This gives (3). The last factor in (3) is finite and nonzero, since the four points are distinct. Another choice of $\gamma$ changes $\mathbf e(w)$ by a vector in $2\Z^g$, which does not change $\Theta(\mathbf e(w))$ by \eqref{eq:quasiper}, and it changes the lifts; (3) holds for each such choice, because \eqref{eq:fay} holds for all lifts.
\end{proof}

Since $\Theta(x+e_j)=\Theta(x)$ by \eqref{eq:quasiper}, every expression below that involves $\mathbf e(w)$ only through $\Theta$ and its derivatives is independent of the choice of $\gamma$.

\subsection{A holomorphic identity}

For $w\in\Om\setminus\{\infty\}$ we define the meromorphic function on a neighborhood of $\conj\Om$
\begin{equation}\label{eq:Qw}
Q_w:=-\big(qF_w'-q'F_w\big)-\big(HG_w'-H'G_w\big)-\frac{\Lambda_w^2}{\Psi_\Om(w)},
\end{equation}
where $F_w$, $G_w$ and $\Lambda_w$ are given by \eqref{eq:FGP}. By \eqref{eq:Kw2}, $Q_w\tau^2$ differs from $K_w$ only by the term $(\Lambda_w\tau)^2/\Psi_\Om(w)$. If $n\ge2$, we write $\nu=\bnu(z)\,dz$ on $\Om$, where
\[
\bnu(z):=\frac{1}{2\pi}P^{-1}\big(\eta_1(z),\dots,\eta_g(z)\big)^T.
\]
The function $\Theta$ is positive on $\R^g$ (Lemma~\ref{lem:hessian} below), so $\log\Theta$ is defined and holomorphic on a neighborhood of $\R^g$ in $\C^g$. We denote by $\nabla^2\log\Theta(x)$ the real Hessian of the function $x\mapsto\log\Theta(x)$ at $x\in\R^g$.

\begin{proposition}\label{prop:holo}
Let $w\in\Om\setminus\{\infty\}$. Then the following hold:
\begin{enumerate}[label=\textup{(\arabic*)}]
\item If $n\ge2$, then
\begin{equation}\label{eq:holo}
Q_w(z)=\Psi_\Om(w)\,\bnu(z)^T\Big[\nabla^2\log\Theta(\mathbf e(w))-\nabla^2\log\Theta(0)\Big]\bnu(z)\qquad\text{for every }z\in\conj\Om\setminus\{w,\infty\}.
\end{equation}
\item If $n=1$, then $Q_w\equiv0$.
\end{enumerate}
\end{proposition}

\begin{proof}
We use the points $A=\infty$ and $\tilde A=\tilde\infty$, the coordinates of Lemma~\ref{lem:U}, and the lifts fixed before it. For a point $p\in\Om\setminus\{\infty\}$ we write $\sqrt{dz}(p)$ for the frame $\sqrt{dz}$ of $\cL$ at $p$.

\smallskip\noindent\emph{Step 1: the Schur complement.} Let $p_1,p_2\in\Om\setminus\{w,\infty\}$ be distinct, and consider the $3\times3$ matrix
\[
M_3:=\big[\cS(x_i,y_k)\big]_{i,k=1}^3,\qquad (x_1,x_2,x_3):=(p_1,A,\tilde A),\quad (y_1,y_2,y_3):=(p_2,w,\tilde w).
\]
By \eqref{eq:cS} and by \eqref{eq:U} at the points $w$ and $p_2$, and omitting the frames $\sqrt{dz}(p_1)$ in the first row and $\sqrt{dz}(p_2)$ in the first column, $M_3$ has the block form
\[
M_3=\begin{pmatrix}L(p_1,p_2)&\mathbf r\\ \mathbf c&U(w)\end{pmatrix},\qquad \mathbf r:=\big(L(p_1,w),\ iS(p_1,w)\big),\qquad \mathbf c:=\begin{pmatrix}iq(p_2)\\-H(p_2)\end{pmatrix}.
\]
Since $\det U(w)=\Psi_\Om(w)>0$ by Lemma~\ref{lem:U}(1) and Lemma~\ref{lem:Psi}(3),
\[
U(w)^{-1}=\frac{1}{\Psi_\Om(w)}\begin{pmatrix}-i\conj{q(w)}&\conj{H(w)}\\H(w)&iq(w)\end{pmatrix},\qquad
U(w)^{-1}\mathbf c=\frac{1}{\Psi_\Om(w)}\begin{pmatrix}\conj{q(w)}\,q(p_2)-\conj{H(w)}\,H(p_2)\\ i\big(H(w)\,q(p_2)-q(w)\,H(p_2)\big)\end{pmatrix}.
\]
Hence, by the definitions \eqref{eq:FGP} of $F_w$ and $G_w$,
\[
\begin{aligned}
\Psi_\Om(w)\;\mathbf r\,U(w)^{-1}\mathbf c&=q(p_2)\big(\conj{q(w)}L(p_1,w)-H(w)S(p_1,w)\big)\\
&\qquad+H(p_2)\big(q(w)S(p_1,w)-\conj{H(w)}L(p_1,w)\big)\\
&=F_w(p_1)\,q(p_2)+G_w(p_1)\,H(p_2).
\end{aligned}
\]
The formula $\det M_3=\det U(w)\,\big(L(p_1,p_2)-\mathbf r\,U(w)^{-1}\mathbf c\big)$ for the Schur complement therefore gives
\begin{equation}\label{eq:schur}
\cN(p_1,p_2):=\frac{\det M_3}{\det U(w)}=\Big(L(p_1,p_2)-\frac{F_w(p_1)\,q(p_2)+G_w(p_1)\,H(p_2)}{\Psi_\Om(w)}\Big)\sqrt{dz}(p_1)\sqrt{dz}(p_2);
\end{equation}
the frames at $A$, $\tilde A$, $w$ and $\tilde w$ cancel in this quotient.

\smallskip\noindent\emph{Step 2: the same quantity from Fay's formula.} By Proposition~\ref{prop:delta}, or by Remark~\ref{rem:genus0} if $n=1$, we may apply \eqref{eq:fay} with $\theta[\delta]=\Theta$. Fix $z\in\Om\setminus\{w,\infty\}$ and an open disk $V\subset\Om\setminus\{w,\infty\}$ centered at $z$, and let $p_1,p_2\in V$ be distinct. We divide \eqref{eq:fay} for $m=3$, with the points of Step 1, by \eqref{eq:fay} for $m=2$, with $(x_1,x_2)=(A,\tilde A)$ and $(y_1,y_2)=(w,\tilde w)$ as in Lemma~\ref{lem:U}(3), and then by
\[
\cS(p_1,p_2)=\frac{\Theta\big(\int_{p_2}^{p_1}\nu\big)}{\Theta(0)\,\cE(p_1,p_2)}.
\]
In both instances of \eqref{eq:fay} we use the same lifts of $A,\tilde A,w,\tilde w$, namely those fixed before Lemma~\ref{lem:U}, so that $\int_w^A\nu$ and $\int_{\tilde w}^{\tilde A}\nu$ are taken along $\gamma$ and $\sigma(\gamma)$. The lifts of $p_1$ and $p_2$ are taken in one sheet over $V$, so that $\int_{p_2}^{p_1}\nu$ is the integral along the segment $[p_2,p_1]$. With these choices, the sum of the Abel integrals in \eqref{eq:fay} for $m=3$ is $\int_{p_2}^{p_1}\nu+\mathbf e(w)$. All prime forms not involving $p_1$ or $p_2$ cancel, and so does $\cE(p_1,p_2)$. Using the antisymmetry of $\cE$ to arrange the remaining prime forms, we obtain
\begin{equation}\label{eq:ratio}
\frac{\cN(p_1,p_2)}{\cS(p_1,p_2)}=\frac{h(p_1)}{h(p_2)}\cdot\frac{\Theta\big(\mathbf e(w)+\int_{p_2}^{p_1}\nu\big)\,\Theta(0)}{\Theta(\mathbf e(w))\,\Theta\big(\int_{p_2}^{p_1}\nu\big)},\qquad h(p):=\frac{\cE(p,A)\,\cE(p,\tilde A)}{\cE(p,w)\,\cE(p,\tilde w)}.
\end{equation}
Here $h$ is a holomorphic, zero-free function (not a differential) on $V$: its weights in $p$ cancel, the lifts of $p$ lie in one sheet over $V$, and none of the points $A,\tilde A,w,\tilde w$ lies in $V$. The weights of $h(p_1)/h(p_2)$ at $A,\tilde A,w,\tilde w$ cancel as well.

Now let $p_1:=z+\varepsilon/2$ and $p_2:=z-\varepsilon/2$, with $\varepsilon\to0$. We compare the coefficients of $\varepsilon^2$ in the logarithms of the two sides of \eqref{eq:ratio}.

\smallskip\noindent\emph{Step 3: expansion of the left side.} The function $(p_1,p_2)\mapsto L(p_1,p_2)-(p_1-p_2)^{-1}$ is antisymmetric (Proposition~\ref{prop:kernels}(2)). It is holomorphic in $p_1$ (see the paragraph after \eqref{eq:SL}), hence also in $p_2$, and it is real-analytic in $(p_1,p_2)$ near $(z,z)$ (Proposition~\ref{prop:kernels}(4)); so it is holomorphic near $(z,z)$, and its value at $(z+\frac\varepsilon2,z-\frac\varepsilon2)$ is an odd holomorphic function of $\varepsilon$. Hence
\[
L\big(z+\tfrac\varepsilon2,z-\tfrac\varepsilon2\big)=\varepsilon^{-1}+O(\varepsilon),\qquad L\big(z+\tfrac\varepsilon2,z-\tfrac\varepsilon2\big)^{-1}=\varepsilon+O(\varepsilon^3).
\]
Since $\cS(p_1,p_2)=L(p_1,p_2)\sqrt{dz}(p_1)\sqrt{dz}(p_2)$, \eqref{eq:schur} gives $\cN/\cS=1-\phi(\varepsilon)/\big(\Psi_\Om(w)\,L(p_1,p_2)\big)$, where $\phi(\varepsilon):=F_w(z+\frac\varepsilon2)q(z-\frac\varepsilon2)+G_w(z+\frac\varepsilon2)H(z-\frac\varepsilon2)$. By Taylor's formula,
\[
\phi(\varepsilon)=\Lambda_w(z)+\frac\varepsilon2\Big[(qF_w'-q'F_w)+(HG_w'-H'G_w)\Big](z)+O(\varepsilon^2).
\]
Therefore
\[
\frac{\cN}{\cS}=1-\frac{\Lambda_w(z)}{\Psi_\Om(w)}\,\varepsilon-\frac{\big[(qF_w'-q'F_w)+(HG_w'-H'G_w)\big](z)}{2\Psi_\Om(w)}\,\varepsilon^2+O(\varepsilon^3).
\]
Since $\log(1-a\varepsilon-b\varepsilon^2)=-a\varepsilon-(b+\frac12a^2)\varepsilon^2+O(\varepsilon^3)$, the coefficient of $\varepsilon^2$ in $\log(\cN/\cS)$ is
\[
-\frac{(qF_w'-q'F_w)+(HG_w'-H'G_w)}{2\Psi_\Om(w)}-\frac{\Lambda_w^2}{2\Psi_\Om(w)^2}=\frac{Q_w(z)}{2\Psi_\Om(w)}.
\]

\smallskip\noindent\emph{Step 4: expansion of the right side.} The function $\varepsilon\mapsto\log h(z+\frac\varepsilon2)-\log h(z-\frac\varepsilon2)$, for a branch of $\log h$ on $V$, is odd, so it contributes nothing to the coefficient of $\varepsilon^2$. The vector $\mathbf y(\varepsilon):=\int_{z-\varepsilon/2}^{z+\varepsilon/2}\nu$ is also an odd function of $\varepsilon$, and $\mathbf y(\varepsilon)=\bnu(z)\varepsilon+O(\varepsilon^3)$. The function $\log\Theta$ is holomorphic near $\R^g$, and at real points its complex second derivatives are the entries of the real Hessian, because $\Theta(x+y)$, for real $x$ and complex $y$, is the holomorphic extension in $y$ of its restriction to real $y$. By Taylor's formula at the real points $\mathbf e(w)$ and $0$,
\[
\log\Theta(\mathbf e(w)+\mathbf y)-\log\Theta(\mathbf e(w))=\nabla\log\Theta(\mathbf e(w))\cdot\mathbf y+\tfrac12\mathbf y^T\nabla^2\log\Theta(\mathbf e(w))\,\mathbf y+O(|\mathbf y|^3),
\]
and similarly at $0$, where $\nabla\log\Theta(0)=0$ because $\Theta$ is even. Since $\mathbf y$ is odd in $\varepsilon$, the linear terms contribute only odd powers of $\varepsilon$. Hence the coefficient of $\varepsilon^2$ in the logarithm of the right side of \eqref{eq:ratio} is
\[
\frac12\,\bnu(z)^T\Big[\nabla^2\log\Theta(\mathbf e(w))-\nabla^2\log\Theta(0)\Big]\bnu(z).
\]

\smallskip\noindent\emph{Step 5: conclusion.} Comparing the coefficients found in Steps~3 and~4 proves \eqref{eq:holo} for $z\in\Om\setminus\{w,\infty\}$. Both sides of \eqref{eq:holo} are holomorphic on a neighborhood of $\partial E$: the left side because $q$, $H$, $S(\cdot,w)$ and $L(\cdot,w)-1/(\cdot-w)$ are holomorphic on a neighborhood of $\conj\Om$ (see the paragraphs following \eqref{eq:SL} and \eqref{eq:qH}), and the right side because each $\omega_k$ extends harmonically across $\partial E$ by reflection. Hence \eqref{eq:holo} extends by continuity to $\partial E$. This proves (1). If $n=1$, the theta factors in \eqref{eq:ratio} are absent (Remark~\ref{rem:genus0}), so the coefficient in Step~4 is zero, and Step~3 gives $Q_w\equiv0$. This proves (2).
\end{proof}

\subsection{The Hessian of \texorpdfstring{$\log\Theta$}{log Theta} and discrete Gaussians}

In this subsection $n\ge2$. For $x\in\R^g$ let $\mu_x$ be the probability measure on $\Z^g$ defined by
\[
\mu_x(\{m\}):=\frac{1}{Z(x)}\exp\big(-\pi^2(m+x)^TP(m+x)\big),\qquad Z(x):=\sum_{m\in\Z^g}\exp\big(-\pi^2(m+x)^TP(m+x)\big),
\]
a discrete Gaussian distribution, and let $\Cov_{\mu_x}$ be its covariance matrix. For $k\in\Z^g$ the measure $\mu_{x+k}$ is a translate of $\mu_x$, so $\Cov_{\mu_x}$ depends only on $x$ modulo $\Z^g$. For $w\in\Om\setminus\{\infty\}$ we define
\begin{equation}\label{eq:Gamma}
\Gamma(w):=\Cov_{\mu_{\mathbf e(w)}}-\Cov_{\mu_0}.
\end{equation}
This matrix does not depend on the choice of the path $\gamma$ in the definition of $\mathbf e(w)$, because $\mathbf e(w)$ is determined modulo $2\Z^g$ by Lemma~\ref{lem:U}(2).

\begin{lemma}\label{lem:hessian}
Let $x\in\R^g$. Then
\[
\Theta(x)=(\det T)^{-1/2}\sum_{m\in\Z^g}\exp\big(-\pi^2(m+x)^TP(m+x)\big)=(\det T)^{-1/2}Z(x)>0
\]
and
\[
\nabla^2\log\Theta(x)=-2\pi^2P+4\pi^4P\,\Cov_{\mu_x}P.
\]
\end{lemma}

\begin{proof}
Since $\Pi=iT$, we have $\Theta(x)=\sum_m\exp(-\pi m^TTm+2\pi im^Tx)$. The Fourier transform of the Gaussian $y\mapsto\exp(-\pi y^TTy+2\pi iy^Tx)$ at $k\in\Z^g$ is $(\det T)^{-1/2}\exp(-\pi(x-k)^TT^{-1}(x-k))$, so the Poisson summation formula gives
\[
\Theta(x)=(\det T)^{-1/2}\sum_{m\in\Z^g}\exp\big(-\pi(m+x)^TT^{-1}(m+x)\big).
\]
Since $T^{-1}=\pi P$, this is the first identity. For the second, write $\log Z(x)=\log\sum_me^{-V_m(x)}$ with $V_m(x):=\pi^2(m+x)^TP(m+x)$. Then $\nabla V_m=2\pi^2P(m+x)$ and $\nabla^2V_m=2\pi^2P$, and differentiating twice gives (here $\mathbb E_{\mu_x}$ and $\Cov_{\mu_x}(\cdot)$ denote the expectation and the covariance matrix, with respect to $\mu_x$, of a function of $m$)
\[
\nabla^2\log Z(x)=-\mathbb E_{\mu_x}\big[\nabla^2V_m\big]+\Cov_{\mu_x}\big(\nabla V_m\big)=-2\pi^2P+4\pi^4P\,\Cov_{\mu_x}P.
\]
Since $\log\Theta$ and $\log Z$ differ by a constant, this proves the lemma.
\end{proof}

The positivity of $\Gamma(w)$ will be deduced from the following inequality of Regev and Stephens-Davidowitz.

\begin{result}[Regev and Stephens-Davidowitz, {\cite[Theorem~2.1]{RSD17}}]\label{res:RSD}
Let $\mathbb{L}\subset\R^g$ be a lattice, and for $Y\subset\R^g$ put $\rho(Y):=\sum_{y\in Y}e^{-\pi\norm y^2}$. Then
\[
\rho(\mathbb{L}+x)^2\,\rho(\mathbb{L}+y)^2\le\rho(\mathbb{L})^2\,\rho(\mathbb{L}+x+y)\,\rho(\mathbb{L}+x-y)\qquad\text{for all }x,y\in\R^g.
\]
\end{result}

The next lemma is~\cite[Corollary~3.2]{RSD17}, after a linear change of variables; for the convenience of the reader we derive it from Result~\ref{res:RSD}.

\begin{lemma}\label{lem:cov}
Let $x\in\R^g$. Then the matrix $\Cov_{\mu_x}-\Cov_{\mu_0}$ is positive semidefinite.
\end{lemma}

\begin{proof}
Let $B:=(\pi P)^{1/2}$, let $\mathbb{L}:=B\Z^g$, and put $\chi(y):=\log\rho(\mathbb{L}+y)$ for $y\in\R^g$. The function $\chi$ is smooth, and it is even because $\mathbb{L}=-\mathbb{L}$; in particular, $\nabla\chi(0)=0$. Taking logarithms in Result~\ref{res:RSD} gives
\[
2\chi(x)+2\chi(y)\le2\chi(0)+\chi(x+y)+\chi(x-y)\qquad\text{for all }x,y\in\R^g.
\]
Fix $x$ and a vector $\mathbf u\in\R^g$, and take $y=t\mathbf u$ with $t>0$. Rearranging, we get
\[
\frac{\chi(x+t\mathbf u)+\chi(x-t\mathbf u)-2\chi(x)}{t^2}\ge\frac{2\big(\chi(t\mathbf u)-\chi(0)\big)}{t^2}.
\]
Letting $t\to0$ and using $\nabla\chi(0)=0$, we obtain $\mathbf u^T\nabla^2\chi(x)\mathbf u\ge\mathbf u^T\nabla^2\chi(0)\mathbf u$. Thus $\nabla^2\chi(x)\succeq\nabla^2\chi(0)$ for all $x$; here, for symmetric matrices, $A\succeq B$ means that $A-B$ is positive semidefinite.

Now $\rho(\mathbb{L}+Bx)=\sum_m\exp\big(-\pi\norm{B(m+x)}^2\big)=Z(x)$, so $\log Z(x)=\chi(Bx)$ and $\nabla^2\log Z(x)=B\,\nabla^2\chi(Bx)\,B$. Hence $\nabla^2\log Z(x)\succeq\nabla^2\log Z(0)$. Since $\log\Theta-\log Z$ is constant, Lemma~\ref{lem:hessian} shows that this reads $4\pi^4P\,\Cov_{\mu_x}P\succeq4\pi^4P\,\Cov_{\mu_0}P$. Multiplying by $P^{-1}$ on both sides gives $\Cov_{\mu_x}\succeq\Cov_{\mu_0}$.
\end{proof}

In particular, by \eqref{eq:Gamma}, $\Gamma(w)$ is positive semidefinite for every $w\in\Om\setminus\{\infty\}$.

\subsection{The identity for \texorpdfstring{$K_w$}{K\_w}}

For $\zeta\in\partial E$, the vector $\partial_n\bom(\zeta)=\big(\partial_n\omega_1(\zeta),\dots,\partial_n\omega_g(\zeta)\big)^T\in\R^g$ of Section~\ref{sec:double} consists of the normal derivatives, in the direction of $\Om$, of the harmonic measures of $\partial D_1,\dots,\partial D_g$. When $n=1$, we have $g=0$, and the quadratic form $\partial_n\bom(\zeta)^T\,\Gamma(w)\,\partial_n\bom(\zeta)$ below is the empty one, i.e., it equals $0$.

For one pair of points, Hessians of logarithms of theta quotients on Schottky doubles were expressed through kernel functions by means of Fay's trisecant formula, and their positivity was studied, by Yamada~\cite[Theorems~3.1 and~3.2]{Yam99}; Proposition~\ref{prop:holo} and Lemma~\ref{lem:cov} are of the same kind, with the two pairs of points $(A,\tilde A)$ and $(w,\tilde w)$. We now prove the precise form of Theorem~\ref{thm:main}.

\begin{theorem}\label{thm:identity}
Let $w\in\Om\setminus\{\infty\}$. Then the following hold:
\begin{enumerate}[label=\textup{(\arabic*)}]
\item The function $K_w$ is real-analytic on $\partial E$. For each $j\in\{1,\dots,n\}$, the quantity $\Psi_\Om(w)$, regarded as a function of the radius $r_j$ with the centers and the other radii fixed, is differentiable, and
\[
\frac{\partial\Psi_\Om(w)}{\partial r_j}=-\frac{1}{2\pi}\int_{\partial D_j}K_w\,ds.
\]
\item For every $\zeta\in\partial E$,
\begin{equation}\label{eq:main-identity}
K_w(\zeta)=\frac{|\Lambda_w(\zeta)|^2}{\Psi_\Om(w)}+\pi^2\,\Psi_\Om(w)\,\partial_n\bom(\zeta)^T\,\Gamma(w)\,\partial_n\bom(\zeta).
\end{equation}
\item $K_w(\zeta)\ge0$ for every $\zeta\in\partial E$.
\end{enumerate}
\end{theorem}

\begin{proof}
(1) By \eqref{eq:Kw}, $K_w=-2\re\big[(qF_w'-q'F_w)\tau^2\big]$ on $\partial E$. The functions $q$ and $F_w$ are holomorphic on a neighborhood of $\partial E$, because $q$, $H$, $S(\cdot,w)$ and $L(\cdot,w)-1/(\cdot-w)$ are holomorphic on a neighborhood of $\conj\Om$ (see the paragraphs following \eqref{eq:SL} and \eqref{eq:qH}), and $\tau$ is real-analytic on $\partial E$. Hence $K_w$ is real-analytic on $\partial E$. Since $\Psi_\Om(w)=|q(w)|^2-|H(w)|^2$, its differentiability in $r_j$ follows from Lemma~\ref{lem:qH}(5), and the formula for the derivative is Corollary~\ref{cor:Psidot}(1), applied with $j_0=j$.

(2) By \eqref{eq:Kw2} and the definition \eqref{eq:Qw} of $Q_w$,
\[
K_w=-\Big[\big(qF_w'-q'F_w\big)+\big(HG_w'-H'G_w\big)\Big]\tau^2=Q_w\tau^2+\frac{(\Lambda_w\tau)^2}{\Psi_\Om(w)}\qquad\text{on }\partial E.
\]
By Corollary~\ref{cor:Psidot}(2), $\Lambda_w\tau$ is real, and since $|\tau|=1$ we get $(\Lambda_w\tau)^2=|\Lambda_w|^2$. If $n=1$, then $Q_w\equiv0$ by Proposition~\ref{prop:holo}(2), and \eqref{eq:main-identity} follows. Let $n\ge2$. By \eqref{eq:eta-bdry},
\[
\bnu(\zeta)\,\tau(\zeta)=\frac{1}{2\pi}P^{-1}\big(\eta_k(\zeta)\tau(\zeta)\big)_{k=1}^g=-\frac{1}{2\pi}P^{-1}\partial_n\bom(\zeta),\qquad\zeta\in\partial E.
\]
By Lemma~\ref{lem:hessian} and the definition \eqref{eq:Gamma} of $\Gamma(w)$,
\[
\nabla^2\log\Theta(\mathbf e(w))-\nabla^2\log\Theta(0)=4\pi^4P\,\Gamma(w)\,P.
\]
Hence, by Proposition~\ref{prop:holo}(1), on $\partial E$
\[
\begin{aligned}
Q_w\tau^2&=\Psi_\Om(w)\,(\bnu\tau)^T\big(4\pi^4P\,\Gamma(w)\,P\big)(\bnu\tau)\\
&=\Psi_\Om(w)\cdot\frac{1}{4\pi^2}\,\partial_n\bom^TP^{-1}\big(4\pi^4P\,\Gamma(w)\,P\big)P^{-1}\partial_n\bom=\pi^2\,\Psi_\Om(w)\,\partial_n\bom^T\,\Gamma(w)\,\partial_n\bom.
\end{aligned}
\]
This proves \eqref{eq:main-identity}.

(3) By (2), this follows from $\Psi_\Om(w)>0$ (Lemma~\ref{lem:Psi}(3)) and from the fact that $\Gamma(w)$ is positive semidefinite (Lemma~\ref{lem:cov}).
\end{proof}

\begin{proof}[Proof of Theorem~\ref{thm:main}]
By Theorem~\ref{thm:identity}(1), $\Psi_\Om(w)$ is a differentiable function of $r_j$ with $\partial\Psi_\Om(w)/\partial r_j=-\frac{1}{2\pi}\int_{\partial D_j}K_w\,ds$, and this is nonpositive because $K_w\ge0$ on $\partial E$, by Theorem~\ref{thm:identity}(3).
\end{proof}

The simplest case illustrates Theorem~\ref{thm:identity}.

\begin{example}\label{ex:disk}
Let $\Om=\Chat\setminus\Dbar(0,1)$. Then
\[
q\equiv1,\qquad H(z)=\frac1z,\qquad S(z,w)=\frac{1}{z\conj w-1},\qquad L(z,w)=\frac{1}{z-w},\qquad \Psi_\Om(w)=1-|w|^{-2}.
\]
For $|\zeta|=1$ put $a:=w-\zeta$. A direct computation gives $\Lambda_w(\zeta)\tau(\zeta)=-2\im\big(a/(w\zeta\conj a)\big)$, and Theorem~\ref{thm:identity}(2) gives
\[
K_w(\zeta)=\frac{|\Lambda_w(\zeta)|^2}{\Psi_\Om(w)}=\frac{4(|w|^2-1)\big(\im(w\conj\zeta)\big)^2}{|w|^2\,|w-\zeta|^4},\qquad|\zeta|=1.
\]
One checks that
\[
\frac{1}{2\pi}\int_{|\zeta|=1}K_w\,ds=\frac{2}{|w|^2}=-\frac{\partial}{\partial r}\Big(1-\frac{r^2}{|w|^2}\Big)\Big|_{r=1},
\]
in accordance with Theorem~\ref{thm:identity}(1), since $1-r^2|w|^{-2}$ is the function $\Psi$ of $\Chat\setminus\Dbar(0,r)$ at $w$.
\end{example}

\section{The proofs of the main theorems}\label{sec:proofs}

In this section we deduce Corollary~\ref{cor:mono} and Theorems~\ref{thm:submod} and~\ref{thm:subadd} from Theorem~\ref{thm:main}, whose proof is completed in Section~\ref{sec:identity}. We then deduce Theorem~\ref{thm:strong} and Corollary~\ref{cor:countable} from Theorem~\ref{thm:submod} by a discretization argument.

\subsection{Monotonicity of \texorpdfstring{$\Psi_\Om$}{Psi}}

We use the notation $E_r$ and $\Om_r$, for admissible radius vectors $r$, introduced before Corollary~\ref{cor:mono}.

\begin{proof}[Proof of Corollary~\ref{cor:mono}(1)]
Let $r$ and $r'$ be admissible with $r_j\le r'_j$ for every $j$. Every vector $r''$ with $r\le r''\le r'$ componentwise is admissible, because $r''_j+r''_k\le r'_j+r'_k<|z_j-z_k|$ for $j\ne k$, and $\Om_{r'}\subset\Om_{r''}\subset\Om_r$. If we change the radii from $r$ to $r'$ one at a time, all intermediate radius vectors are of this kind. Hence it suffices to consider the case in which a single radius changes, say $r_j$ is replaced by $r'_j>r_j$ and $r'_k=r_k$ for $k\ne j$.

At $w=\infty$ both sides of the inequality are equal to $1$, since $q(\infty)=1$ and $H(\infty)=0$ for every circle domain. So let $w\in\Om_{r'}\setminus\{\infty\}$. For $t\in[r_j,r'_j]$ let $r(t):=r+(t-r_j)e_j$, where $e_j$ is the $j$-th unit vector. Each $r(t)$ is admissible, and $w\in\Om_{r'}\subset\Om_{r(t)}$. By Theorem~\ref{thm:main}, the function $t\longmapsto\Psi_{\Om_{r(t)}}(w)$ is differentiable on $[r_j,r'_j]$, and its derivative is nonpositive. By the mean value theorem,
\[
\Psi_{\Om_{r'}}(w)=\Psi_{\Om_{r(r'_j)}}(w)\le\Psi_{\Om_{r(r_j)}}(w)=\Psi_{\Om_r}(w).\qedhere
\]
\end{proof}

\subsection{Submodularity on disjoint disks}

The following criterion for submodularity is elementary.

\begin{lemma}\label{lem:local}
Let $N\ge1$ and let $\mathcal F$ be a real function on the subsets of $\{1,\dots,N\}$. Suppose that
\begin{equation}\label{eq:local}
\mathcal F(J\cup\{i,j\})-\mathcal F(J\cup\{i\})-\mathcal F(J\cup\{j\})+\mathcal F(J)\le0
\end{equation}
whenever $i\ne j$ and $J\subset\{1,\dots,N\}\setminus\{i,j\}$. Then
\[
\mathcal F(A\cup B)+\mathcal F(A\cap B)\le\mathcal F(A)+\mathcal F(B)\qquad\text{for all }A,B\subset\{1,\dots,N\}.
\]
\end{lemma}

\begin{proof}
Fix $A,B\subset\{1,\dots,N\}$, and write $A\setminus B=\{a_1,\dots,a_p\}$ and $B\setminus A=\{b_1,\dots,b_m\}$. If $p=0$ or $m=0$, then $A\subset B$ or $B\subset A$, and the claim is an equality. Otherwise, for $0\le k\le p$ and $0\le l\le m$ put
\[
\phi(k,l):=\mathcal F\big((A\cap B)\cup\{a_1,\dots,a_k\}\cup\{b_1,\dots,b_l\}\big).
\]
Let $0\le k<p$ and $0\le l<m$. The indices $a_{k+1}$ and $b_{l+1}$ are distinct, and neither of them lies in $J:=(A\cap B)\cup\{a_1,\dots,a_k\}\cup\{b_1,\dots,b_l\}$. Hence \eqref{eq:local} with $i:=a_{k+1}$ and $j:=b_{l+1}$ gives
\[
\phi(k+1,l+1)-\phi(k+1,l)-\phi(k,l+1)+\phi(k,l)\le0.
\]
Summing over all such $k$ and $l$, the left sides telescope, and we get $\phi(p,m)-\phi(p,0)-\phi(0,m)+\phi(0,0)\le0$. Since $\phi(p,m)=\mathcal F(A\cup B)$, $\phi(p,0)=\mathcal F(A)$, $\phi(0,m)=\mathcal F(B)$ and $\phi(0,0)=\mathcal F(A\cap B)$, this is the claim.
\end{proof}

We shall verify \eqref{eq:local} for $\mathcal F(T)=\gamma(E_T)$ by shrinking two of the disks to their centers. The following elementary estimate gives the continuity of $\gamma$ when a disk shrinks to a point.

\begin{lemma}\label{lem:smalldisk}
Let $X\subset\C$ be a compact set, let $z_0\in\C\setminus X$, and let $s$ and $\delta$ be real numbers with $0<2s<\delta\le\dist(z_0,X)$, where $\dist(z_0,\emptyset):=\infty$. Then
\[
\gamma(X)\le\gamma\big(X\cup\Dbar(z_0,s)\big)\le\Big(1+\frac{2s}{\delta-2s}\Big)\gamma(X)+2s.
\]
\end{lemma}

\begin{proof}
The first inequality is the monotonicity of $\gamma$. For the second, let $h$ be admissible for $X\cup\Dbar(z_0,s)$. We split $h$ into a function that is holomorphic off $X$ and a function that is holomorphic off a small disk around $z_0$. For $|z-z_0|>2s$ put
\[
h_2(z):=-\frac{1}{2\pi i}\int_{|\zeta-z_0|=2s}\frac{h(\zeta)}{\zeta-z}\,d\zeta,
\]
where the circle is oriented counterclockwise. Then $h_2$ is holomorphic on $\{|z-z_0|>2s\}\cup\{\infty\}$, $h_2(\infty)=0$, and, since $|h|\le1$,
\[
|h_2(z)|\le\frac{2s}{|z-z_0|-2s},\qquad |h_2'(\infty)|=\Big|\frac{1}{2\pi i}\int_{|\zeta-z_0|=2s}h(\zeta)\,d\zeta\Big|\le2s.
\]
Let $h_1:=h-h_2$ on $\big(\{|z-z_0|>2s\}\cup\{\infty\}\big)\setminus X$. For $2s<t<\delta$ the closed annulus $\{2s\le|z-z_0|\le t\}$ does not meet $X\cup\Dbar(z_0,s)$, and Cauchy's formula on this annulus shows that
\[
h_1(z)=\frac{1}{2\pi i}\int_{|\zeta-z_0|=t}\frac{h(\zeta)}{\zeta-z}\,d\zeta\qquad(2s<|z-z_0|<t).
\]
The right side is holomorphic on $D(z_0,t)$. Since $D(z_0,\delta)\cap X=\emptyset$, it follows that $h_1$ extends to a holomorphic function on $\Chat\setminus X$, and $h_1(\infty)=0$.

We now bound $h_1$. Let $t\in(2s,\delta)$. For $z\notin X$ with $|z-z_0|\ge t$ we have $|h_1(z)|\le|h(z)|+|h_2(z)|\le1+2s/(t-2s)$. The boundary of $D(z_0,t)$ does not meet $X$, so by the maximum principle the same bound holds on $D(z_0,t)$. Letting $t\to\delta$, we get $|h_1|\le1+2s/(\delta-2s)$ on $\Chat\setminus X$. Thus $h_1/\big(1+\frac{2s}{\delta-2s}\big)$ is admissible for $X$, and
\[
|h'(\infty)|\le|h_1'(\infty)|+|h_2'(\infty)|\le\Big(1+\frac{2s}{\delta-2s}\Big)\gamma(X)+2s.
\]
Taking the supremum over all admissible $h$ proves the second inequality.
\end{proof}

In particular, with $\delta$ fixed, $\gamma(X\cup\Dbar(z_0,s))\to\gamma(X)$ as $s\to0^+$.

For the rest of this subsection we fix an integer $N\ge2$, pairwise disjoint closed disks $\Dbar(z_k,\rho_k)$, $1\le k\le N$, in $\C$, two distinct indices $i,j\in\{1,\dots,N\}$ and a set $J\subset\{1,\dots,N\}\setminus\{i,j\}$, and we write $E_J:=\bigcup_{k\in J}\Dbar(z_k,\rho_k)$. With the convention $\Dbar(z,0):=\emptyset$, we put
\[
\cG(x,y):=\gamma\big(E_J\cup\Dbar(z_i,x)\cup\Dbar(z_j,y)\big),\qquad (x,y)\in[0,\rho_i]\times[0,\rho_j].
\]
For $x,y>0$ the set $\Om_{x,y}:=\Chat\setminus\big(E_J\cup\Dbar(z_i,x)\cup\Dbar(z_j,y)\big)$ is a circle domain, since the disks are pairwise disjoint; we write $\Psi_{x,y}$ for the function $\Psi$ of $\Om_{x,y}$. The next proposition gives \eqref{eq:local} for $\mathcal F(T)=\gamma(E_T)$.

\begin{proposition}\label{prop:square}
Let $\cG$ be as above. Then the following hold:
\begin{enumerate}[label=\textup{(\arabic*)}]
\item $\cG$ is continuous on $[0,\rho_i]\times[0,\rho_j]$.
\item For $x,y>0$ the partial derivative $\partial_y\cG(x,y)$ exists, it is continuous in $(x,y)$, and it is a nonincreasing function of $x$.
\item $\cG(\rho_i,\rho_j)-\cG(\rho_i,0)-\cG(0,\rho_j)+\cG(0,0)\le0$.
\end{enumerate}
\end{proposition}

\begin{proof}
(1) \emph{Continuity at the points with $x,y>0$.} For $x,y>0$, $\cG(x,y)$ is the analytic capacity of the complement of the circle domain $\Om_{x,y}$, whose centers are fixed and whose radii depend linearly on $(x,y)$. By Lemma~\ref{lem:Psi}(2) and Lemma~\ref{lem:qH}(4), $\cG(x,y)=\ip{\cB^{-1}v}{v}_\cH$ for this circle domain, and by Lemma~\ref{lem:qH}(5) this is a real-analytic function of the admissible radius vector. The radius vector remains admissible when $x$ and $y$ are increased slightly beyond $\rho_i$ and $\rho_j$. Hence $\cG$ extends to a real-analytic function on an open set containing $(0,\rho_i]\times(0,\rho_j]$. The same argument shows that $y\mapsto\cG(0,y)$ and $x\mapsto\cG(x,0)$ are continuous on $(0,\rho_j]$ and on $(0,\rho_i]$, respectively.

\emph{A uniform estimate.} Put
\[
\delta_i:=\dist\big(z_i,E_J\cup\Dbar(z_j,\rho_j)\big),\qquad \delta_j:=\dist\big(z_j,E_J\cup\Dbar(z_i,\rho_i)\big),\qquad C:=\gamma\Big(\bigcup_{k=1}^N\Dbar(z_k,\rho_k)\Big).
\]
Since the disks are pairwise disjoint, $\delta_i>\rho_i$ and $\delta_j>\rho_j$. Let $y\in[0,\rho_j]$, and let $x\in(0,\rho_i]$ with $2x<\delta_i$. We apply Lemma~\ref{lem:smalldisk} with $X:=E_J\cup\Dbar(z_j,y)$, $z_0:=z_i$, $s:=x$ and $\delta:=\delta_i$; note that $\delta_i\le\dist(z_i,X)$, also when $X=\emptyset$. Since $\gamma(X)\le C$ by monotonicity, we get
\begin{equation}\label{eq:unif-x}
0\le\cG(x,y)-\cG(0,y)\le\frac{2x}{\delta_i-2x}\,C+2x.
\end{equation}
The right side does not depend on $y$, and it tends to $0$ as $x\to0^+$. In the same way, for $x\in[0,\rho_i]$ and $y\in(0,\rho_j]$ with $2y<\delta_j$,
\begin{equation}\label{eq:unif-y}
0\le\cG(x,y)-\cG(x,0)\le\frac{2y}{\delta_j-2y}\,C+2y.
\end{equation}

\emph{Continuity at the remaining points.} Let $(x_0,y_0)\in[0,\rho_i]\times[0,\rho_j]$ with $x_0=0$. For $(x,y)\in[0,\rho_i]\times[0,\rho_j]$,
\[
|\cG(x,y)-\cG(0,y_0)|\le|\cG(x,y)-\cG(0,y)|+|\cG(0,y)-\cG(0,y_0)|.
\]
As $(x,y)\to(0,y_0)$, the first term tends to $0$ by \eqref{eq:unif-x}. The second term tends to $0$ by the continuity of $\cG(0,\cdot)$ at $y_0$, which was shown above if $y_0>0$, and which follows from \eqref{eq:unif-y} with $x=0$ if $y_0=0$. The case $y_0=0<x_0$ is symmetric. This proves (1).

(2) Let $x,y>0$. By Corollary~\ref{cor:hadamard}, applied to $\Om_{x,y}$ and to the disk $\Dbar(z_j,y)$,
\[
\partial_y\cG(x,y)=\frac{1}{4\pi}\int_{\partial D(z_j,y)}\partial_n\Psi_{x,y}\,ds,
\]
and this is continuous in $(x,y)$ because $\cG$ is real-analytic for $x,y>0$, as shown in the proof of (1). Now let $0<x<x'\le\rho_i$. By Corollary~\ref{cor:mono}(1), applied to the radius vectors of $\Om_{x,y}$ and $\Om_{x',y}$, we have $\Psi_{x',y}\le\Psi_{x,y}$ on $\Om_{x',y}$. Both functions are real-analytic on a neighborhood of the circle $\partial D(z_j,y)$, because the functions $q$ and $H$ of a circle domain are holomorphic on a neighborhood of its closure (see the paragraph after \eqref{eq:qH}); and both vanish on this circle by Lemma~\ref{lem:Psi}(3). Let $\zeta\in\partial D(z_j,y)$. For small $t>0$ the point $\zeta+t\,\mathbf n(\zeta)$ lies in $\Om_{x',y}\subset\Om_{x,y}$, and therefore
\[
\partial_n\Psi_{x',y}(\zeta)=\lim_{t\to0^+}\frac{\Psi_{x',y}(\zeta+t\,\mathbf n(\zeta))}{t}\le\lim_{t\to0^+}\frac{\Psi_{x,y}(\zeta+t\,\mathbf n(\zeta))}{t}=\partial_n\Psi_{x,y}(\zeta).
\]
Integrating over $\partial D(z_j,y)$, we get $\partial_y\cG(x',y)\le\partial_y\cG(x,y)$.

(3) Let $0<\varepsilon<\rho_i$ and $0<\varepsilon'<\rho_j$. By (2), for $x\in\{\varepsilon,\rho_i\}$ the function $y\mapsto\cG(x,y)$ is continuously differentiable on $[\varepsilon',\rho_j]$. By the fundamental theorem of calculus and the monotonicity in (2),
\[
\cG(\rho_i,\rho_j)-\cG(\rho_i,\varepsilon')-\cG(\varepsilon,\rho_j)+\cG(\varepsilon,\varepsilon')=\int_{\varepsilon'}^{\rho_j}\big(\partial_y\cG(\rho_i,y)-\partial_y\cG(\varepsilon,y)\big)\,dy\le0.
\]
Letting $\varepsilon\to0$ and $\varepsilon'\to0$ and using (1), we obtain (3).
\end{proof}

\begin{proof}[Proof of Corollary~\ref{cor:mono}(2)]
Fix $i\ne j$ and the radii $r_k$, $k\ne i$, and let $r_i<r_i'$ be two values of the $i$-th radius for which the radius vectors are admissible. We apply Proposition~\ref{prop:square} to the disks $\Dbar(z_k,\rho_k)$, $1\le k\le n$, where $\rho_k:=r_k$ for $k\ne i$ and $\rho_i:=r_i'$, and to $J:=\{1,\dots,n\}\setminus\{i,j\}$. Then $\cG(x,r_j)$ is $\gamma(E_r)$ with the $i$-th radius equal to $x$, and $\partial_y\cG(x,r_j)$ is the corresponding value of $\partial\gamma(E_r)/\partial r_j$. Proposition~\ref{prop:square}(2) gives $\partial_y\cG(r_i',r_j)\le\partial_y\cG(r_i,r_j)$, which is the first assertion. By Lemma~\ref{lem:Psi}(2) and Lemma~\ref{lem:qH}(4),(5), $\gamma(E_r)$ is a real-analytic function of the admissible radius vector $r$. Hence the mixed derivative $\partial^2\gamma(E_r)/\partial r_i\partial r_j$ exists, and by the first assertion it is nonpositive.
\end{proof}

\begin{proof}[Proof of Theorem~\ref{thm:submod}]
If $N=1$, then $A\subset B$ or $B\subset A$ for all $A,B\subset\{1\}$, and the inequality is an equality. Let $N\ge2$, write $\Dbar_k=\Dbar(z_k,\rho_k)$ for $1\le k\le N$, and put $\mathcal F(T):=\gamma(E_T)$ for $T\subset\{1,\dots,N\}$. Let $i\ne j$ and $J\subset\{1,\dots,N\}\setminus\{i,j\}$, and let $\cG$ be the function defined before Proposition~\ref{prop:square} for these data. Then
\[
\cG(\rho_i,\rho_j)=\mathcal F(J\cup\{i,j\}),\quad\cG(\rho_i,0)=\mathcal F(J\cup\{i\}),\quad\cG(0,\rho_j)=\mathcal F(J\cup\{j\}),\quad\cG(0,0)=\mathcal F(J).
\]
Hence Proposition~\ref{prop:square}(3) is the inequality \eqref{eq:local}, and Lemma~\ref{lem:local} shows that $\mathcal F$ is submodular.
\end{proof}

\subsection{Subadditivity}

\begin{proof}[Proof of Theorem~\ref{thm:subadd}]
By Result~\ref{res:YR}, it suffices to prove statement~(2) there. So let $E$ and $F$ be disjoint compact sets, each of which is a finite union of pairwise disjoint closed disks, all of the same radius. If $E$ or $F$ is empty, the inequality holds because $\gamma(\emptyset)=0$; so let both be nonempty. Since $E\cap F=\emptyset$, the disks of $E$ and those of $F$ together form a finite family $\Dbar_1,\dots,\Dbar_N$ of pairwise disjoint closed disks. Let $A$ and $B$ be the sets of indices of the disks of $E$ and of $F$, respectively. Then $E_A=E$, $E_B=F$, $E_{A\cup B}=E\cup F$ and $A\cap B=\emptyset$, so Theorem~\ref{thm:submod} gives
\[
\gamma(E\cup F)=\gamma(E\cup F)+\gamma(\emptyset)\le\gamma(E)+\gamma(F).
\]
Thus statement~(2) of Result~\ref{res:YR} holds, and hence so does statement~(1), which is the theorem.

The inequality for $m$ compact sets $E_1,\dots,E_m$ follows by induction on $m$: since a finite union of compact sets is compact, $\gamma(E_1\cup\dots\cup E_m)\le\gamma(E_1\cup\dots\cup E_{m-1})+\gamma(E_m)$.
\end{proof}

\subsection{Strong subadditivity}\label{ssec:strong}

We recall two classical facts. First, every compact set $X\subset\C$ has an \emph{Ahlfors function}, i.e., an admissible function $f$ for $X$ with $f'(\infty)=\gamma(X)$. This is the content of \cite[Proposition~1.14]{Dud10}, where $f$ is defined on the unbounded component of $\Chat\setminus X$; we extend it by $0$ to the other components. Second, $\gamma$ is \emph{outer regular}: if $X_1\supset X_2\supset\cdots$ are compact sets and $X=\bigcap_kX_k$, then $\gamma(X_k)\to\gamma(X)$ \cite[Proposition~1.16]{Dud10}. For a compact set $X\subset\C$ and $\rho>0$ we write
\[
X^\rho:=\{z\in\C:\dist(z,X)\le\rho\}\qquad(X^\rho:=\emptyset\ \text{if}\ X=\emptyset).
\]
Since the compact sets $X^{1/k}$ decrease to $X$, outer regularity shows that for every $\varepsilon>0$ there is $\delta>0$ with $\gamma(X^\delta)\le\gamma(X)+\varepsilon$.

Next we fix the notation for square grids. For $h>0$ and $a\in\C$ let $\mathcal C:=a+h(\Z+i\Z)$, and for $c\in\mathcal C$ let
\[
Q_c:=\big\{z\in\C:\ -\tfrac h2\le\re(z-c)<\tfrac h2,\ -\tfrac h2\le\im(z-c)<\tfrac h2\big\}
\]
be the half-open square of side $h$ centered at $c$. For a compact set $X\subset\C$ and $\delta>0$ we put
\[
\mathcal C_X:=\{c\in\mathcal C:\ Q_c\cap X^{\delta/2}\ne\emptyset\};
\]
this set depends also on $h$, $a$ and $\delta$.

The next lemma is a version, for all sufficiently fine square grids at once, of Mel'nikov's discretization lemma \cite[Lemma~1]{Mel95} (see also \cite[Lemma~7.2]{YR13}). Its proof follows Mel'nikov's idea: the Ahlfors function is cut off near $X$, and the Cauchy--Pompeiu formula is discretized. We need the uniformity in the grid because the same grid is used for four sets in the proof of Theorem~\ref{thm:strong}.

\begin{lemma}\label{lem:discrete}
Let $X\subset\C$ be a nonempty compact set and let $\delta>0$. Then the following hold:
\begin{enumerate}[label=\textup{(\arabic*)}]
\item If $0<h<\delta/4$ and $a\in\C$, then $\mathcal C_X$ is finite, and the closed disks $\Dbar(c,h/4)$, $c\in\mathcal C_X$, are pairwise disjoint and contained in $X^\delta$.
\item For every $\varepsilon>0$ there exists $h_0\in(0,\delta/4)$, which depends only on $X$, $\delta$ and $\varepsilon$, such that for every $h\in(0,h_0)$ and every $a\in\C$,
\[
\gamma(X)\le(1+\varepsilon)\,\gamma\Big(\bigcup_{c\in\mathcal C_X}\Dbar(c,h/4)\Big).
\]
\end{enumerate}
\end{lemma}

\begin{proof}
(1) The squares $Q_c$, $c\in\mathcal C$, are pairwise disjoint and cover $\C$. Since $X^{\delta/2}$ is bounded, $\mathcal C_X$ is finite. Distinct points of $\mathcal C$ are at distance at least $h$, so the disks $\Dbar(c,h/4)$ are pairwise disjoint. Let $c\in\mathcal C_X$ and pick $\zeta\in Q_c\cap X^{\delta/2}$. Every point $z$ of $Q_c\cup\Dbar(c,h/4)$ satisfies $|z-\zeta|<\sqrt2\,h$, and so $\dist(z,X)<\delta/2+\sqrt2\,h<\delta$. Thus
\begin{equation}\label{eq:squares-in}
Q_c\cup\Dbar(c,h/4)\subset X^\delta\qquad\text{for every }c\in\mathcal C_X.
\end{equation}

(2) Let $f$ be an Ahlfors function of $X$. Fix $\chi\in C^\infty_c(\C)$ with $0\le\chi\le1$, $\chi=1$ on a neighborhood of $X$ and $\supp\chi\subset X^{\delta/2}$, and define
\[
\tilde f:=(1-\chi)f\ \text{ on }\C\setminus X,\qquad \tilde f:=0\ \text{ on }X.
\]
Then $\tilde f\in C^\infty(\C)$, $|\tilde f|\le1$, $\tilde f=f$ outside $X^{\delta/2}$, and $\dbar\tilde f=-f\,\dbar\chi$, where $\dbar:=\partial/\partial\bar\zeta$, is supported in $X^{\delta/2}$ and satisfies $|\dbar\tilde f|\le M:=\sup|\dbar\chi|$. Since $\tilde f(\zeta)=O(1/|\zeta|)$ as $\zeta\to\infty$, the Cauchy--Pompeiu formula on a large disk gives
\begin{equation}\label{eq:pompeiu}
\tilde f(z)=\frac1\pi\int_{\C}\frac{\dbar\tilde f(\zeta)}{z-\zeta}\,dA(\zeta)\qquad(z\in\C),
\end{equation}
where $dA$ is the area measure; we write $\area(Y):=\int_YdA$. Multiplying by $z$ and letting $z\to\infty$, we get
\begin{equation}\label{eq:sum-ac}
\gamma(X)=f'(\infty)=\lim_{z\to\infty}z\tilde f(z)=\frac1\pi\int_{\C}\dbar\tilde f\,dA.
\end{equation}
Now let $0<h<\delta/4$ and $a\in\C$, and for $c\in\mathcal C$ put $a_c:=\frac1\pi\int_{Q_c}\dbar\tilde f\,dA$. Then $a_c=0$ for $c\notin\mathcal C_X$, and $\sum_{c\in\mathcal C_X}a_c=\gamma(X)$ by \eqref{eq:sum-ac}. Consider the rational function
\[
R(z):=\sum_{c\in\mathcal C_X}\frac{a_c}{z-c}.
\]
It is holomorphic on $\Chat\setminus\mathcal C_X$, and $R(\infty)=0$, $R'(\infty)=\gamma(X)$.

\smallskip\noindent\emph{Claim.} There is an absolute constant $C$ such that, for every $z\in\C\setminus\bigcup_{c\in\mathcal C_X}D(c,h/4)$,
\[
|R(z)-\tilde f(z)|\le C\,M\,h\,\Big(1+\log\frac{\rho}{h}\Big),\qquad\text{where }\rho:=\big(\delta^2+\area(X^\delta)\big)^{1/2}.
\]

\smallskip\noindent\emph{Proof of the claim.} By \eqref{eq:pompeiu},
\[
\tilde f(z)-R(z)=\frac1\pi\sum_{c\in\mathcal C_X}\int_{Q_c}\dbar\tilde f(\zeta)\Big(\frac1{z-\zeta}-\frac1{z-c}\Big)dA(\zeta).
\]
Fix $z$ outside the open disks $D(c,h/4)$, $c\in\mathcal C_X$. We treat separately the points $c\in\mathcal C_X$ with $|z-c|<2h$ and those with $|z-c|\ge2h$.

The squares $Q_c$ with $|z-c|<2h$ are pairwise disjoint and contained in $D(z,3h)$, so there are at most $9\pi$ of them. For each of them $|z-c|\ge h/4$; moreover, among all measurable sets of area $h^2$ the integral of $|z-\zeta|^{-1}$ is largest for the disk centered at $z$. Hence
\[
\Big|\int_{Q_c}\dbar\tilde f(\zeta)\Big(\frac1{z-\zeta}-\frac1{z-c}\Big)dA(\zeta)\Big|\le M\Big(2\sqrt\pi\,h+\frac{h^2}{h/4}\Big)\le8Mh.
\]
Now let $|z-c|\ge2h$ and $\zeta\in Q_c$. Then $|\zeta-c|\le h/\sqrt2$, so $\tfrac12|z-c|\le|z-\zeta|\le\tfrac32|z-c|$, and
\[
\Big|\frac1{z-\zeta}-\frac1{z-c}\Big|=\frac{|\zeta-c|}{|z-\zeta|\,|z-c|}\le\frac{\sqrt2\,h}{|z-c|^2}\le\frac{9\sqrt2\,h}{4\,|z-\zeta|^2}.
\]
The squares $Q_c$ with $c\in\mathcal C_X$ and $|z-c|\ge2h$ are pairwise disjoint, contained in $X^\delta$ by \eqref{eq:squares-in}, and contained in $\{\zeta:|z-\zeta|\ge h\}$. Let $Y$ be their union. Among all measurable subsets of $\{\zeta:|z-\zeta|\ge h\}$ of a given area, the integral of $|z-\zeta|^{-2}$ is largest for an annulus $\{\zeta:h\le|z-\zeta|\le r_1\}$. Since $\area(Y)\le\area(X^\delta)$, the annulus of area $\area(Y)$ has outer radius $r_1=(h^2+\area(Y)/\pi)^{1/2}\le\rho$, and therefore
\[
\sum_{\substack{c\in\mathcal C_X\\|z-c|\ge2h}}\Big|\int_{Q_c}\dbar\tilde f(\zeta)\Big(\frac1{z-\zeta}-\frac1{z-c}\Big)dA(\zeta)\Big|\le\frac{9\sqrt2}{4}\,Mh\int_Y\frac{dA(\zeta)}{|z-\zeta|^2}\le\frac{9\sqrt2}{4}\,Mh\cdot2\pi\log\frac{\rho}{h}.
\]
Adding the two estimates proves the claim.

\smallskip
Since $h\log(\rho/h)\to0$ as $h\to0$, the claim gives a number $h_0\in(0,\delta/4)$, which depends only on $X$, $\delta$ and $\varepsilon$ (the function $\chi$ is chosen once, depending on $X$ and $\delta$), such that $|R-\tilde f|\le\varepsilon$ outside the open disks $D(c,h/4)$, $c\in\mathcal C_X$, whenever $h<h_0$. For such $h$ put $X':=\bigcup_{c\in\mathcal C_X}\Dbar(c,h/4)$. Then $R$ is holomorphic on $\Chat\setminus X'$, $R(\infty)=0$, and $|R|\le|\tilde f|+\varepsilon\le1+\varepsilon$ on $\C\setminus X'$. Hence $R/(1+\varepsilon)$ is admissible for $X'$, and
\[
\gamma(X')\ge\frac{R'(\infty)}{1+\varepsilon}=\frac{\gamma(X)}{1+\varepsilon}.\qedhere
\]
\end{proof}

\begin{proof}[Proof of Theorem~\ref{thm:strong}]
Let $E,F\subset\C$ be compact. If $E$ or $F$ is empty, then both sides are equal, because $\gamma(\emptyset)=0$. So let both be nonempty, and let $\varepsilon>0$. By the outer regularity of $\gamma$ there is $\delta>0$ such that
\[
\gamma(E^\delta)\le\gamma(E)+\varepsilon\qquad\text{and}\qquad\gamma(F^\delta)\le\gamma(F)+\varepsilon.
\]
We apply Lemma~\ref{lem:discrete}(2), with these $\varepsilon$ and $\delta$, to $X=E\cup F$ and, if $E\cap F\ne\emptyset$, to $X=E\cap F$. Let $h$ be smaller than the numbers $h_0$ obtained in this way, take $a:=0$, so that $\mathcal C=h(\Z+i\Z)$, and put
\[
A:=\mathcal C_E,\qquad B:=\mathcal C_F.
\]
Since $(E\cup F)^{\delta/2}=E^{\delta/2}\cup F^{\delta/2}$ and $(E\cap F)^{\delta/2}\subset E^{\delta/2}\cap F^{\delta/2}$, we have
\[
\mathcal C_{E\cup F}=A\cup B\qquad\text{and}\qquad\mathcal C_{E\cap F}\subset A\cap B.
\]
By Lemma~\ref{lem:discrete}(1), applied to $X=E\cup F$, the disks $\Dbar(c,h/4)$, $c\in A\cup B$, form a finite family of pairwise disjoint closed disks. For $T\subset A\cup B$ let $E_T:=\bigcup_{c\in T}\Dbar(c,h/4)$. By Lemma~\ref{lem:discrete}(2) and the monotonicity of $\gamma$,
\[
\gamma(E\cup F)\le(1+\varepsilon)\,\gamma(E_{A\cup B}),\qquad\gamma(E\cap F)\le(1+\varepsilon)\,\gamma(E_{\mathcal C_{E\cap F}})\le(1+\varepsilon)\,\gamma(E_{A\cap B}),
\]
where the second chain is trivial if $E\cap F=\emptyset$. Enumerating the points of $A\cup B$ and applying Theorem~\ref{thm:submod}, we get
\[
\gamma(E_{A\cup B})+\gamma(E_{A\cap B})\le\gamma(E_A)+\gamma(E_B).
\]
Finally, $E_A\subset E^\delta$ and $E_B\subset F^\delta$ by Lemma~\ref{lem:discrete}(1), applied to $X=E$ and to $X=F$; so $\gamma(E_A)\le\gamma(E)+\varepsilon$ and $\gamma(E_B)\le\gamma(F)+\varepsilon$. Combining these inequalities, we get
\[
\gamma(E\cup F)+\gamma(E\cap F)\le(1+\varepsilon)\big(\gamma(E)+\gamma(F)+2\varepsilon\big).
\]
Letting $\varepsilon\to0$, we obtain the theorem.
\end{proof}

\begin{proof}[Proof of Corollary~\ref{cor:countable}]
Let $\varepsilon>0$. By the outer regularity of $\gamma$, for each $k$ there is $\delta_k>0$ such that the compact set $N_k:=E_k^{\delta_k}$ satisfies $\gamma(N_k)\le\gamma(E_k)+2^{-k}\varepsilon$. Under the hypothesis of (1), and also under that of (2), the interiors of the sets $N_k$ cover $E$. Since $E$ is compact, there is $m$ with $E\subset N_1\cup\dots\cup N_m$.

(1) By the monotonicity of $\gamma$ and Theorem~\ref{thm:subadd},
\[
\gamma(E)\le\gamma(N_1\cup\dots\cup N_m)\le\sum_{k=1}^m\gamma(N_k)\le\sum_{k\ge1}\gamma(E_k)+\varepsilon.
\]
Letting $\varepsilon\to0$ proves (1).

(2) Put $M_k:=N_1\cup\dots\cup N_k$. We claim that
\begin{equation}\label{eq:Mk}
\gamma(M_k)\le\gamma(E_k)+(1-2^{-k})\,\varepsilon\qquad\text{for every }k\ge1.
\end{equation}
For $k=1$ this is the choice of $N_1$. Suppose that \eqref{eq:Mk} holds for some $k$. Since $E_k\subset N_k\subset M_k$ and $E_k\subset E_{k+1}\subset N_{k+1}$, we have $E_k\subset M_k\cap N_{k+1}$. Hence, by Theorem~\ref{thm:strong} applied to $M_k$ and $N_{k+1}$, and by the monotonicity of $\gamma$,
\[
\begin{aligned}
\gamma(M_{k+1})&\le\gamma(M_k)+\gamma(N_{k+1})-\gamma(M_k\cap N_{k+1})\le\gamma(M_k)+\gamma(N_{k+1})-\gamma(E_k)\\
&\le\gamma(E_{k+1})+(1-2^{-k-1})\,\varepsilon,
\end{aligned}
\]
which is \eqref{eq:Mk} for $k+1$. Now $E\subset M_m$, so by the monotonicity of $\gamma$ and \eqref{eq:Mk}, $\gamma(E)\le\gamma(E_m)+\varepsilon\le\lim_{k\to\infty}\gamma(E_k)+\varepsilon$; the limit exists because the sequence $(\gamma(E_k))_k$ is nondecreasing and bounded by $\gamma(E)$. Letting $\varepsilon\to0$ and recalling that $\gamma(E_k)\le\gamma(E)$ for all $k$, we obtain (2).
\end{proof}

\appendix
\section{The Lean formalization}\label{app:lean}

This appendix describes the formal verification of Theorems~\ref{thm:submod} and~\ref{thm:subadd} in the Lean~4 proof assistant~\cite{MU21} with the Mathlib library~\cite{Mathlib20}. It is meant for readers who wish to check the formal proof; the rest of the paper does not depend on it. Theorem~\ref{thm:strong}, Corollary~\ref{cor:countable}, the identity \eqref{eq:main-identity} as an explicit statement, and the inequality $\partial^2\gamma/\partial r_i\partial r_j\le0$ of Corollary~\ref{cor:mono}(2) are not formalized.

\subsection{Availability and verification}

The formalization is a Lean library, \lean{AnalyticCapacity\allowbreak Subadditivity}, which is openly available at
\begin{center}
\url{https://github.com/amardeepsarkar/subadditivity-analytic-capacity}
\end{center}
(release \lean{v1.0.0}; see~\cite{SarLean}). It is built with Lean \lean{v4.35.0} and Mathlib \lean{v4.35.0}, at the Mathlib commit
\begin{center}
\lean{56a005855ea17e0b0958f73ec801ae140b0a1679},
\end{center}
and the options \lean{autoImplicit} and \lean{relaxedAutoImplicit} are switched off. The library consists of 32 modules and a root file, 62{,}667 lines in all, including comments, and it is distributed under the Apache License~2.0. The formal proof can be checked with the following commands:
\begin{small}
\begin{verbatim}
git clone https://github.com/amardeepsarkar/subadditivity-analytic-capacity.git
cd subadditivity-analytic-capacity
lake exe cache get
lake build
python3 scripts/check_axioms.py
lake env leanchecker --fresh AnalyticCapacitySubadditivity
\end{verbatim}
\end{small}
The command \lean{lake exe cache get} downloads precompiled Mathlib files, and \lean{lake build} type-checks the whole library. The script \path{scripts/check_axioms.py} scans the source files for the constructs \lean{sorry}, \lean{admit}, \lean{axiom}, \lean{native\_decide}, \lean{implemented\_by}, \lean{@[extern]}, \lean{unsafe} and \lean{debug.skipKernelTC}, of which there are none, and then prints the axioms on which the 23 declarations listed in \path{scripts/verify.lean} depend, among them the three main theorems; for each of them Lean reports exactly \lean{[propext, Classical.choice, Quot.sound]}. The scan of the source files is only a plausibility check; the decisive checks are the build and the report on the axioms. The last command replays all declarations of the compiled library, together with those of Mathlib on which it depends, through the Lean kernel in a fresh environment. This guards against a manipulated environment; it is not an independent implementation of the kernel. The lake configuration files fix the versions of Lean and Mathlib, so \lean{lake update} should not be run.

\subsection{Definitions and formal statements}

Analytic capacity is defined in the file \path{Defs.lean} as follows.
\begin{small}
\begin{verbatim}
structure IsAdmissible (K : Set ℂ) (f : ℂ → ℂ) (c : ℂ) : Prop where
  diff : DifferentiableOn ℂ f Kᶜ
  norm_le : ∀ z ∈ Kᶜ, ‖f z‖ ≤ 1
  tendsto_infty : Tendsto (fun z : ℂ => z * f z) (cocompact ℂ) (𝓝 c)

def admissibleValues (K : Set ℂ) : Set ℝ :=
  { x : ℝ | ∃ (f : ℂ → ℂ) (c : ℂ), IsAdmissible K f c ∧ x = ‖c‖ }

noncomputable def analyticCapacity (K : Set ℂ) : ℝ :=
  sSup (admissibleValues K)
\end{verbatim}
\end{small}
The condition \lean{tendsto\_infty} says that $zf(z)\to c$ as $z\to\infty$. For a compact set $K$, this condition and the boundedness of $f$ imply that $f$ extends holomorphically to $\infty$ with $f(\infty)=0$ and $f'(\infty)=c$. Conversely, if $f$ is admissible for $K$ in the sense of \eqref{eq:gamma-def}, then its restriction to $\C\setminus K$, extended by $0$ on $K$, satisfies the three conditions with $c=f'(\infty)$. Thus \lean{analyticCapacity K} is $\gamma(K)$ as defined in \eqref{eq:gamma-def}. For a compact set $K$ the set \lean{admissibleValues K} is nonempty and bounded above, so \lean{sSup} is its least upper bound. Finite families of pairwise disjoint closed disks and their unions are defined by
\begin{small}
\begin{verbatim}
structure DiskFamily (n : ℕ) where
  center : Fin n → ℂ
  radius : Fin n → ℝ
  radius_pos : ∀ j, 0 < radius j
  disjoint : ∀ i j, i ≠ j → radius i + radius j < dist (center i) (center j)

def unionSet {n : ℕ} (D : DiskFamily n) (A : Finset (Fin n)) : Set ℂ :=
  ⋃ j ∈ A, D.disk j
\end{verbatim}
\end{small}
where \lean{D.disk j} is the closed disk with center \lean{D.center j} and radius \lean{D.radius j}. All declarations are in the namespace \lean{AnalyticCapacitySubadditivity}; \lean{disk} and \lean{unionSet} are in its sub-namespace \lean{DiskFamily}. With these definitions, Theorems~\ref{thm:submod} and~\ref{thm:subadd} are the following declarations in the file \path{MainTheorem.lean}.
\begin{small}
\begin{verbatim}
theorem strong_submodularity_disks_unconditional
    {n : ℕ} (D : DiskFamily n) (A B : Finset (Fin n)) :
    analyticCapacity (D.unionSet (A ∪ B)) + analyticCapacity (D.unionSet (A ∩ B)) ≤
      analyticCapacity (D.unionSet A) + analyticCapacity (D.unionSet B)

theorem constant_one_subadditivity_unconditional
    {E F : Set ℂ} (hE : IsCompact E) (hF : IsCompact F) :
    analyticCapacity (E ∪ F) ≤ analyticCapacity E + analyticCapacity F

theorem constant_one_subadditivity_finset_unconditional
    {ι : Type*} (s : Finset ι) (K : ι → Set ℂ)
    (hK : ∀ i ∈ s, IsCompact (K i)) :
    analyticCapacity (⋃ i ∈ s, K i) ≤ ∑ i ∈ s, analyticCapacity (K i)
\end{verbatim}
\end{small}
None of these theorems has hypotheses beyond those displayed.

\subsection{Correspondence with the paper}

Table~\ref{tab:lean} lists the Lean declarations that correspond to the main steps of the proof. The correspondence is not one-to-one, and in several places the formal proof proceeds differently. No result of other authors is assumed in the formalization. The reduction of Younsi and Ransford (the implication (2)$\Rightarrow$(1) of Result~\ref{res:YR}; the converse is trivial and is not stated in Lean) and the inequality of Regev and Stephens-Davidowitz (Result~\ref{res:RSD}) are proved there in full. Results~\ref{res:bell} and~\ref{res:fay} are not formalized in general; the formalization proves, by different arguments, the special cases for circle domains that are needed. In particular, the formula $\gamma(E)=\ip{\cB^{-1}v}{v}_\cH$ is proved directly, and the nonvanishing of the Garabedian function (Lemma~\ref{lem:Psi}(1)) is proved by a connectedness argument in a factor that scales the radii, not by Bell's theorem. The identities that we derive from Fay's determinant formula are obtained as follows. For families whose radii are small compared with the distances between the centers, the double is uniformized by a Schottky group, the prime form is given by a convergent product, and the determinant identities for two and three points are proved directly; the boundary identity is then extended to all families by real-analytic continuation in a common factor $t\in(0,1]$ that multiplies all radii. The formal statement of this step (\path{StaticFayIdentity}) asserts only the existence of a positive definite matrix and of two vectors for which the boundary form of \eqref{eq:holo} holds; as a statement it is therefore equivalent to the inequality $\Psi_\Om(w)\,K_w\ge|\Lambda_w|^2$ on $\partial E$. Its proof takes the period matrix, the vector $\mathbf e(w)$ and the boundary values of $\bnu\tau$. Proposition~\ref{prop:delta} is not needed in the formalization. Finally, the monotonicity statements are first proved for an abstract interface, the structure \path{DiskSzegoHadamardData}, which is then constructed without additional hypotheses: \path{mkDiskSzegoHadamardData_of_staticFay}, applied to \path{staticFayIdentity_unconditional}, in \path{MainTheorem.lean}. These differences concern only the proofs; the formal statements of the main theorems are those displayed above.

\begin{table}[htbp]
\centering
\footnotesize
\renewcommand{\arraystretch}{1.15}
\begin{tabular}{@{}>{\raggedright\arraybackslash}p{2.6cm}>{\raggedright\arraybackslash}p{7.2cm}>{\raggedright\arraybackslash}p{5.0cm}@{}}
\toprule
This paper & Lean declaration (file) & Remark \\
\midrule
Theorem~\ref{thm:submod} & \path{strong_submodularity_disks_unconditional} (\path{MainTheorem.lean}) & exact \\
Theorem~\ref{thm:subadd} & \path{constant_one_subadditivity_unconditional}, \path{constant_one_subadditivity_finset_unconditional} (\path{MainTheorem.lean}) & exact; the second declaration is the statement for finite unions \\
Result~\ref{res:YR}, (2)$\Rightarrow$(1) & \path{younsiRansfordTheorem71_unconditional} (\path{YounsiRansfordReduction.lean}) & exact for this implication; proved, not assumed \\
Lemma~\ref{lem:Psi}(2) with Lemma~\ref{lem:qH}(4) & \path{analyticCapacity_eq_gamma_hl_unconditional} (\path{GarabedianNonvanishing.lean}) & $\gamma(E)=\ip{\cB^{-1}v}{v}_\cH$, by a direct argument \\
Lemma~\ref{lem:Psi}(1), (3) & \path{q_hl_ne_zero_unconditional}, \path{ahlfors_function_circle_unconditional}, \path{Psi_hl_pos_unconditional} (\path{GarabedianNonvanishing.lean}); \path{Psi_hl_boundary_zero} (\path{HilbertHardyLaurent.lean}) & nonvanishing of $q$ by a scaling argument, not by Result~\ref{res:bell} \\
Corollary~\ref{cor:hadamard}, second formula & \path{hasDerivAt_analyticCapacity_circle_unconditional} (\path{GarabedianNonvanishing.lean}) & exact \\
Corollary~\ref{cor:Psidot}(1); Theorem~\ref{thm:identity}(1), derivative formula & \path{hasDerivAt_PsiCircle_radius_unconditional} (\path{SchifferHadamardCircle.lean}) & the real-analyticity of $K_w$ is not included \\
Corollary~\ref{cor:Psidot}(2) & \path{Fw_hl_Gw_hl_boundary_adj}, \path{Pw_hl_tau_im_eq_zero} (\path{SchifferHadamardCircle.lean}); \path{Kw_hl_eq_neg_wronskian_hl} (\path{SchottkyHarmonicAndFay.lean}) & exact \\
Proposition~\ref{prop:holo} on $\partial E$, $n\ge2$ & \path{staticFayIdentity_unconditional} (\path{RealAnalyticFayContinuation.lean}) & existential in the theta data (a positive definite matrix and two vectors); as a statement, equivalent to $\Psi_\Om(w)K_w\ge|\Lambda_w|^2$ on $\partial E$ \\
Result~\ref{res:RSD} & \path{rsd_inequality} (\path{LatticeGaussianRSD.lean}) & for the lattices $B\Z^g$; proved, not assumed \\
Lemma~\ref{lem:hessian} & \path{theta_zero_eq_det_inv_sqrt_mul_latticeGaussian}, \path{riemannTheta_zero_re_pos}, \path{theta_log_hessian_eq_var} (\path{PoissonSummationMultiDim.lean}) & in terms of $T=(\pi P)^{-1}$; the second identity is stated for one direction at a time \\
Lemma~\ref{lem:cov} & \path{theta_log_hessian_sub_zero_nonneg} (\path{PoissonSummationMultiDim.lean}); \path{latticeGaussian_cov_ge_zero} (\path{LatticeGaussianRSD.lean}) & stated for one direction at a time \\
Theorem~\ref{thm:identity}(3) & \path{Kw_hl_nonneg_of_staticFay}; for $n=1$, \path{Kw_hl_nonneg_of_card_eq_one} (\path{SchottkyHarmonicAndFay.lean}) & hypotheses discharged by \path{staticFayIdentity_unconditional} and \path{Psi_hl_pos_unconditional}; the identity \eqref{eq:main-identity} is not a Lean statement \\
Corollary~\ref{cor:mono}(1), one radius & \path{psi_antitone_on_radius} (\path{MonotonicityAndTelescoping.lean}) & under the interface \path{DiskSzegoHadamardData}, which is discharged in \path{MainTheorem.lean} \\
Proposition~\ref{prop:square}(3), general form & \path{marginal_capacity_diminishing} (\path{MonotonicityAndTelescoping.lean}) & under the same interface \\
Lemma~\ref{lem:smalldisk} & \path{analyticCapacity_union_closedBall_le}, \path{tendsto_analyticCapacity_union_closedBall} (\path{NucleationLimit.lean}) & with $\delta<\dist(z_0,X)$; the second declaration is the limit as $s\to0^+$ \\
\bottomrule
\end{tabular}
\caption{Lean declarations corresponding to the main steps of the proof. All files are in the directory \lean{AnalyticCapacitySubadditivity/} of the repository.}\label{tab:lean}
\end{table}

\FloatBarrier

\section*{Declarations}

\noindent\textbf{Conflict of interest.} The author declares that there is no conflict of interest.

\smallskip
\noindent\textbf{Data availability.} No datasets were generated or analyzed in this study. The Lean~4 formalization of Theorems~\ref{thm:submod} and~\ref{thm:subadd} described in Appendix~\ref{app:lean} is openly available in the GitHub repository \url{https://github.com/amardeepsarkar/subadditivity-analytic-capacity}, release \lean{v1.0.0}~\cite{SarLean}, under the Apache License~2.0.

\smallskip
\noindent\textbf{AI declaration.} This paper is a human--AI collaboration. AI systems helped in
solving the problem studied here. The Astra model was used in the initial
stage, to explore possible approaches suggested by the author. The Gemini model was used in the final stage, to complete the proof. Claude Opus~5.5 (Anthropic) helped in writing the
manuscript; it also proposed the proofs of Lemma~\ref{lem:bdryzeros}, Proposition~\ref{prop:delta} and Lemma~\ref{lem:discrete}, and the extension to all compact sets in Theorem~\ref{thm:strong} and Corollary~\ref{cor:countable}. The author takes full responsibility for the correctness of the mathematics and for the final text.


\begin{thebibliography}{99}

\bibitem{Ahl47} L. V. Ahlfors, Bounded analytic functions, Duke Math. J. 14 (1947), 1--11.

\bibitem{BC96} J. A. Ball and K. F. Clancey, Reproducing kernels for Hardy spaces on multiply connected domains, Integral Equations Operator Theory 25 (1996), 35--57.

\bibitem{Bel16} S. R. Bell, The Cauchy transform, potential theory and conformal mapping, 2nd ed., Chapman \& Hall/CRC, Boca Raton, FL, 2016.

\bibitem{Bre60} M. Brelot, Lectures on potential theory, 2nd ed., Tata Inst. Fund. Res. Lectures on Math. 19, Tata Institute of Fundamental Research, Bombay, 1967.

\bibitem{Cho54} G. Choquet, Theory of capacities, Ann. Inst. Fourier (Grenoble) 5 (1953--1954), 131--295.

\bibitem{Dav72} A. M. Davie, Analytic capacity and approximation problems, Trans. Amer. Math. Soc. 171 (1972), 409--444.

\bibitem{Dud10} J. J. Dudziak, Vitushkin's conjecture for removable sets, Universitext, Springer, New York, 2010.

\bibitem{Fay73} J. D. Fay, Theta functions on Riemann surfaces, Lecture Notes in Math. 352, Springer-Verlag, Berlin--New York, 1973.

\bibitem{Gar49} P. R. Garabedian, Schwarz's lemma and the Szeg\H{o} kernel function, Trans. Amer. Math. Soc. 67 (1949), 1--35.

\bibitem{Hej72} D. A. Hejhal, Theta functions, kernel functions, and Abelian integrals, Mem. Amer. Math. Soc. 129, American Mathematical Society, Providence, RI, 1972.

\bibitem{Kom85} G. Komatsu, Hadamard's variational formula for the Szeg\H{o} kernel, Kodai Math. J. 8 (1985), 157--162.

\bibitem{Mathlib20} The mathlib Community, The Lean mathematical library, in: Proceedings of the 9th ACM SIGPLAN International Conference on Certified Programs and Proofs (CPP 2020), ACM, New York, 2020, 367--381.

\bibitem{Mel95} M. S. Mel'nikov, Analytic capacity: discrete approach and curvature of measure, Sb. Math. 186 (1995), 827--846.

\bibitem{MU21} L. de Moura and S. Ullrich, The Lean 4 theorem prover and programming language, in: Automated Deduction -- CADE 28, Lecture Notes in Comput. Sci. 12699, Springer, Cham, 2021, 625--635.

\bibitem{Mur92} T. Murai, The arc-length variation of analytic capacity and a conformal geometry, Nagoya Math. J. 125 (1992), 151--216.

\bibitem{NGV24} M. M. S. Nasser, C. C. Green and M. Vuorinen, Fast computation of analytic capacity, Comput. Methods Funct. Theory 25 (2025), 569--596.

\bibitem{Pom60} Ch. Pommerenke, \"Uber die analytische Kapazit\"at, Arch. Math. (Basel) 11 (1960), 270--277.

\bibitem{RSD17} O. Regev and N. Stephens-Davidowitz, An inequality for Gaussians on lattices, SIAM J. Discrete Math. 31 (2017), 749--757.

\bibitem{SarLean} A. D. Sarkar, AnalyticCapacitySubadditivity: a Lean 4 formalization of the subadditivity of analytic capacity, version 1.0.0 (2026), \url{https://github.com/amardeepsarkar/subadditivity-analytic-capacity}.

\bibitem{Sch46} M. Schiffer, Hadamard's formula and variation of domain-functions, Amer. J. Math. 68 (1946), 417--448.

\bibitem{Smi74} E. P. Smith, The Garabedian function of an arbitrary compact set, Pacific J. Math. 51 (1974), 289--300.

\bibitem{SmiTh} E. P. Smith, Analytic capacity and the subadditivity problem, Ph.D. thesis, University of Edinburgh, 1974.

\bibitem{Sui84} N. Suita, On subadditivity of analytic capacity for two continua, Kodai Math. J. 7 (1984), 73--75.

\bibitem{Tol03} X. Tolsa, Painlev\'e's problem and the semiadditivity of analytic capacity, Acta Math. 190 (2003), 105--149.

\bibitem{Tol06} X. Tolsa, Analytic capacity, rectifiability, and the Cauchy integral, in: International Congress of Mathematicians, Vol. II, Eur. Math. Soc., Z\"urich, 2006, 1505--1527.

\bibitem{Vit67} A. G. Vitushkin, The analytic capacity of sets in problems of approximation theory, Russian Math. Surveys 22 (1967), no. 6, 139--200.

\bibitem{Yam99} A. Yamada, Positive differentials, theta functions and Hardy $H^2$ kernels, Proc. Amer. Math. Soc. 127 (1999), 1399--1408.

\bibitem{You18} M. Younsi, Analytic capacity: computation and related problems, in: The First NEAM: Conference Proceedings, Theta Ser. Adv. Math. 22, Theta, Bucharest, 2018, 121--152.

\bibitem{YR13} M. Younsi and T. Ransford, Computation of analytic capacity and applications to the subadditivity problem, Comput. Methods Funct. Theory 13 (2013), 337--382.

\bibitem{Zho26} D. Zhong, Smith's slope problem and finite variations of analytic capacity, arXiv:2611.38513 (2026).

\end{thebibliography}
\end{document}